\documentclass[12pt]{amsart}
\usepackage{amsfonts,amssymb,amsmath,amscd,amsthm, amstext,bm,color}
\usepackage[colorlinks, citecolor=blue,pagebackref,hypertexnames=false]{hyperref}
\usepackage{enumerate}
\usepackage{fancyhdr}
\usepackage{geometry}
\usepackage{graphicx}
\usepackage{epstopdf}
\usepackage{mathrsfs}
\usepackage{txfonts}
\usepackage{tikz}
\usetikzlibrary{arrows.meta, positioning, decorations.pathreplacing}
\usepackage{url}
\usepackage{xcolor}
\colorlet{BROWN}{brown}
\usetikzlibrary{arrows.meta,calc,positioning}

\usepackage{tikz}
\usetikzlibrary{patterns,arrows.meta}
\usetikzlibrary{decorations.pathreplacing}
\usepackage{float}

\usepackage{comment}
\allowdisplaybreaks

\newtheorem{theorem}{Theorem}[section]

\newtheorem{proposition}[theorem]{Proposition}
\newtheorem{lemma}[theorem]{Lemma}
\newtheorem{corollary}[theorem]{Corollary}
\newtheorem{remark}[theorem]{Remark}

\newtheorem{definition}[theorem]{Definition}

\newcommand{\RR}{\mathbb{R}}
\newcommand{\CC}{\mathbb{C}}

\newcommand{\heit}{\operatorname{h}}
\newcommand{\wid}{\operatorname{w}}
\let\frak\mathfrak

\title[Multiparameter flag covering lemmas]{Covering lemmas for multiparameter flag settings}

\thanks{{\it {\rm 2020} Mathematics Subject Classification:} 42B20, 42B25, 60G48.  }
 
\author{Michael G. Cowling}
\address{School of Mathematics and Statistics\\ University of New South Wales\\ Sydney 2052\\ Australia}
\curraddr{}
\email{m.cowling@unsw.edu.au}
 
 \author{Ji Li}
\address{School of Mathematical and Physical Sciences, Macquarie University, NSW 2109, Australia}
\email{ji.li@mq.edu.au}

\author{Jill Pipher}
\address{Department of Mathematics, Brown University, Providence, RI 02906 USA}
\email{jill\_pipher@brown.edu}

\author{Chaojie Wen}
\address{Department of Mathematics, Sun Yat-sen University, Guangzhou, 510275, China.}
\email{wenchj@mail2.sysu.edu.cn}

\begin{document}

\begin{abstract}
In this paper we establish Journ\'e-type covering lemmas for three-parameter flag geometries modelled on the remarkable results by M\"uller--Ricci--Stein and Nagel--Ricci--Stein. In the classical product setting, these covering lemmas are used to develop the Hardy space theory of singular integral operators that are associated with the relevant multiparameter dilation group. The covering lemma tools have been missing in settings where the group dilations are no longer fully independent, such as the flag case. 

In the Euclidean setting, we follow Nagel--Ricci--Stein to model the flag case by considering dyadic rectangles
$
        I\times J\times K
        \subseteq
        \RR^{n_1}\times\RR^{n_2}\times\RR^{n_3},
        \ 
        \ell(I)\leq\ell(J)\leq\ell(K).
$
For each directional maximal family, we construct flag-admissible enlargements and prove a packing estimate with Journ\'e decay on flag structure rectangles contained in an open set in terms of the volume of that open set. Our estimates will hold for every decay function $\omega(t)=t^\delta$ with $\delta>0$.  

We extend these ideas to prove a three-parameter covering lemma on the Heisenberg group $\mathbb H^n$.  The geometry requires fixing the strict horizontal flag
$
        \{0\}\subsetneqq V_1
        \subsetneqq V_1\oplus V_2=\CC^n
$
together with the construction of a compatible Strichartz--Tyson tile system that is a substitute for the usual dyadic grid in Euclidean spaces. Three-parameter flag shards are constructed in the spirit of our earlier paper but with an extra twist: the natural approach of inducting on parameters requires more care for $ \mathbb H^n, \,n \geq 2 $.
\end{abstract}

\maketitle

\section{Introduction}

Journ\'e's covering lemma is a key geometric tool in multiparameter
harmonic analysis \cite{J} used in the theory of multiparameter
singular integrals and their associated function spaces.  For an arbitrary open set of finite measure, and a dyadic rectangle
contained in that open set, it assigns an ``embeddedness" factor to that rectangle. The lemma
asserts  that the volume of the open set bounds
the sum of 
volumes of dyadic rectangles contained in it  when each rectangle is multiplied by a decay factor based on 
its embeddedness. The mechanism by which this embeddedness factor is determined
is essential to the application of the lemma to bounding singular integrals.
Some fundamental applications of this tool can be found in  \cite{F1,F2,F3,F4,Feff-S}. The third author extended this lemma to
higher parameters \cite{JP}.  The passage from two parameters to three is
a genuinely new step: the difference between two and three parameters is already visible in the
classical product setting, as we explain next.

In the classical one-parameter theory, the geometric objects that arise in connection with
maximal or singular integral operators are cubes, or balls.  By contrast, in the multiparameter theory, one is forced to deal with the geometry of open sets, and a standard approach involves using coordinate slices to 
facilitate an induction on the parameter scale.  In the two-parameter case, given an open set with finite measure, a coordinate slice is a one-parameter set which is a union of maximal dyadic cubes.  These
cubes are forced to be pairwise disjoint by the dyadic nesting property and their maximality.  In other words, after
the slicing reduction, the problem reduces to a one-parameter problem.  However, in the
three-parameter case, a coordinate slice is an open set in the other
two coordinates, which is now a union of overlapping dyadic rectangles.  This is still a
two-parameter object, and its maximal dyadic rectangles are not disjoint.
The reduced
problem therefore still has genuine multiparameter geometry.

In \cite{JP}, the three-parameter case is the base case of higher-parameter step,
and the argument is then extended inductively to any larger number of
parameters.  Thus, for four or more parameters, the same type of
obstruction persists, together with additional bookkeeping.  The main
issue is to find a reduction procedure that can be repeated on
lower-dimensional open sets while preserving the maximality and packing
properties needed at the next step.

For product spaces, that is when the coordinate
parameters are independent, the geometric arguments underlying the multiparameter theory
are (mostly) well understood. There are other natural multiparameter settings which
do not fall within this regime.  In a {\it flag space}, the coordinate 
parameters have an ordering and therefore are not fully
independent. The purpose of this paper is to prove a version of Journ\'e's lemma, and corresponding slicing reduction
procedure, for the Euclidean flag setting, and then extend these ideas to the specific 
flag structure of the Heisenberg group.

The product space approach to Journ\'e's lemma involves defining appropriate
enlargements of the rectangles contained in the open set. These enlargements take
place coordinate-wise. But, a Euclidean three-parameter flag rectangle has the form
$
I\times J\times K,
\ 
\ell(I)\leq\ell(J)\leq\ell(K).
$
So in the flag setting, an enlargement in one coordinate may force an enlargement in the next
coordinate in order to preserve the flag structure of enlarged rectangle.  Moreover, after slicing away one direction, the coordinate slice must still respect the
flag order in order to use an induction principle.  These issues require substantial and novel 
changes to the 
classical product space constructions.

Flag geometries of the kind we consider occur in the analysis of nested families of
differential operators.   On the
Heisenberg group, the corresponding examples are partial sub-Laplacians
together with the central derivative.  This point of view is developed in the
joint multiplier theory of M\"uller, Nagel, Ricci, Stein and Wainger, and in later
development of flag singular integrals
\cite{MRS,MRS2,NRS,NRSW1,NRSW2,St98,St2000}.  Related Hardy space and
endpoint theories were developed in \cite{HLLW,HLLW2,CCLLO,CL}.
In the Euclidean case, a similar model can be constructed using nested
Laplacians acting on successively smaller sets of variables. 

\subsection*{The Euclidean flag covering lemma}

Let $\Omega$ be an open subset of
$\RR^{n_1}\times\RR^{n_2}\times\RR^{n_3}$ with finite measure.  For a
dyadic cube $Q$ and $r\geq0$, let $(Q)_r$ denote its $r$-th dyadic
ancestor; in particular, $(Q)_1$ is its first dyadic parent.  We use
maximality among admissible one-coordinate flag enlargements.  Thus, for
a flag box $S=I\times J\times K\subseteq\Omega$, define
\[
\begin{aligned}
\frak m_1^F(\Omega)
&:=\left\{S:
   \ell(I)=\ell(J)
   \ \text{or}\ 
   (I)_1\times J\times K\not\subseteq\Omega
   \right\},\\
\frak m_2^F(\Omega)
&:=\left\{S:
   \ell(J)=\ell(K)
   \ \text{or}\ 
   I\times(J)_1\times K\not\subseteq\Omega
   \right\},\\
\frak m_3^F(\Omega)
&:=\left\{S:
   I\times J\times(K)_1\not\subseteq\Omega
   \right\}.
\end{aligned}
\]
The equality alternatives in the first two families are the flag
ceilings.  At such a ceiling, a further enlargement in that coordinate
alone is not admissible. For this reason,  the proofs here require new ideas and are more complicated than the tensor product setting.

The following is the Euclidean three-parameter result.  

\begin{theorem}%
\label{thm Journe 3d intro}
Let $\Omega\subseteq
\RR^{n_1}\times\RR^{n_2}\times\RR^{n_3}$ be open with finite measure,
and let
$
        \omega(t)=t^\delta,
        \ \delta>0.
$
Then the following statements hold.

\smallskip
\noindent
\textbf{(1)} For every $S=I\times J\times K\in \frak m_3^{F}(\Omega)$, there exist
$\widehat I\supseteq I$, $\widehat J\supseteq J$, and a suitable enlargement
$\overline K\supseteq K$ such that
$
\ell(\widehat I)\le \ell(\widehat J)\le \ell(\overline K)
$
and
\begin{align}
\bigg|
\bigcup_{S\in \frak m_3^{F}(\Omega)}
\widehat I\times \widehat J\times \overline K
\bigg|
\le C|\Omega|
\label{flagm3 3d union}
\end{align}
and
\begin{align}
\sum_{S\in \frak m_3^{F}(\Omega)}
|S|\,\omega\!\left(\frac{\ell(I)}{\ell(\widehat I)}\right)
\omega\!\left(\frac{\ell(J)}{\ell(\widehat J)}\right)
\le C_\delta |\Omega|.
\label{flagm3 3d sum}
\end{align}

\smallskip
\noindent
\textbf{(2)} For every $S=I\times J\times K\in \frak m_1^{F}(\Omega)$, there exist
$\widehat J\supseteq J$ and $\widehat K\supseteq K$ such that
$
\ell(\widehat J)\le \ell(\widehat K),
$
and
\begin{align}
\bigg|
\bigcup_{S\in \frak m_1^{F}(\Omega)}
I\times \widehat J\times \widehat K
\bigg|
\le C|\Omega|
\label{flagm1 3d union}
\end{align}
and
\begin{align}
\sum_{S\in \frak m_1^{F}(\Omega)}
|S|\,\omega\!\left(\frac{\ell(J)}{\ell(\widehat J)}\right)
\omega\!\left(\frac{\ell(K)}{\ell(\widehat K)}\right)
\le C_\delta |\Omega|.
\label{flagm1 3d sum}
\end{align}

\smallskip
\noindent
\textbf{(3)} For every $S=I\times J\times K\in \frak m_2^{F}(\Omega)$, there exist
$\widehat I\supseteq I$, $\widehat K\supseteq K$, and a suitable enlargement
$\overline J\supseteq J$ such that
$
\ell(\widehat I)\le \ell(\overline J)\le \ell(\widehat K),
$
and
\begin{align}
\bigg|
\bigcup_{S\in \frak m_2^{F}(\Omega)}
\widehat I\times \overline J\times \widehat K
\bigg|
\le C|\Omega|
\label{flagm2 3d union}
\end{align}
and
\begin{align}
\sum_{S\in \frak m_2^{F}(\Omega)}
|S|\,\omega\!\left(\frac{\ell(I)}{\ell(\widehat I)}\right)
\omega\!\left(\frac{\ell(K)}{\ell(\widehat K)}\right)
\le C_\delta |\Omega|.
\label{flagm2 3d sum}
\end{align}
The constant $C$ depends only on the dimensions, and $C_\delta$ may
also depend on $\delta$.
\end{theorem}

In the tensor product setting, all enlargements, such as $\widehat{I}$ of $I$, 
are determined by a stopping time argument; they are maximal in some appropriate 
sense.  In our setting, such an enlargement may not result in an admissible flag rectangle. 
The main novelty of the proofs of the covering lemma lies
in how we treat the case where the maximal enlargement surpasses the flag
constraint.  
More precisely, $\widehat I$, $\widehat J$ and $\widehat K$ denote enlargements determined by a
stopping time based on $\Omega$ or $\widetilde\Omega$, while $\overline I$, $\overline J$ and $\overline K$
denote enlargements forced by the flag geometry, or auxiliary enlargements given by a slice of $\Omega$.

\subsection*{The Heisenberg flag covering lemma}

We next consider the Heisenberg group
$
        \mathbb H^n=\CC^n\times\RR.
$
The key difference from the Euclidean space is that there are no classical dyadic rectangle systems invariant under suitable translations and dilations in the Heisenberg group.  Therefore we 
need to introduce a new system based on Strichartz--Tyson tiles and their associated shards
\cite{Str,Tys,CCLLO}. Recall that the Strichartz--Tyson tile system is a Heisenberg group substitute for the  
grid system of dyadic cubes in the Euclidean spaces, a substitute that preserves the Heisenberg group structure. Shards were 
first defined in \cite{CCLLO} to be the analogs of  dyadic rectangles in the biparameter setting. 
The appropriate analog of Journ\'e's lemma for biparameter shards was also proven in \cite{CCLLO} 
and then used to develop the Hardy space theory in that context. The goal of this paper is to construct the
foundational tools necessary to develop the multiparameter (three and more) theory for the flag
Heisenberg group setting. 

We begin with the nontrivial coordinate complex splitting
$
        \CC^n=V_1\oplus V_2,
        \ 
        V_1\neq\{0\},
        \ 
        V_2\neq\{0\},
$
fixed in Definition~\ref{def:flag-coordinates}.  The product
$m$-adic grid on $V_1\times V_2$ is formed from the coordinate grids
used in the two smaller Heisenberg groups
$
        \mathbb H_1=V_1\times\RR
        $ and $
        \mathbb H_2=V_2\times\RR.
$

Cartesian boxes in the variables $(v_1,v_2,t)$ are not useful for the
multiparameter analysis on the Heisenberg group 
as they do not form a natural nested tile system on
$\mathbb H^n$.  A left translation changes the central coordinate by a
term depending on the horizontal variables, and Heisenberg dilations
scale the horizontal and central variables by different powers.  Thus
one needs to find a suitable substitute, and the three-parameter setting requires new
constructions even beyond the biparameter shards of \cite{CCLLO}.

Let
$
        T_1\subseteq T_2\subseteq T_3
$
be Strichartz--Tyson tiles.  Set
$
        I=P_1(T_1),
        \ 
        J=P_2(T_2),
$
where $P:\mathbb H^n\to\CC^n$ is the horizontal projection and
$P_1$ and $P_2$ are its coordinate components.  The
associated three-parameter flag shard will be defined in
Section~\ref{sec:heis_three_param} by
\[
        R(I,J,T_3)
        :=P^{-1}(I\times J)\cap T_3.
\]
It satisfies
$
        \ell(I)\leq\ell(J)\leq\wid(T_3),
$
where $\wid(T_3)$ is the horizontal width of the outer tile, while
$\heit(T_3)$ is its central height.

Let $I^{(1)}$, $J^{(1)}$ be the parent cubes of $I$ and $J$ in $V_1$, $V_2$ respectively, and 
let $T_3^{(1)}$ denote the Strichartz--Tyson parent of 
$T_3$.  We will make use of three directional maximal families defined by:
\[
\begin{aligned}
\mathfrak m_1^{HF}(\Omega)
&:=\left\{R(I,J,T_3)\subseteq\Omega:
   \ell(I)=\ell(J)
   \ \text{or}\ 
   R(I^{(1)},J,T_3)\not\subseteq\Omega
   \right\},\\
\mathfrak m_2^{HF}(\Omega)
&:=\left\{R(I,J,T_3)\subseteq\Omega:
   \ell(J)=\wid(T_3)
   \ \text{or}\ 
   R(I,J^{(1)},T_3)\not\subseteq\Omega
   \right\},\\
\mathfrak m_3^{HF}(\Omega)
&:=\left\{R(I,J,T_3)\subseteq\Omega:
   R(I,J,T_3^{(1)})\not\subseteq\Omega
   \right\}.
\end{aligned}
\]
Only admissible enlarged shards are used in these definitions.  All
containment statements are understood up to null tile boundaries.

The critical new geometric fact concerns nonempty coordinate slices.  If
$v_1\in I$, then the slice
\[
 \{(v_2,t)\in\mathbb H_2:
   (v_1+v_2,t)\in R(I,J,T_3)\}
\]
is a vertical translate of an ordinary two-parameter shard in
$\mathbb H_2$.  The same statement holds with the indices interchanged
when $v_2\in J$.  
For each such $v_1$ (resp. $v_2$), the
tile tree in $\mathbb H^n$ induces a
regular tile system
on the smaller Heisenberg group $\mathbb H_2$ (resp. $\mathbb H_1$) vertically translated by a number depending only on $v_1$ (resp. $v_2$).  Vertical translation preserves
measure, containment, widths, heights, and all ratios used in proving
the analog of the three-parameter Journ\'e lemma.  
The slice generated by $v_1$ is not a standard two-parameter shard system in $\mathbb H_2$. But
the construction will ensure that 
required two-parameter covering
lemmas  hold uniformly in $v_1$.
This new slice result is the link between the three-parameter
geometry in $\mathbb H^n$ and the lower-dimensional two-parameter theory.  

We now state the Heisenberg covering theorem.

\begin{theorem}%
\label{thm:heis_tube_shard_covering}
Let $\Omega\subseteq\mathbb H^n$ be open with finite measure.  
Let
$
        \omega(t)=t^\delta,
        \ \delta>0.
$
Then the following statements hold.

\begin{enumerate}
\item For every
$R(I,J,T_3)\in\mathfrak m_3^{HF}(\Omega)$, there are ancestors
$\widehat I\supseteq I$, $\widehat J\supseteq J$, and
$\overline T_3\supseteq T_3$ such that
$
        \ell(\widehat I)
        \leq\ell(\widehat J)
        \leq\wid(\overline T_3).
$
Writing
$\widehat R_3=R(\widehat I,\widehat J,\overline T_3)$, we have
\[
 \bigg|
 \bigcup_{R\in\mathfrak m_3^{HF}(\Omega)}\widehat R_3
 \bigg|
 \leq C|\Omega|
\]
and
\[
 \sum_{R\in\mathfrak m_3^{HF}(\Omega)}
 |R|\,
 \omega\!\left(\frac{\ell(I)}{\ell(\widehat I)}\right)
 \omega\!\left(\frac{\ell(J)}{\ell(\widehat J)}\right)
 \leq C_\delta|\Omega|.
\]

\item For every
$R(I,J,T_3)\in\mathfrak m_1^{HF}(\Omega)$, there are ancestors
$\widehat J\supseteq J$ and $\widehat T_3\supseteq T_3$ such that
$
        \ell(I)
        \leq\ell(\widehat J)
        \leq\wid(\widehat T_3).
$
Writing $\widehat R_1=R(I,\widehat J,\widehat T_3)$, we have
\[
 \bigg|
 \bigcup_{R\in\mathfrak m_1^{HF}(\Omega)}\widehat R_1
 \bigg|
 \leq C|\Omega|
\]
and
\[
 \sum_{R\in\mathfrak m_1^{HF}(\Omega)}
 |R|\,
 \omega\!\left(\frac{\ell(J)}{\ell(\widehat J)}\right)
 \omega\!\left(\frac{\heit(T_3)}{\heit(\widehat T_3)}\right)
 \leq C_\delta|\Omega|.
\]

\item For every
$R(I,J,T_3)\in\mathfrak m_2^{HF}(\Omega)$, there are ancestors
$\widehat I\supseteq I$, $\overline J\supseteq J$, and
$\widehat T_3\supseteq T_3$ such that
$
        \ell(\widehat I)
        \leq\ell(\overline  J)
        \leq\wid(\widehat T_3).
$
Writing
$\widehat R_2=R(\widehat I,\overline  J,\widehat T_3)$, we have
\[
 \bigg|
 \bigcup_{R\in\mathfrak m_2^{HF}(\Omega)}\widehat R_2
 \bigg|
 \leq C|\Omega|
\]
and
\[
 \sum_{R\in\mathfrak m_2^{HF}(\Omega)}
 |R|\,
 \omega\!\left(\frac{\ell(I)}{\ell(\widehat I)}\right)
 \omega\!\left(\frac{\heit(T_3)}{\heit(\widehat T_3)}\right)
 \leq C_\delta|\Omega|.
\]
\end{enumerate}
The constant $C$ depends only on the dimensions and the fixed
regular-tile constants, and $C_\delta$ may also depend on $\delta$.
\end{theorem}

These covering lemmas provide the geometric packing estimates needed to develop
the multiparameter flag Hardy spaces, flag Riesz transforms, and
Marcinkiewicz multipliers associated with nested commuting operators on the Heisenberg group, 
which will be addressed in a subsequent paper.

The paper is organized as follows.  Section~\ref{sec:2} proves the
two-parameter Euclidean flag covering lemma.  Section~\ref{sec:3}
proves the Euclidean three-parameter theorem.  Section
\ref{sec:heis_two_param} develops regular $b$-tiles, shards, maximal
functions, and directional two-parameter Heisenberg covering
lemmas, and constructs compatible tiles
for the fixed horizontal splitting.  Section~\ref{sec:heis_three_param} identifies their coordinate fibres
and proves the Heisenberg three-parameter theorem.  Section~\ref{sec:6}
discusses longer flags and related multiplier problems.

\section{\texorpdfstring{Journ\'e-type covering lemma in the flag setting of $\RR^{n_1}\times \RR^{n_2}$}{Journ\'e-type covering lemma in the two-parameter flag setting}}\label{sec:2}
\setcounter{equation}{0}

In this section we consider only flag dyadic\footnote{The
same arguments work for an $M$-adic system.  We use dyadic grids in the
Euclidean sections.} rectangles
$
R=I\times J\subset \RR^{n_1}\times \RR^{n_2},
$
where $I\subset \RR^{n_1}$ and $J\subset \RR^{n_2}$ are dyadic cubes satisfying
$
\ell(I)\le \ell(J).
$

Here and throughout, for a dyadic cube $I$ we write $\ell(I)$ for its side length and
$
(I)_k
$
for the unique dyadic cube containing $I$ with side length
$
\ell((I)_k)=2^k\ell(I).
$

Let $\Omega\subseteq \RR^{n_1}\times \RR^{n_2}$ be an open set with finite measure.  For
$j=1,2$, let $\frak m_j^{F}(\Omega)$ denote the collection of flag dyadic rectangles whose
$j$-th direction is maximal.  More explicitly:
\begin{itemize}
    \item if $R=I\times J\in \frak m_2^{F}(\Omega)$, then $I\times J\subseteq \Omega$,
    $\ell(I)\le \ell(J)$ and
    $
    (I\times (J)_1)\setminus \Omega\neq \emptyset;
    $
    \item if $R=I\times J\in \frak m_1^{F}(\Omega)$, then $I\times J\subseteq \Omega$,
    $\ell(I)\le \ell(J)$ and either $\ell(I)=\ell(J)$ or
    $
    ((I)_1\times J)\setminus \Omega\neq \emptyset.
    $
\end{itemize}

We also introduce the flag maximal function
$$
\mathcal M^{flag}_{(2)}f(x)
=
\sup_{\substack{x\in I\times J\\ I,J\ \text{dyadic}\\ \ell(I)\le \ell(J)}}
\frac{1}{|I\times J|}\int_{I\times J}|f(y)|\,dy,
$$
and define
\begin{align}\label{tilde omega 2 parameter}
\widetilde{\Omega}
:=
\Big\{x\in \RR^{n_1}\times \RR^{n_2}:
\mathcal M^{flag}_{(2)}(\chi_{\Omega})(x)>\frac12\Big\}.
\end{align}
By the $L^2$ estimate for the dyadic flag maximal function, we have
$
|\widetilde{\Omega}|\le C|\Omega|.
$

\begin{theorem}\label{thm Journe 2d}
Assume that $\omega(t)=t^\delta$ for some $\delta>0$.  Let $\Omega$ be an open set with finite measure in
$\RR^{n_1}\times \RR^{n_2}$.

\smallskip
\noindent
\textbf{(i)} For each $R=I\times J\in \frak m_2^{F}(\Omega)$, there exists an integer $k_0\ge0$
such that
$
\ell(J)=2^{k_0}\ell(I).
$
Moreover, there are two cases.

\smallskip
\noindent
\textbf{Case (1).}
If $|((I)_{k_0}\times J)\cap \Omega|\le \frac12 |(I)_{k_0}\times J|$, then there exists an
integer $l$, $0\le l< k_0$, such that $(I)_l$ is the largest dyadic cube
containing $I$ with $\ell((I)_l)<\ell(J)$ for which
$$
|((I)_l\times J)\cap \Omega|>\frac12 |(I)_l\times J|.
$$

\smallskip
\noindent
\textbf{Case (2).}
If instead $|((I)_{k_0}\times J)\cap \Omega|> \frac12 |(I)_{k_0}\times J|$, then there exists an
integer $l\ge k_0$ such that $(I)_l$ is the largest dyadic cube containing $I$
for which
$$
|((I)_l\times (J)_{l-k_0})\cap \Omega|
>
\frac12 |(I)_l\times (J)_{l-k_0}|.
$$
In either case, if we write $\widehat I(R)$ for the corresponding enlargement of $I$, and 
$\overline J$ for the corresponding enlargement of $J$ (so that $\overline J=J$ in Case (1)) with $\ell(\widehat I(R))\leq \ell(\overline J)$, then
\begin{align}
\bigg|\bigcup_{R=I\times J\in \frak m_2^{F}(\Omega)}
\widehat I(R)\times \overline J\bigg|
\le C|\Omega|
\label{flagm2 2d union}
\end{align}
and
\begin{align}
\sum_{R=I\times J\in \frak m_2^{F}(\Omega)}
|R|\,\omega\!\left(\frac{\ell(I)}{\ell(\widehat I(R))}\right)
\le C_\omega |\Omega|.
\label{flagm2 2d sum}
\end{align}

\smallskip
\noindent
\textbf{(ii)} For each $R=I\times J\in \frak m_1^{F}(\Omega)$, there exists a dyadic cube
$\widehat J(R)\supseteq J$ such that
$$
|(I\times \widehat J(R))\cap \Omega|
>
\frac12 |I\times \widehat J(R)|
$$
and
\begin{align}
\bigg|\bigcup_{R=I\times J\in \frak m_1^{F}(\Omega)}
I\times \widehat J(R)\bigg|
\le C|\Omega|
\label{flagm1 2d union}
\end{align}
and
\begin{align}
\sum_{R=I\times J\in \frak m_1^{F}(\Omega)}
|R|\,\omega\!\left(\frac{\ell(J)}{\ell(\widehat J(R))}\right)
\le C_\omega |\Omega|.
\label{flagm1 2d sum}
\end{align}
Here $C_\omega$ depends only on $\omega$ and on the dimensions.
\end{theorem}

Here and below, the constant $C$ in the estimates with Journ\'e decay may also depend on $\delta$.
Before proving Theorem \ref{thm Journe 2d}, we establish three facts.

If $I\subset \RR^{n_1}$ is a dyadic cube, define
$
E_I(\Omega)
:=
\bigcup
\Big\{
J\subset \RR^{n_2}:
J\ \text{dyadic},\
I\times J\subseteq \Omega,\
\ell(I)\le \ell(J)
\Big\}.
$
Moreover, for $k\ge 1$, define
$$
A_{I,k}
:=
\bigcup
\Big\{
J\subset \RR^{n_2}:
J\ \text{dyadic},\
I\times J\in \frak m_2^{F}(\Omega),\
\widehat I(J)=(I)_{k-1},\
\ell(\widehat I(J))< \ell (J)
\Big\},
$$
where $\widehat I(J)$ denotes the largest dyadic cube arising in Case (1) of the
construction above.

\begin{proposition}
\label{prop Aik 2d}
If $I$ is a dyadic cube in $\RR^{n_1}$ and $k\ge 1$, then
$$
A_{I,k}
\subseteq
\Big\{
x\in \RR^{n_2}:
\mathcal M_{\RR^{n_2}}
\chi_{E_I(\Omega)\setminus E_{(I)_k}(\Omega)}(x)>\frac14
\Big\},
$$
where $\mathcal M_{\RR^{n_2}}$ denotes the Hardy--Littlewood maximal operator on
$\RR^{n_2}$.
\end{proposition}

\begin{proof}
Take $x\in A_{I,k}$.  Then there exists a dyadic cube $J\subset \RR^{n_2}$ such that
$
I\times J\in \frak m_2^{F}(\Omega),
\
\widehat I(J)=(I)_{k-1},
\
x\in J.
$
By the definition of $E_I(\Omega)$, we have $J\subseteq E_I(\Omega)$ and
$
I\times E_I(\Omega)\subseteq \Omega.
$

On the other hand, since $(I)_{k-1}$ is the largest dyadic cube containing $I$
with $\ell((I)_{k-1})<\ell(J)$ for which
$$
|((I)_{k-1}\times J)\cap \Omega|>\frac12 |(I)_{k-1}\times J|,
$$
and by the condition of Case (1) when $\ell((I)_k)=\ell(J)$, it follows that
$
|((I)_k\times J)\cap \Omega|\le \frac12 |(I)_k\times J|.
$

Because $(I)_k\times E_{(I)_k}(\Omega)\subseteq \Omega$, we deduce
$$
|(I)_k\times J\cap (I)_k\times E_{(I)_k}(\Omega)|
\le \frac12 |(I)_k\times J|.
$$
Dividing by $|(I)_k|$ gives
$
|J\cap E_{(I)_k}(\Omega)|\le \frac12 |J|.
$
Since $J\subseteq E_I(\Omega)$, we obtain
$
|J\cap (E_I(\Omega)\setminus E_{(I)_k}(\Omega))|
\ge \frac12 |J|.
$
Hence
$$
\mathcal M_{\RR^{n_2}}
\chi_{E_I(\Omega)\setminus E_{(I)_k}(\Omega)}(x)
\ge
\frac{|J\cap (E_I(\Omega)\setminus E_{(I)_k}(\Omega))|}{|J|}
>\frac14,
$$
which proves the claim.
\end{proof}

\begin{proposition}
\label{prop partition EI 2d}
If $\Omega\subseteq \RR^{n_1}\times \RR^{n_2}$ is an open set with finite measure, then
$$
\sum_{I}|I|\,|E_I(\Omega)\setminus E_{(I)_1}(\Omega)|=|\Omega|,
$$
where the sum runs over all dyadic cubes $I\subset \RR^{n_1}$.
\end{proposition}

\begin{proof}
We first show that
$$
\Omega
=
\bigcup_{I}
I\times \big(E_I(\Omega)\setminus E_{(I)_1}(\Omega)\big).
$$

Indeed, let $(x_1,x_2)\in \Omega$.  Since $\Omega$ is open, there exists a flag dyadic rectangle
$I\times J\subset \Omega$ with $(x_1,x_2)\in I\times J$.  Then $x_2\in E_I(\Omega)$, and because
$
E_I(\Omega)\supseteq E_{(I)_1}(\Omega)\supseteq E_{(I)_2}(\Omega)\supseteq \cdots,
$
there exists a largest integer $k\ge 0$ such that
$
x_2\in E_{(I)_k}(\Omega).
$
Such an integer exists, since $x_2\in E_{(I)_k}(\Omega)$ implies that $\Omega$ contains
a rectangle $(I)_k\times J'$ with $\ell(J')\ge \ell((I)_k)$, whose measure tends to infinity with $k$,
while $|\Omega|<\infty$.

Maximality implies
$
x_2\in E_{(I)_k}(\Omega)\setminus E_{(I)_{k+1}}(\Omega),
$
and since $x_1\in I\subseteq (I)_k$, we obtain
$$
(x_1,x_2)\in (I)_k\times \big(E_{(I)_k}(\Omega)\setminus E_{(I)_{k+1}}(\Omega)\big).
$$
This proves the covering.

Conversely, by the definition of $E_I(\Omega)$ we have
$
I\times E_I(\Omega)\subseteq \Omega
$
for every dyadic cube $I$, so certainly
$
I\times \big(E_I(\Omega)\setminus E_{(I)_1}(\Omega)\big)\subseteq \Omega.
$

It remains to show that the family
$
\Big\{
I\times \big(E_I(\Omega)\setminus E_{(I)_1}(\Omega)\big)
\Big\}_{I}
$
is pairwise disjoint.  If $I$ and $I'$ are disjoint dyadic cubes, then the corresponding
product sets are disjoint.  If they are not disjoint, then one contains the other; say
$I'\subseteq I$.  Then there exists $k\ge 0$ such that $I=(I')_k$.  If $k=0$, the two cubes
coincide.  If $k\ge 1$, then
$
E_I(\Omega)=E_{(I')_k}(\Omega)\subseteq E_{(I')_1}(\Omega),
$
hence
$
E_{I'}(\Omega)\setminus E_{(I')_1}(\Omega)
\ \text{and}\ 
E_I(\Omega)\setminus E_{(I)_1}(\Omega)
$
are disjoint.  Therefore the whole family is pairwise disjoint, and summing the measures gives
$$
\sum_I |I|\,|E_I(\Omega)\setminus E_{(I)_1}(\Omega)|=|\Omega|.
$$
The proof is complete.
\end{proof}

\begin{proposition}
\label{2d EI sum}
For every $k\ge 1$ and every open set $\Omega\subseteq \RR^{n_1}\times \RR^{n_2}$ with finite measure, 
$$
\sum_I |I|
|E_I(\Omega)\setminus E_{(I)_k}(\Omega)|
\le k|\Omega|.
$$
\end{proposition}

\begin{proof}
Since
$
E_I(\Omega)\supseteq E_{(I)_1}(\Omega)\supseteq E_{(I)_2}(\Omega)\supseteq\cdots,
$
we have
\begin{align*}
&\sum_I |I||E_I(\Omega)\setminus E_{(I)_k}(\Omega)|
\le
\sum_I |I|
\sum_{j=0}^{k-1}
|E_{(I)_j}(\Omega)\setminus E_{(I)_{j+1}}(\Omega)|.
\end{align*}
Now interchange the order of summation.  Writing $I_0=(I)_j$, we obtain
\begin{align*}
&=
\sum_{I_0}
|E_{I_0}(\Omega)\setminus E_{(I_0)_1}(\Omega)|
\sum_{j=0}^{k-1}\ \sum_{I:\,(I)_j=I_0} |I|.
\end{align*}
For fixed $I_0$ and fixed $k$, the inner sum ranges over all dyadic subcubes $I\subseteq I_0$
with side length
$$
\ell(I)=2^{-j}\ell(I_0),\qquad 0\le j\le k-1.
$$
There are exactly $2^{j n_1}$ such cubes, each of measure $2^{-j n_1}|I_0|$, so
$$
\sum_{\substack{I\subseteq I_0\\ \ell(I)=2^{-j}\ell(I_0)}} \frac{|I|}{|I_0|}=1.
$$
Therefore
$$
\sum_{j=0}^{k-1}\ \sum_{I:\,(I)_j=I_0} |I|
=
|I_0|\sum_{j=0}^{k-1}1
=
k\,|I_0|.
$$
Hence, using Proposition \ref{prop partition EI 2d}, 
\begin{align*}
&\sum_I |I|
|E_I(\Omega)\setminus E_{(I)_k}(\Omega)|
\le
k
\sum_{I_0}|I_0|\,|E_{I_0}(\Omega)\setminus E_{(I_0)_1}(\Omega)|
\le k|\Omega|.
\end{align*}
The proof is complete.
\end{proof}

\begin{remark}
If $\Omega\subseteq \RR^{n_1}\times \RR^{n_2}$ is an open set with finite measure and $J\subset \RR^{n_2}$ is a dyadic cube, define
$$
A_{J,k}
:=
\bigcup
\Big\{
I\subset \RR^{n_1}:
I\ \text{dyadic},\
I\times J\in \frak m_1^{F}(\Omega),\
\widehat J(I)=(J)_{k-1}
\Big\}
$$
and
$$
E_J(\Omega)
:=
\bigcup
\Big\{
I\subset \RR^{n_1}:
I\ \text{dyadic},\
I\times J\subseteq \Omega,\
\ell(I)\le \ell(J)
\Big\}.
$$
Then similar results hold, which are: 
\begin{align}
\label{eq:Ajk 2d}
A_{J,k}
\subseteq
\Big\{
x\in \RR^{n_1}:
\mathcal M_{\RR^{n_1}}
\chi_{E_J(\Omega)\setminus E_{(J)_k}(\Omega)}(x)>\frac14
\Big\}
\end{align}
and
\begin{align}
\label{eq:Ej sum 2d}
\sum_{J\subset \RR^{n_2}} |J|
|E_J(\Omega)\setminus E_{(J)_k}(\Omega)|
\le k|\Omega|
\end{align}
for every $k\ge 1$.

These statements follow from the proofs of
Propositions~\ref{prop Aik 2d}, \ref{prop partition EI 2d}, and
\ref{2d EI sum}.  It remains only to check that
$
E_{(J)_1}\subseteq E_J
$
still holds for every $J\subset \RR^{n_2}$ under the restriction of the flag structure.

Indeed, for every $x\in E_{(J)_1}$, there exists $I\subset \RR^{n_1}$ such that 
$
x\in I,  \ \ 
I\times (J)_1\subset \Omega,  \ \ 
\ell(I)\le \ell((J)_1).
$

If $\ell(I)<\ell((J)_1)$, then $I\subset E_J$ gives $x\in E_J$. Otherwise, divide $I$ as
$$
I=\bigcup_{\widetilde I: I=(\widetilde I)_1} \widetilde I
$$
and choose the unique $\widetilde I$ in this partition that contains
$x$.  Then $\ell(\widetilde I)\leq\ell(J)$, which gives $x\in E_J$.
\end{remark}

\begin{proof}[Proof of Theorem \ref{thm Journe 2d}]
We first prove \eqref{flagm2 2d union} and \eqref{flagm2 2d sum}.

Let $R=I\times J\in \frak m_2^{F}(\Omega)$, and write
$
\ell(J)=2^{k_0}\ell(I)
$
for some $k_0\ge 0$.

\medskip
\noindent
\textbf{Case 1.}
Assume
$$
|((I)_{k_0}\times J)\cap\Omega|
\le \frac12 |(I)_{k_0}\times J|.
$$
Let $\widehat I=\widehat I(R)$ be the largest dyadic cube containing $I$ such that
$
\ell(\widehat I)<\ell(J)
\ \text{and}\ 
|\widehat I\times J\cap \Omega|>\frac12 |\widehat I\times J|.
$
Then $\widehat I=(I)_l$ for some $0\le l< k_0$.

By definition,
$
\widehat I\times J\subseteq \widetilde{\Omega},
$
and therefore
$$
\bigg|
\bigcup_{R=I\times J\in \frak m_2^{F}(\Omega),\ \text{Case 1}}
\widehat I\times J
\bigg|
\le |\widetilde{\Omega}|
\le C|\Omega|.
$$
Here, $\widetilde \Omega$ is given in \eqref{tilde omega 2 parameter}. 

To estimate the sum with the Journ\'e decay, write
\begin{align*}
&\sum_{R=I\times J\in \frak m_2^{F}(\Omega),\ \text{Case 1}}
|R|\,\omega\!\left(\frac{\ell(I)}{\ell(\widehat I)}\right)
\le
C\sum_I |I|
\sum_{k\ge0}
\omega(2^{-k})
\sum_{\substack{J:\ I\times J\in \frak m_2^{F}(\Omega)\\ \widehat I(J)=(I)_{k},\, \ell(\widehat I)< \ell(J)}}
|J|.
\end{align*}
Since the cubes $J$ occurring for a fixed pair $(I,k)$ are pairwise disjoint
(if $J\subsetneqq J'$ are two such cubes, then
$I\times (J)_1\subseteq I\times J'\subseteq \Omega$, which is a contradiction), the inner sum is
exactly $|A_{I,k+1}|$.  Hence
\begin{align*}
\sum_{R=I\times J\in \frak m_2^{F}(\Omega),\ \text{Case 1}}
|R|\,\omega\!\left(\frac{\ell(I)}{\ell(\widehat I)}\right)
&\le
C\sum_I |I|\sum_{k\ge0}\omega(2^{-k})|A_{I,k+1}|
\le
C\sum_I |I|\sum_{k\ge0}\omega(2^{-k})
|E_I\setminus E_{(I)_{k+1}}|
\le C|\Omega|,
\end{align*}
where, in the last line, we suppressed the fixed argument $\Omega$.
We used Proposition~\ref{prop Aik 2d}, the weak-type
$(1,1)$ bound for the Hardy--Littlewood maximal operator on
$\RR^{n_2}$, and Proposition~\ref{2d EI sum}.

\medskip
\noindent
\textbf{Case 2.}
Assume
$$
|((I)_{k_0}\times J)\cap \Omega|
>
\frac12 |(I)_{k_0}\times J|.
$$
We first enlarge $I$ to $(I)_{k_0}$ so that
$
\ell((I)_{k_0})=\ell(J).
$
Then we enlarge the balanced rectangle
$
(I)_{k_0}\times J
$
diagonally, namely
$
(I)_{k_0+j}\times (J)_j,\ j=1,2,\dots,
$
and let $l\ge 0$ be the largest integer such that
$$
|((I)_{k_0+l}\times (J)_l)\cap \Omega|
>
\frac12 |(I)_{k_0+l}\times (J)_l|.
$$
Set
$
\widehat I(R):=(I)_{k_0+l}.
$
Then
$
(I)_{k_0+l}\times (J)_l\subseteq \widetilde{\Omega},
$
hence
$$
\bigg|
\bigcup_{R=I\times J\in \frak m_2^{F}(\Omega),\ \text{Case 2}}
(I)_{k_0+l}\times (J)_l
\bigg|
\le |\widetilde{\Omega}|
\le C|\Omega|.
$$
This implies
\eqref{flagm2 2d union} for Case 2.

Now let $\mathfrak M_{\mathrm{den}}(\Omega)$ denote the collection of maximal balanced dyadic cubes
whose density in $\Omega$ is larger than $\frac12$, that is, sets of the form
$
Q=Q_1\times Q_2,\ \ell(Q_1)=\ell(Q_2),
$
which are maximal under inclusion among all such sets satisfying
$
|Q\cap\Omega|>\frac12|Q|.
$
These cubes are pairwise disjoint and contained in $\widetilde{\Omega}$.
However, they need not be maximal among the balanced dyadic cubes contained in
$\widetilde{\Omega}$.

If $\widehat I(R)=(I)_{k_0+l}$, then
$
(I)_{k_0}\times J\subseteq \widetilde{\Omega}
$
is a balanced dyadic cube and
$
\big((I)_{k_0}\times J\big)_l
=
(I)_{k_0+l}\times (J)_l
\in \mathfrak M_{\mathrm{den}}(\Omega)
$
by maximality of $l$, since every larger balanced dyadic cube containing it is
of the form $(I)_{k_0+l+r}\times (J)_{l+r}$ with $r\ge1$, and hence has density at most
$\frac12$ in $\Omega$.  Therefore
\begin{align*}
&\sum_{\substack{I,J:\\ I\times J\in \frak m_2^{F}(\Omega),\ \text{Case 2}\\
\ell(J)=2^{k_0}\ell(I),\ \widehat I(J)=(I)_{k_0+l}}}
|I\times J|
\le
\sum_{Q\in \mathfrak M_{\mathrm{den}}(\Omega)}
\sum_{Q=(I)_{k_0+l}\times (J)_l}
|I\times J|.
\end{align*}
For a fixed balanced dyadic cube $Q=Q_1\times Q_2$ and fixed integers $m,n\ge 0$, we have
$$
|Q|
=
\sum_{Q=(I)_m\times (J)_n}|I\times J|.
$$
Indeed, there are exactly $2^{m n_1}$ choices of $I$ with $(I)_m=Q_1$ and
$2^{n n_2}$ choices of $J$ with $(J)_n=Q_2$, while every such rectangle has volume
$
|I\times J|=2^{-m n_1}2^{-n n_2}|Q|.
$
Hence the total sum is $|Q|$.

Applying this with $m=k_0+l$ and $n=l$, we obtain
\begin{align*}
&\sum_{\substack{I,J:\\ I\times J\in \frak m_2^{F}(\Omega),\ \text{Case 2}\\
\ell(J)=2^{k_0}\ell(I),\ \widehat I(J)=(I)_{k_0+l}}}
|I\times J|
\le
\sum_{Q\in \mathfrak M_{\mathrm{den}}(\Omega)}|Q|
\mathrel{\le}
|\widetilde{\Omega}|
\le C|\Omega|.
\end{align*}

Therefore
\begin{align*}
\sum_{R=I\times J\in \frak m_2^{F}(\Omega),\ \text{Case 2}}
|R|\,\omega\!\left(\frac{\ell(I)}{\ell(\widehat I(R))}\right)
&\le
\sum_{k_0\ge0}\sum_{l\ge0}
\omega(2^{-(k_0+l)})
\sum_{\substack{I,J:\\ I\times J\in \frak m_2^{F}(\Omega),\ \text{Case 2}\\
\ell(J)=2^{k_0}\ell(I),\ \widehat I(J)=(I)_{k_0+l}}}
|I\times J|\\
&\le
C|\Omega|
\sum_{k_0\ge0}\sum_{l\ge 0}
\omega(2^{-(k_0+l)})\\
&\le C_\omega |\Omega|.
\end{align*}
Since $\omega(t)=t^\delta$ with $\delta>0$, the last double series converges.

Combining Case 1 and Case 2 proves \eqref{flagm2 2d union} and \eqref{flagm2 2d sum}.

\medskip

We now prove \eqref{flagm1 2d union} and \eqref{flagm1 2d sum}.  Let
$R=I\times J\in \frak m_1^{F}(\Omega)$.  Define $\widehat J(R)$ to be the largest dyadic cube
containing $J$ such that
$$
|I\times \widehat J(R)\cap \Omega|
>
\frac12 |I\times \widehat J(R)|.
$$
Then
$
I\times \widehat J(R)\subseteq \widetilde{\Omega},
$
and thus
$$
\bigg|
\bigcup_{R=I\times J\in \frak m_1^{F}(\Omega)}
I\times \widehat J(R)
\bigg|
\le |\widetilde{\Omega}|
\le C|\Omega|.
$$

For a fixed pair $(J,k)$, the cubes $I$ with $\widehat J(I)=(J)_k$ are pairwise disjoint.
Indeed, if $I\subsetneqq I'$ are two such cubes, then $\ell(I)<\ell(I')\le \ell(J)$ and
$(I)_1\times J\subseteq I'\times J\subseteq \Omega$, which is a contradiction.
Moreover, \eqref{eq:Ajk 2d} and \eqref{eq:Ej sum 2d} give
\begin{align*}
\sum_{R=I\times J\in \frak m_1^{F}(\Omega)}
|R|\,\omega\!\left(\frac{\ell(J)}{\ell(\widehat J(R))}\right)
&\le
C\sum_J |J|\sum_{k\ge0}
\omega(2^{-k})
\sum_{\substack{I:\ I\times J\in \frak m_1^{F}(\Omega)\\ \widehat J(I)=(J)_{k}}}|I|\\
&=
C\sum_J |J|\sum_{k\ge0}\omega(2^{-k})|A_{J,k+1}|\\
&\le
C\sum_J |J|\sum_{k\ge0}\omega(2^{-k})
|E_J(\Omega)\setminus E_{(J)_{k+1}}(\Omega)|\\
&\le C|\Omega|.
\end{align*}
This proves \eqref{flagm1 2d sum} and completes the proof.
\end{proof}

\section{\texorpdfstring{Journ\'e's lemma in the flag setting of $\RR^{n_1}\times \RR^{n_2}\times \RR^{n_3}$}{Journ\'e's lemma in the three-parameter flag setting}}\label{sec:3}
\setcounter{equation}{0}

In this section we consider flag dyadic rectangles
$
S=I\times J\times K\subset \RR^{n_1}\times \RR^{n_2}\times \RR^{n_3},
$
where $I$, $J$, and $K$ are dyadic cubes satisfying
$
\ell(I)\le \ell(J)\le \ell(K).
$

We use the three directional maximal families defined before
Theorem~\ref{thm Journe 3d intro}.

Let
$$
\mathcal M^{flag}_{(3)}f(x)
:=
\sup_{\substack{x\in I\times J\times K\\
I,J,K\ \text{dyadic}\\
\ell(I)\le \ell(J)\le \ell(K)}}
\frac{1}{|I\times J\times K|}\int_{I\times J\times K}|f(y)|\,dy
$$
be the three-parameter flag maximal function, and for every open set
$\Omega\subseteq \RR^{n_1}\times \RR^{n_2}\times \RR^{n_3}$ with finite measure, set
$$
\widetilde{\Omega}
:=
\Big\{x\in \RR^{n_1}\times \RR^{n_2}\times \RR^{n_3}:
\mathcal M^{flag}_{(3)}(\chi_\Omega)(x)>\frac12\Big\},
$$
$$
\widetilde{\widetilde{\Omega}}
:=
\Big\{x\in \RR^{n_1}\times \RR^{n_2}\times \RR^{n_3}:
\mathcal M^{flag}_{(3)}(\chi_{\widetilde{\Omega}})(x)>\frac12\Big\}.
$$
Then
$
|\widetilde{\Omega}|+|\widetilde{\widetilde{\Omega}}|\le C|\Omega|.
$

Before proving Theorem \ref{thm Journe 3d intro}, we record one auxiliary fact for
balanced two-parameter bases.

If $A\subset \RR^{n_1}$ and $B\subset \RR^{n_2}$ are dyadic cubes with
$
\ell(A)=\ell(B),
$
then we can consider $(A\times B)\times K$ as a rectangle in $\RR^{n_1+n_2}\times \RR^{n_3}$ 
and define
$$
E_{A\times B}(\Omega)
:=
\bigcup
\Big\{
K\subset \RR^{n_3}:
K\ \text{dyadic},\
A\times B\times K\subseteq \Omega,\
\ell(K)\ge \ell(A)=\ell(B)
\Big\}.
$$
We also write
$
(A\times B)_m:=(A)_m\times (B)_m,\ m\ge 0.
$
Similarly, if $B\subset \RR^{n_2}$ and $C\subset \RR^{n_3}$ are dyadic cubes with
$
\ell(B)=\ell(C),
$
then we can consider $I\times (B\times C)$ as a rectangle in $\RR^{n_1}\times \RR^{n_2+n_3}$ 
and define
$$
E_{B\times C}(\Omega)
:=
\bigcup
\Big\{
I\subset \RR^{n_1}:
I\ \text{dyadic},\
I\times B\times C\subseteq \Omega,\
\ell(I)\le \ell(B)=\ell(C)
\Big\}.
$$

Then apply Proposition \ref{2d EI sum} to $\RR^{n_1+n_2}\times \RR^{n_3}$ and \eqref{eq:Ej sum 2d} to $\RR^{n_1}\times \RR^{n_2+n_3}$, we can obtain a similar result.
\begin{proposition}
\label{prop balanced EI 3d}
For every open set
$\Omega\subseteq \RR^{n_1}\times \RR^{n_2}\times \RR^{n_3}$ with finite measure and every
$m\ge 1$,
\begin{align}
\label{eq:sum Eab 3d}
\sum_{\substack{A,B\\ \ell(A)=\ell(B)}}
|A\times B|\,
|E_{A\times B}(\Omega)\setminus E_{(A\times B)_m}(\Omega)|
\le m|\Omega|
\end{align}
and
\begin{align}
\label{eq:sum Ebc 3d}
\sum_{\substack{B,C\\ \ell(B)=\ell(C)}}
|B\times C|\,
|E_{B\times C}(\Omega)\setminus E_{(B\times C)_m}(\Omega)|
\le m|\Omega|.
\end{align}
\end{proposition}

We now begin to prove our first main result.

Before giving the details, we explain the general process.  Let $S=I\times J\times K$ be a flag
dyadic rectangle, and suppose that we enlarge $I$.  At first only $I$ grows.  Once
$\ell(I)=\ell(J)$, the flag condition forces $I$ and $J$ to grow together, and once their side
length reaches $\ell(K)$, all three cubes grow together.  The first stopping time, which is based
on the density in $\Omega$, tells us at which of these stages the enlargement stops, and this
determines how we proceed.

In part (1) of Theorem \ref{thm Journe 3d intro}, we have $S\in \frak m_3^{F}(\Omega)$, and we first
enlarge $I$.  There are three cases.
\begin{itemize}
    \item In Case 1.1, only $I$ has grown.  We fix $I$ and apply Theorem \ref{thm Journe 2d} to
    the slice in $\RR^{n_2}\times \RR^{n_3}$.  This gives a second stopping time, for $J$.
    \item In Case 1.2, $I$ and $J$ have grown to the same side length, and $K$ has not changed.  We
    divide $J$ into cubes of side length $\ell(I)$ and treat the first two directions as one
    direction in $\RR^{n_1+n_2}$.  The maximality of $K$ gives the disjointness that we need.
    \item In Case 1.3, all three directions have grown to the same side length.  No direction is
    left for slicing, and we use instead that the cubes in $\mathfrak M_{\mathrm{den}}(\Omega)$ are
    pairwise disjoint.
\end{itemize}

In part (2), we have $S\in \frak m_1^{F}(\Omega)$, and we first enlarge $J$, which does not affect
$I$.  Hence there are only two cases.  Case 2.1 is similar to Case 1.1, with $J$ fixed, and Case 2.2
is similar to Case 1.2, with the last two directions treated as one direction.

In part (3), we have $S\in \frak m_2^{F}(\Omega)$, and we first enlarge $K$.  This does not force $I$
or $J$ to grow, so the first stopping time does not lead to different cases.  We then enlarge $I$ as
in part (1), and the second stopping time gives Cases 3.1--3.3.  In Cases 3.1 and 3.2 we fix $K$ and
apply Theorem \ref{thm Journe 2d} to the slice in $\RR^{n_1}\times \RR^{n_2}$, while Case 3.3 is
similar to Case 1.3.

For a flag with more than three directions, the general process is similar.  When we enlarge the
first direction, the first stopping time tells us how many directions have grown to the same side
length.  If only the first direction has grown, then we proceed as in Case 1.1.  If all the directions
have grown to the same side length, then we proceed as in Case 1.3.  All the intermediate cases are
similar to Case 1.2: the directions that have grown to the same side length are treated as one
direction, and the remaining directions would be handled by slicing and induction.  When there are
three directions, Case 1.2 is the only intermediate case.  We do not consider longer flags here.

\begin{proof}[Proof of Theorem \ref{thm Journe 3d intro}]
We first prove \eqref{flagm3 3d union} and \eqref{flagm3 3d sum}.
Let $S=I\times J\times K\in \frak m_3^{F}(\Omega)$, and write
$
\ell(J)=2^{h_0}\ell(I),
\
\ell(K)=2^{k_0}\ell(J)
$
for some integers $h_0,k_0\ge 0$.

\medskip
\noindent
\textbf{Case 1.1:} \emph{the enlargement stops before $I$ and $J$ have the same side length.}
Assume
$$
|((I)_{h_0}\times J\times K)\cap \Omega|
\le
\frac12 |(I)_{h_0}\times J\times K|.
$$
We enlarge $I$ to the largest dyadic cube $\widehat I=\widehat I(S)$ such that
$
|\widehat I\times J\times K\cap \Omega|
>
\frac12 |\widehat I\times J\times K|
$
and
$
\ell(\widehat I)\mathrel{<} \ell(J).
$

For fixed $I$ and fixed $k\ge1$, define
$$
A_{I,k}
:=
\bigcup
\Big\{
J\times K\subset \RR^{n_2}\times \RR^{n_3}:
J,\ K\ \text{dyadic},\ 
I\times J\times K\in \frak m_3^{F}(\Omega),\
\widehat I(S)=(I)_{k-1},\
\ell(\widehat I(S))\mathrel{<} \ell(J)
\Big\}.
$$
If $I\times R\in \frak m_3^{F}(\Omega)$ with $R=J\times K$ and $\widehat I(R)=(I)_{k-1}$,
then $R\in \frak m_2^{F}(A_{I,k})$ in the flag geometry of
$\RR^{n_2}\times \RR^{n_3}$.

For $R=J\times K\in \frak m_2^{F}(A_{I,k})$, we now define an enlargement
$\overline J$ exactly as in Theorem \ref{thm Journe 2d}, now in dimensions
$n_2$ and $n_3$.

\smallskip
\noindent
\textbf{Case 1.1.a.}
If
$$
|((J)_{k_0}\times K)\cap A_{I,k}|
\le
\frac12 |(J)_{k_0}\times K|,
$$
we enlarge $J$ to the largest dyadic cube $(J)_l$, $0\le l<k_0$, such that
$
|((J)_l\times K)\cap A_{I,k}|>\frac12 |(J)_l\times K|,
$
and set
$
\overline J:=(J)_l.
$
Then $\ell(\overline J)\mathrel{<} \ell(K)$.

\smallskip
\noindent
\textbf{Case 1.1.b.}
If instead the previous condition fails, we choose the largest $l\ge 0$ such that
$$
|((J)_{k_0+l}\times (K)_l)\cap A_{I,k}|
>
\frac12 |(J)_{k_0+l}\times (K)_l|,
$$
and set
$
\overline J:=(J)_{k_0+l}.
$

The proof of Theorem \ref{thm Journe 2d} only uses that $\Omega$ is a union of flag
dyadic rectangles with finite measure, and hence it applies to $A_{I,k}$.
Applying Theorem \ref{thm Journe 2d} in the pair
$\RR^{n_2}\times \RR^{n_3}$ gives
$$
\sum_{R=J\times K\in \frak m_2^{F}(A_{I,k})}
|R|\,\omega\!\left(\frac{\ell(J)}{\ell(\overline J)}\right)
\le C |A_{I,k}|.
$$
Therefore,
\begin{align}
\sum_{S\in \frak m_3^{F}(\Omega),\ \text{Case 1.1}}
|S|\,
\omega\!\left(\frac{\ell(I)}{\ell(\widehat I)}\right)
\omega\!\left(\frac{\ell(J)}{\ell(\overline J)}\right)
&\le
C\sum_I |I|
\sum_{k\ge 1}\omega(2^{-k})
\sum_{R\in \frak m_2^{F}(A_{I,k})}
|R|\,\omega\!\left(\frac{\ell(J)}{\ell(\overline J)}\right)
\notag\\
&\le
C\sum_I |I|\sum_{k\ge1}\omega(2^{-k})|A_{I,k}|.
\label{flagm3 3d sum1-step}
\end{align}
Now define
$$
E_I(\Omega)
:=
\bigcup
\Big\{
J\times K\subset \RR^{n_2}\times \RR^{n_3}:
J,\ K\ \text{dyadic},\ 
I\times J\times K\subseteq \Omega,\ 
\ell(I)\le \ell(J)\le \ell(K)
\Big\}.
$$
Exactly as in Proposition \ref{prop Aik 2d}, one has
$$
A_{I,k}
\subseteq
\Big\{
x\in \RR^{n_2}\times \RR^{n_3}:
\mathcal M^{flag}_{(2)}
\chi_{E_I(\Omega)\setminus E_{(I)_k}(\Omega)}(x)>\frac14
\Big\},
$$
where $\mathcal M^{flag}_{(2)}$ is now taken on $\RR^{n_2}\times \RR^{n_3}$,
and exactly as in Proposition \ref{2d EI sum}, one has
$$
\sum_I |I|\sum_{k\ge1}\omega(2^{-k})
|E_I(\Omega)\setminus E_{(I)_k}(\Omega)|
\le C|\Omega|.
$$
Hence, by the $L^2$ estimate for $\mathcal M^{flag}_{(2)}$, \eqref{flagm3 3d sum1-step} yields
\begin{align}
\sum_{S\in \frak m_3^{F}(\Omega),\ \text{Case 1.1}}
|S|\,
\omega\!\left(\frac{\ell(I)}{\ell(\widehat I)}\right)
\omega\!\left(\frac{\ell(J)}{\ell(\overline J)}\right)
\le C|\Omega|.
\label{flagm3 3d sum1}
\end{align}

We further enlarge $J$ inside $\widetilde \Omega$.  Since
$\widehat I\times J\times K\subseteq \widetilde{\Omega}$, we define
$\widehat J$ by the same two alternatives:
if
$$
|\widehat I\times (J)_{k_0}\times K\cap \widetilde \Omega|
\le \frac12 |\widehat I\times (J)_{k_0}\times K|,
$$
let $\widehat J$ be the largest dyadic cube containing $J$ with $\ell(\widehat J)<\ell(K)$ such that
$
|\widehat I\times \widehat J\times K\cap \widetilde \Omega|
>
\frac12 |\widehat I\times \widehat J\times K|;
$
otherwise choose the largest $l\ge0$ such that
$
|\widehat I\times (J)_{k_0+l}\times (K)_l\cap \widetilde \Omega|
>
\frac12 |\widehat I\times (J)_{k_0+l}\times (K)_l|
$
and set
$
\widehat J:=(J)_{k_0+l}.
$
We now set $\overline K=K$ in the first alternative and
$\overline K=(K)_l$ in the second one.

Then
$
\widehat I\times \widehat J\times \overline K\subseteq \widetilde{\widetilde \Omega},
$
so
$$
\bigg|
\bigcup_{S\in \frak m_3^{F}(\Omega),\ \text{Case 1.1}}
\widehat I\times \widehat J\times \overline K
\bigg|
\le |\widetilde{\widetilde \Omega}|
\le C|\Omega|.
$$

To complete the estimate for Case 1.1, it suffices to prove
$
|\overline J|\le |\widehat J|.
$
Since $\omega$ is increasing, this will imply
$$
\omega\!\left(\frac{\ell(J)}{\ell(\widehat J)}\right)
\le
\omega\!\left(\frac{\ell(J)}{\ell(\overline J)}\right),
$$
and then \eqref{flagm3 3d sum1} gives the desired bound with Journ\'e decay.

If $\overline J$ is given by Case 1.1.a and $\ell(\widehat J)\ge \ell(K)$, the claim is
immediate.  If instead $\ell(\widehat J)\mathrel{<} \ell(K)$, then
$
(I)_{k-1}\times A_{I,k}\subseteq \widetilde{\Omega},
$
and therefore
\begin{align*}
|\widehat I\times \overline J\times K\cap \widetilde{\Omega}|
\ge |(I)_{k-1}\times \overline J\times K\cap (I)_{k-1}\times A_{I,k}|
= |(I)_{k-1}|\, |\overline J\times K\cap A_{I,k}|
>\frac12 |\widehat I\times \overline J\times K|.
\end{align*}
By maximality of $\widehat J$, this implies $\overline J\subseteq \widehat J$.

If $\overline J$ is given by Case 1.1.b, then similarly
\begin{align*}
|\widehat I\times (J)_{k_0+l}\times (K)_l\cap \widetilde{\Omega}|
&\ge |(I)_{k-1}|\, |(J)_{k_0+l}\times (K)_l\cap A_{I,k}|
>\frac12 |\widehat I\times (J)_{k_0+l}\times (K)_l|,
\end{align*}
and the same inequality holds with $l$ replaced by $0$, so that
$\widehat J$ is given by the second alternative;
hence $\widehat J=(J)_{k_0+l_1}$ for some $l_1\ge l$, and again
$
J\subseteq \overline J\subseteq \widehat J.
$
Thus $|\overline J|\le |\widehat J|$, and Case 1.1 is proved.

\medskip
\noindent
\textbf{Case 1.2:} \emph{$I$ and $J$ reach the same side length, but the enlargement stops before they reach $\ell(K)$.}
Assume
$$
|((I)_{h_0}\times J\times K)\cap \Omega|
>
\frac12 |(I)_{h_0}\times J\times K|
$$
but
$$
|((I)_{h_0+k_0}\times (J)_{k_0}\times K)\cap \Omega|
\le
\frac12 |(I)_{h_0+k_0}\times (J)_{k_0}\times K|.
$$
Choose the largest $l$, $0\le l<k_0$, such that
$
|((I)_{h_0+l}\times (J)_l\times K)\cap \Omega|
>
\frac12 |(I)_{h_0+l}\times (J)_l\times K|.
$
Set
$
\widehat I:=(I)_{h_0+l},
\ 
\widehat J:=(J)_l,\ \overline K:=K.
$
Then $l<k_0$, and
$
\ell(\widehat I)=\ell(\widehat J)<\ell(K).
$
Moreover,
$
\widehat I\times \widehat J\times K\subseteq \widetilde{\Omega},
$
hence
$$
\bigg|
\bigcup_{S\in \frak m_3^{F}(\Omega),\ \text{Case 1.2}}
\widehat I\times \widehat J\times K
\bigg|
\le |\widetilde{\Omega}|
\le C|\Omega|.
$$

We now estimate the sum with the Journ\'e decay.  We have
\begin{align}
&\sum_{S\in \frak m_3^{F}(\Omega),\ \text{Case 1.2}}
|S|\,
\omega\!\left(\frac{\ell(I)}{\ell(\widehat I)}\right)
\omega\!\left(\frac{\ell(J)}{\ell(\widehat J)}\right)
\notag\\
&\le
\sum_{h_0\ge 0}\sum_{l\ge 0}
\omega(2^{-(h_0+l)})\omega(2^{-l})
\sum_I |I|
\sum_{\ell(J)=2^{h_0}\ell(I)}|J|
\sum_{\substack{K:\\
I\times J\times K\in \frak m_3^{F}(\Omega),\ \text{Case 1.2}\\
\widehat I(J\times K)=(I)_{h_0+l},\ \ell(K)\ge 2^l\ell(J)}}
|K|.
\label{flagm3 3d sum2}
\end{align}

Fix $I$ and $J$, and let $\widetilde J\subset J$ be any dyadic cube such that
$
J=(\widetilde J)_{h_0}.
$
Then
$
\ell(\widetilde J)=\ell(I).
$
Define
$$
E_{I\times \widetilde J}(\Omega)
:=
\bigcup
\Big\{
K\subset \RR^{n_3}:
K\ \text{dyadic},\ 
I\times \widetilde J\times K\subseteq \Omega,\ 
\ell(K)\ge \ell (\widetilde J)=\ell(I)
\Big\}.
$$
We claim that
\begin{align}
\Bigg|
\bigcup_{\substack{K:\\
I\times J\times K\in \frak m_3^{F}(\Omega),\ \text{Case 1.2}\\
\widehat I(J\times K)=(I)_{h_0+l},\ \ell(K)\ge 2^l\ell(J)}}
K
\Bigg|
\le
C\,|E_{I\times \widetilde J}(\Omega)\setminus E_{(I\times \widetilde J)_{h_0+l+1}}(\Omega)|.
\label{claim 1}
\end{align}

To prove this, let $K$ be as above.  Then
$
(I)_{h_0+l+1}\times (J)_{l+1}\times E_{(I)_{h_0+l+1}\times (J)_{l+1}}(\Omega)\subseteq \Omega,
$
and
\begin{align*}
&|(I)_{h_0+l+1}\times (J)_{l+1}|\,|K\cap E_{(I)_{h_0+l+1}\times (J)_{l+1}}(\Omega)|\\
&=
|(I)_{h_0+l+1}\times (J)_{l+1}\times K
\cap
(I)_{h_0+l+1}\times (J)_{l+1}\times E_{(I)_{h_0+l+1}\times (J)_{l+1}}(\Omega)|\\
&\le
|(I)_{h_0+l+1}\times (J)_{l+1}\times K\cap \Omega|\\
&\le
\frac12 |(I)_{h_0+l+1}\times (J)_{l+1}\times K|.
\end{align*}
Hence
$
|K\cap E_{(I)_{h_0+l+1}\times (J)_{l+1}}(\Omega)|\le \frac12 |K|.
$

On the other hand,
$
I\times \widetilde J\times K\subseteq I\times J\times K\subseteq \Omega,
$
so
$
K\subseteq E_{I\times \widetilde J}(\Omega).
$
Since $(\widetilde J)_{h_0+l+1}=(J)_{l+1}$, we obtain
$$
|K\cap (E_{I\times \widetilde J}(\Omega)\setminus E_{(I\times \widetilde J)_{h_0+l+1}}(\Omega))|
\ge
\frac12 |K|.
$$
Therefore
$$
K\subseteq
\Big\{
x\in \RR^{n_3}:
\mathcal M_{\RR^{n_3}}
\chi_{E_{I\times \widetilde J}(\Omega)\setminus E_{(I\times \widetilde J)_{h_0+l+1}}(\Omega)}(x)>\frac14
\Big\},
$$
and the weak-type $(1,1)$ estimate for
$\mathcal M_{\RR^{n_3}}$ gives \eqref{claim 1}.

For fixed $I$, $J$ and $l$, the cubes $K$ in \eqref{claim 1} are pairwise disjoint.
Indeed, if $K\subsetneqq K'$ are two such cubes, then
$
I\times J\times (K)_1\subseteq I\times J\times K'\subseteq \Omega,
$
which is a contradiction.
Using \eqref{claim 1} and \eqref{eq:sum Eab 3d}, we now estimate
the inner sum in \eqref{flagm3 3d sum2}
by dividing $J$ into $\widetilde J$ satisfying
\[
        J=(\widetilde J)_{h_0},
        \qquad
        \ell(\widetilde J)=\ell(I).
\]
And hence
\begin{equation}
\label{eq:complete-J-partition-3d}
        |J|
        =
        \sum_{\widetilde J:\,
              J=(\widetilde J)_{h_0}}
        |\widetilde J|.
\end{equation}
Thus,
\begin{align*}
\sum_{S\in \frak m_3^{F}(\Omega),\ \text{in Case 1.2 with fixed }h_0,\,l} |S|
&\le
\sum_I |I|
\sum_{J:\,\ell(J)=2^{h_0}\ell(I)}|J|
\sum_{\substack{K:\\
I\times J\times K\in \frak m_3^{F}(\Omega),\ \text{Case 1.2}\\
\widehat I(J\times K)=(I)_{h_0+l},\ \ell(K)\ge 2^l\ell(J)}} |K|\\
&\le\sum_I |I|
\sum_{J:\,\ell(J)=2^{h_0}\ell(I)}
\sum_{\widetilde J:\,J=(\widetilde J)_{h_0}} |\widetilde J|
\sum_{\substack{K:\\
I\times J\times K\in \frak m_3^{F}(\Omega),\ \text{Case 1.2}\\
\widehat I(J\times K)=(I)_{h_0+l},\ \ell(K)\ge 2^l\ell(J)}} |K|\\
&\le
C\sum_I 
\sum_{\widetilde J: \ell(\widetilde J)=\ell(I)}
|I\times\widetilde J|\,
|E_{I\times \widetilde J}(\Omega)\setminus E_{(I\times \widetilde J)_{h_0+l+1}}(\Omega)|\\
&\le
C\,
\sum_{\ell(I)=\ell(\widetilde J)}
|I\times \widetilde J|\,
|E_{I\times \widetilde J}(\Omega)\setminus E_{(I\times \widetilde J)_{h_0+l+1}}(\Omega)|\\
&\le
C\,(h_0+l+1)|\Omega|,
\end{align*}
where in the last inequality we use  \eqref{eq:sum Eab 3d}.

Substituting the above inequality into \eqref{flagm3 3d sum2}, we get
\begin{align*}
&\sum_{S\in \frak m_3^{F}(\Omega),\ \text{Case 1.2}}
|S|\,
\omega\!\left(\frac{\ell(I)}{\ell(\widehat I)}\right)
\omega\!\left(\frac{\ell(J)}{\ell(\widehat J)}\right)
\le
C|\Omega|
\sum_{h_0=0}^{\infty}\sum_{l=0}^{\infty}
\omega(2^{-(h_0+l)})\omega(2^{-l})(h_0+l+1).
\end{align*}
For $\omega(t)=t^\delta$, this is
$$
C|\Omega|
\sum_{h_0,l\ge0}
2^{-(h_0+l)\delta}2^{-l\delta}(h_0+l+1),
$$
which converges provided
$
\delta>0.
$
Thus
$$
\sum_{S\in \frak m_3^{F}(\Omega),\ \text{Case 1.2}}
|S|\,
\omega\!\left(\frac{\ell(I)}{\ell(\widehat I)}\right)
\omega\!\left(\frac{\ell(J)}{\ell(\widehat J)}\right)
\le C|\Omega|.
$$

In fact, the diagonal enlargement process guarantees that the decay provided by $\ell(J)/\ell(\widehat J)$ is unnecessary here, since $\ell(I)/\ell(\widehat I)$ already supplies sufficient decay. Consequently, we obtain a stronger estimate than \eqref{flagm3 3d sum} in this case, namely,
$$
\sum_{S\in \frak m_3^{F}(\Omega),\ \text{Case 1.2}}
|S|\,
\omega\!\left(\frac{\ell(I)}{\ell(\widehat I)}\right)
\le C|\Omega|.
$$

\noindent
\textbf{Case 1.3:} \emph{all three directions reach the same side length.}
Assume

$$
|((I)_{h_0}\times J\times K)\cap \Omega|
>
\frac12 |(I)_{h_0}\times J\times K|
$$
and
$$
|((I)_{h_0+k_0}\times (J)_{k_0}\times K)\cap \Omega|
>
\frac12 |(I)_{h_0+k_0}\times (J)_{k_0}\times K|.
$$
We then choose the largest $l\ge 0$ such that
$$
|((I)_{h_0+k_0+l}\times (J)_{k_0+l}\times (K)_l)\cap \Omega|
>
\frac12 |(I)_{h_0+k_0+l}\times (J)_{k_0+l}\times (K)_l|.
$$
Set
$
\widehat I=(I)_{h_0+k_0+l},
\ 
\widehat J=(J)_{k_0+l},
\ 
\overline K=(K)_l.
$
Then
$
\ell(\widehat I)=\ell(\widehat J)=\ell(\overline K),
$
and
$
\widehat I\times \widehat J\times \overline K\subseteq \widetilde{\Omega},
$
so
$$
\bigg|
\bigcup_{S\in \frak m_3^{F}(\Omega),\ \text{Case 1.3}}
\widehat I\times \widehat J\times \overline K
\bigg|
\le |\widetilde{\Omega}|
\le C|\Omega|.
$$

Let $\mathfrak M_{\mathrm{den}}(\Omega)$ denote the family of maximal balanced dyadic cubes
whose density in $\Omega$ is larger than $\frac12$, that is, sets of the form
$$
Q=Q_1\times Q_2\times Q_3,
\qquad
\ell(Q_1)=\ell(Q_2)=\ell(Q_3),
$$
which are maximal under inclusion among all such sets satisfying
$
|Q\cap\Omega|>\frac12|Q|.
$
These cubes are pairwise disjoint and contained in $\widetilde{\Omega}$.
As in Section \ref{sec:2}, if
$
\widehat I\times \widehat J\times \overline K
=
(I)_{h_0+k_0+l}\times (J)_{k_0+l}\times (K)_l,
$
then this balanced cube belongs to $\mathfrak M_{\mathrm{den}}(\Omega)$
by maximality of $l$.

For a fixed balanced dyadic cube $Q=Q_1\times Q_2\times Q_3$
and fixed integers
$a,b,c\ge0$, one has
$$
|Q|
=
\sum_{Q=(I)_a\times (J)_b\times (K)_c}
|I\times J\times K|.
$$
Indeed, there are $2^{a n_1}$ choices of $I$, $2^{b n_2}$ choices of $J$, and
$2^{c n_3}$ choices of $K$, while each such product rectangle has measure
$2^{-a n_1}2^{-b n_2}2^{-c n_3}|Q|$.

Therefore,
\begin{align*}
&\sum_{S\in \frak m_3^{F}(\Omega),\ \text{Case 1.3}}
|S|\,\omega\!\left(\frac{\ell(I)}{\ell(\widehat I)}\right)
\omega\!\left(\frac{\ell(J)}{\ell(\widehat J)}\right)\\
&\le
\sum_{h_0,k_0,l\ge0}
\omega(2^{-(h_0+k_0+l)})
\omega(2^{-(k_0+l)})
\sum_{Q\in \mathfrak M_{\mathrm{den}}(\Omega)}
\sum_{Q=(I)_{h_0+k_0+l}\times (J)_{k_0+l}\times (K)_l}
|I\times J\times K|\\
&=
\sum_{h_0,k_0,l\ge0}
\omega(2^{-(h_0+k_0+l)})
\omega(2^{-(k_0+l)})
\sum_{Q\in \mathfrak M_{\mathrm{den}}(\Omega)}|Q|\\
&\le
C|\Omega|
\sum_{h_0,k_0,l\ge0}
2^{-(h_0+k_0+l)\delta}2^{-(k_0+l)\delta}\\
&\le C|\Omega|.
\end{align*}
Thus Case 1.3 is proved.

Moreover, as in Case 1.2, the diagonal enlargement process leads to a stronger estimate than \eqref{flagm3 3d sum} in this case, namely,
$$
\sum_{S\in \frak m_3^{F}(\Omega),\ \text{Case 1.3}}
|S|\,
\omega\!\left(\frac{\ell(I)}{\ell(\widehat I)}\right)
\le C|\Omega|.
$$

Combining Cases 1.1--1.3 yields \eqref{flagm3 3d union} and \eqref{flagm3 3d sum}.

\bigskip

We next prove \eqref{flagm1 3d union} and \eqref{flagm1 3d sum}.
Let $S=I\times J\times K\in \frak m_1^{F}(\Omega)$, and write
$
\ell(K)=2^{k_0}\ell(J).
$

\medskip
\noindent
\textbf{Case 2.1:} \emph{the enlargement stops before $J$ and $K$ have the same side length.}
Assume
$$
|I\times (J)_{k_0}\times K\cap \Omega|
\le
\frac12 |I\times (J)_{k_0}\times K|.
$$
Choose the largest dyadic cube $\widehat J=\widehat J(S)\supseteq J$ with $\ell(\widehat J)<\ell(K)$ such that
$
|I\times \widehat J\times K\cap \Omega|
>
\frac12 |I\times \widehat J\times K|.
$

For fixed $J$ and $k\ge1$, define
$$
A_{J,k}
:=
\bigcup
\Big\{
I\times K\subset \RR^{n_1}\times \RR^{n_3}:
I,\ K\ \text{dyadic},\ 
I\times J\times K\in \frak m_1^{F}(\Omega),\
\widehat J(S)=(J)_{k-1},\ 
\ell(\widehat J)\mathrel{<}\ell(K)
\Big\}.
$$

For fixed $J$, $K$ and $k$, the cubes $I$ such that
$I\times J\times K\in \frak m_1^{F}(\Omega)$ and $\widehat J=(J)_{k-1}$ are pairwise disjoint.
Indeed, if $I\subsetneqq I'$ are two such cubes, then $\ell(I)<\ell(I')\le \ell(J)$ and
$
(I)_1\times J\times K\subseteq I'\times J\times K\subseteq \Omega,
$
which is a contradiction.  This is the only property of maximality used in the proof of
Theorem \ref{thm Journe 2d} (ii).

Inside $A_{J,k}$ we therefore apply the two-parameter theorem from Section \ref{sec:2},
now in dimensions $(n_1,n_3)$, to obtain an enlargement $\overline K\supseteq K$
such that
$$
\sum_{\substack{I\times K:\ I\times J\times K\in \frak m_1^{F}(\Omega)\\ \widehat J(S)=(J)_{k-1},\ \ell(\widehat J)<\ell(K)}}
|I\times K|\,\omega\!\left(\frac{\ell(K)}{\ell(\overline K)}\right)
\le C |A_{J,k}|.
$$
Then
\begin{align*}
\sum_{S\in \frak m_1^{F}(\Omega),\ \text{Case 2.1}}
|S|\,
\omega\!\left(\frac{\ell(J)}{\ell(\widehat J)}\right)
\omega\!\left(\frac{\ell(K)}{\ell(\overline K)}\right)
&\le
C\sum_J |J|\sum_{k\ge1}\omega(2^{-k})
\sum_{\substack{I\times K:\ I\times J\times K\in \frak m_1^{F}(\Omega)\\ \widehat J(S)=(J)_{k-1},\ \ell(\widehat J)<\ell(K)}}
|I\times K|\,\omega\!\left(\frac{\ell(K)}{\ell(\overline K)}\right)\\
&\le
C\sum_J |J|\sum_{k\ge1}\omega(2^{-k})|A_{J,k}|.
\end{align*}
As in Section \ref{sec:2}, if
$$
E_J(\Omega)
:=
\bigcup
\Big\{
I\times K\subset \RR^{n_1}\times \RR^{n_3}:
I,\ K\ \text{dyadic},\ 
I\times J\times K\subseteq \Omega
\Big\},
$$
then
$$
A_{J,k}
\subseteq
\Big\{
x\in \RR^{n_1}\times \RR^{n_3}:
\mathcal M^{flag}_{(2)}
\chi_{E_J(\Omega)\setminus E_{(J)_k}(\Omega)}(x)>\frac14
\Big\},
$$
and therefore, as in Case 1.1,
$$
\sum_{S\in \frak m_1^{F}(\Omega),\ \text{Case 2.1}}
|S|\,
\omega\!\left(\frac{\ell(J)}{\ell(\widehat J)}\right)
\omega\!\left(\frac{\ell(K)}{\ell(\overline K)}\right)
\le C|\Omega|.
$$

We now enlarge $K$ inside $\widetilde{\Omega}$, letting $\widehat K$ be the
largest dyadic cube containing $K$ such that
$$
|I\times \widehat J\times \widehat K\cap \widetilde{\Omega}|
>
\frac12 |I\times \widehat J\times \widehat K|.
$$
By the same comparison argument as in Case 1.1, one gets
$
|\overline K|\le |\widehat K|,
$
hence
$$
\omega\!\left(\frac{\ell(K)}{\ell(\widehat K)}\right)
\le
\omega\!\left(\frac{\ell(K)}{\ell(\overline K)}\right).
$$
Therefore,
$$
\sum_{S\in \frak m_1^{F}(\Omega),\ \text{Case 2.1}}
|S|\,
\omega\!\left(\frac{\ell(J)}{\ell(\widehat J)}\right)
\omega\!\left(\frac{\ell(K)}{\ell(\widehat K)}\right)
\le C|\Omega|.
$$
Also
$
I\times \widehat J\times \widehat K\subseteq \widetilde{\widetilde\Omega},
$
so
$$
\bigg|
\bigcup_{S\in \frak m_1^{F}(\Omega),\ \text{Case 2.1}}
I\times \widehat J\times \widehat K
\bigg|
\le C|\Omega|.
$$

\medskip
\noindent
\textbf{Case 2.2:} \emph{$J$ and $K$ reach the same side length.}
Assume
$$
|I\times (J)_{k_0}\times K\cap\Omega|
>
\frac12 |I\times (J)_{k_0}\times K|.
$$
Let $l\ge0$ be the largest integer such that
$$
|I\times (J)_{k_0+l}\times (K)_l\cap \Omega|
>
\frac12 |I\times (J)_{k_0+l}\times (K)_l|.
$$
Set
$
\widehat J=(J)_{k_0+l},
\ 
\widehat K=(K)_l.
$
Then
$
I\times \widehat J\times \widehat K\subseteq \widetilde{\Omega},
$
and therefore
$$
\bigg|
\bigcup_{S\in \frak m_1^{F}(\Omega),\ \text{Case 2.2}}
I\times \widehat J\times \widehat K
\bigg|
\le C|\Omega|.
$$

To estimate the sum with the Journ\'e decay, we have
\begin{align}
&\sum_{S\in \frak m_1^{F}(\Omega),\ \text{Case 2.2}}
|S|\,
\omega\!\left(\frac{\ell(J)}{\ell(\widehat J)}\right)
\omega\!\left(\frac{\ell(K)}{\ell(\widehat K)}\right)
\notag\\
&\le
\sum_{k_0\ge 0}\sum_{l\ge 0}
\omega(2^{-(k_0+l)})\omega(2^{-l})
\sum_J |J|
\sum_{\ell(K)=2^{k_0}\ell(J)}|K|
\sum_{\substack{I:\\
I\times J\times K\in \frak m_1^{F}(\Omega),\ \text{Case 2.2}\\
\widehat J(I\times J\times K)=(J)_{k_0+l}}}
|I|.
\end{align}

For each $I\times J\times K\in \frak m_1^{F}(\Omega)$ satisfying $\ell(K)=2^{k_0}\ell(J)$ and  $\widehat J(I\times J\times K)=(J)_{k_0+l}$  with $k_0$ and $l$ fixed, 
partition $K$ into all dyadic cubes $\widetilde K$ satisfying
\[
        K=(\widetilde K)_{k_0},
        \qquad
        \ell(\widetilde K)=\ell(J).
\]
Thus
\begin{equation}
\label{eq:complete-K-partition-3d}
        |K|
        =
        \sum_{\widetilde K:\,
              K=(\widetilde K)_{k_0}}
        |\widetilde K|
\end{equation}
and by the definition of $E_{J\times\widetilde K}(\Omega)$ and the maximality of $l$ we have
\[
I\subseteq E_{J\times\widetilde K}(\Omega)
\quad
\text{and}
\quad
| I\times (J\times\widetilde K)_{k_0+l+1}\cap \Omega|
\le \frac 12 |I\times (J\times\widetilde K)_{k_0+l+1}|.
\]
As in Case 2.1, for fixed $J$, $K$ and $l$, these cubes $I$ are pairwise disjoint.
Then a similar argument to obtain \eqref{claim 1} gives
\begin{align}
\label{eq:case-22-I-sum}
\sum_{\substack{I:\\
I\times J\times K\in \frak m_1^{F}(\Omega),\ \text{Case 2.2}\\
\widehat J(I\times J\times K)=(J)_{k_0+l}}}
|I|
\le
C\,|E_{J\times \widetilde K}(\Omega)\setminus E_{(J\times \widetilde K)_{k_0+l+1}}(\Omega)|.
\end{align}

Using the complete partition
\eqref{eq:complete-K-partition-3d}, then
\eqref{eq:case-22-I-sum}, and finally \eqref{eq:sum Ebc 3d}, we obtain
\begin{align*}
\sum_{S\in \frak m_1^{F}(\Omega),\ \text{in Case 2.2 with fixed }k_0,\,l} |S|
&\le
\sum_J |J|
\sum_{\ell(K)=2^{k_0}\ell(J)}|K|
\sum_{\substack{I:\\
I\times J\times K\in \frak m_1^{F}(\Omega),\ \text{Case 2.2}\\
\widehat J(I\times J\times K)=(J)_{k_0+l}}}
|I|\\
&\lesssim
\sum_{\substack{J,\widetilde K\\
                  \ell(J)=\ell(\widetilde K)}}
 |J\times\widetilde K|
 |E_{J\times \widetilde K}(\Omega)\setminus E_{(J\times \widetilde K)_{k_0+l+1}}(\Omega)|
\lesssim (k_0+l+1)|\Omega|.
\end{align*}
Thus, we conclude that
\begin{align*}
\sum_{S\in \frak m_1^{F}(\Omega),\ \text{Case 2.2}}
|S|\,
\omega\!\left(\frac{\ell(J)}{\ell(\widehat J)}\right)
\omega\!\left(\frac{\ell(K)}{\ell(\widehat K)}\right)
&\leq
C|\Omega|
\sum_{k_0\geq0}\sum_{l\geq0}
(k_0+l+1)
\omega(2^{-(k_0+l)})
\omega(2^{-l})\\
&\leq
C|\Omega|
\sum_{k_0,l\geq0}
(k_0+l+1)
2^{-\delta(k_0+l)}
2^{-\delta l}\\
&\leq C_\delta|\Omega|.
\end{align*}
The last series converges for every $\delta>0$.

The same argument with the second decay factor omitted gives
\begin{align*}
&\sum_{S\in \frak m_1^{F}(\Omega),\ \text{Case 2.2}}
|S|\,
\omega\!\left(\frac{\ell(J)}{\ell(\widehat J)}\right)
\leq
C|\Omega|
\sum_{k_0,l\geq0}
(k_0+l+1)2^{-\delta(k_0+l)}
\leq C_\delta|\Omega|.
\end{align*}

Combining Cases 2.1 and 2.2 proves \eqref{flagm1 3d union} and
\eqref{flagm1 3d sum}.

\bigskip

Finally, we prove \eqref{flagm2 3d union} and \eqref{flagm2 3d sum}.

Let $S=I\times J\times K\in \frak m_2^{F}(\Omega)$, and write
$
\ell(J)=2^{h_0}\ell(I),
\ 
\ell(K)=2^{k_0}\ell(J).
$
We first enlarge $K$ to the largest dyadic cube
$
\widehat K=(K)_l
$
such that
$
|I\times J\times \widehat K\cap \Omega|
>
\frac12 |I\times J\times \widehat K|.
$
Then
$
I\times J\times \widehat K\subseteq \widetilde{\Omega},
$
and we split the analysis of $I\times J\times \widehat K$ into three cases.

\medskip
\noindent
\textbf{Case 3.1:} \emph{the enlargement stops before $I$ and $J$ have the same side length.}
Assume
$$
|(I)_{h_0}\times J\times \widehat K\cap \widetilde\Omega|
\le
\frac12 |(I)_{h_0}\times J\times \widehat K|.
$$
Let $\widehat I=(I)_k$ be the largest dyadic cube containing $I$ with $\ell(\widehat I)<\ell(J)$ such that
$$
|(I)_k\times J\times \widehat K\cap \widetilde\Omega|
>
\frac12 |(I)_k\times J\times \widehat K|.
$$
Set $\overline J=J$.
Then $\ell(\widehat I)\mathrel{<} \ell(J)$ and
$$
\bigg|
\bigcup_{S\in \frak m_2^{F}(\Omega),\ \text{Case 3.1}}
\widehat I\times J\times \widehat K
\bigg|
\le C|\Omega|.
$$

Now fix $K$ and $l$ and define
$$
A_{K,l}
:=
\bigcup
\Big\{
I\times J\subset \RR^{n_1}\times \RR^{n_2}:
I,\ J \text{ dyadic},\ 
I\times J\times K\in \frak m_2^{F}(\Omega),\
\widehat K=(K)_{l-1}
\Big\}.
$$

As in Case 2.1, for fixed $I$, $K$ and $l$, the cubes $J$ such that
$I\times J\times K\in \frak m_2^{F}(\Omega)$ and $\widehat K=(K)_{l}$ are pairwise disjoint,
since $\ell(J)\le \ell(K)$.

Therefore, applying Theorem \ref{thm Journe 2d} in dimensions $(n_1,n_2)$ to the set
$A_{K,l+1}$, we obtain an enlargement $\overline I\supseteq I$ such that
$$
\sum_{\substack{I\times J:\ I\times J\times K\in \frak m_2^{F}(\Omega)\\ \widehat K=(K)_{l}}}
|I\times J|\,\omega\!\left(\frac{\ell(I)}{\ell(\overline I)}\right)
\le C |A_{K,l+1}|.
$$
The alternative corresponding to the diagonal balanced
enlargement cannot occur here, because
$
|((I)_{h_0}\times J)\cap A_{K,l+1}|>\frac12 |(I)_{h_0}\times J|
$
would give
$
|(I)_{h_0}\times J\times \widehat K\cap \widetilde\Omega|
>
\frac12 |(I)_{h_0}\times J\times \widehat K|.
$
Therefore, by the maximality of $\widehat I$ as in Case 1.1, the
resulting enlargement satisfies
$
|\overline I|\le |\widehat I|.
$
Hence
$$
\omega\!\left(\frac{\ell(I)}{\ell(\widehat I)}\right)
\le
\omega\!\left(\frac{\ell(I)}{\ell(\overline I)}\right),
$$
and we have
\begin{align*}
\sum_{S\in \frak m_2^{F}(\Omega),\ \text{Case 3.1}}
|S|\,
\omega\!\left(\frac{\ell(I)}{\ell(\widehat I)}\right)
\omega\!\left(\frac{\ell(K)}{\ell(\widehat K)}\right)
&\le
C\sum_K |K|\sum_{l\ge0}\omega(2^{-l})
\sum_{\substack{I\times J:\ I\times J\times K\in \frak m_2^{F}(\Omega)\\ \widehat K=(K)_{l}}}
|I\times J|\,\omega\!\left(\frac{\ell(I)}{\ell(\overline I)}\right)\\
&\le
C\sum_K |K|\sum_{l\ge0}\omega(2^{-l})|A_{K,l+1}|.
\end{align*}
As in Case 2.1, if
$$
E_K(\Omega)
:=
\bigcup
\Big\{
I\times J\subset \RR^{n_1}\times \RR^{n_2}:
I,\ J\ \text{dyadic},\ 
I\times J\times K\subseteq \Omega
\Big\},
$$
then
$$
A_{K,l+1}
\subseteq
\Big\{
x\in \RR^{n_1}\times \RR^{n_2}:
\mathcal M^{flag}_{(2)}
\chi_{E_K(\Omega)\setminus E_{(K)_{l+1}}(\Omega)}(x)>\frac14
\Big\},
$$%
and therefore
$$
\sum_{S\in \frak m_2^{F}(\Omega),\ \text{Case 3.1}}
|S|\,
\omega\!\left(\frac{\ell(I)}{\ell(\widehat I)}\right)
\omega\!\left(\frac{\ell(K)}{\ell(\widehat K)}\right)
\le C|\Omega|.
$$

\medskip
\noindent
\textbf{Case 3.2:} \emph{$I$ and $J$ reach the same side length, but the enlargement stops before they reach $\ell(\widehat K)$.}
Assume
$$
|(I)_{h_0}\times J\times \widehat K\cap \widetilde\Omega|
>
\frac12 |(I)_{h_0}\times J\times \widehat K|
$$
but
$$
|(I)_{h_0+k_0+l}\times (J)_{k_0+l}\times \widehat K\cap \widetilde\Omega|
\le
\frac12 |(I)_{h_0+k_0+l}\times (J)_{k_0+l}\times \widehat K|.
$$
Choose the largest $k$, $0\le k<k_0+l$, such that
$$
|(I)_{h_0+k}\times (J)_k\times \widehat K\cap \widetilde\Omega|
>
\frac12 |(I)_{h_0+k}\times (J)_k\times \widehat K|.
$$
Set
$
\widehat I=(I)_{h_0+k},
\ 
\overline J=(J)_k.
$
Then
$
\ell(\widehat I)=\ell(\overline J)\mathrel{<} \ell(\widehat K),
$
and
$
\widehat I\times \overline J\times \widehat K\subseteq \widetilde{\widetilde\Omega}.
$
Thus
$$
\bigg|
\bigcup_{S\in \frak m_2^{F}(\Omega),\ \text{Case 3.2}}
\widehat I\times \overline J\times \widehat K
\bigg|
\le C|\Omega|.
$$

Again we apply Theorem \ref{thm Journe 2d} in dimensions $(n_1,n_2)$ to the
set $A_{K,l+1}$, where we only consider balanced enlargements
$(I)_{h_0+h}\times (J)_h$ with $\ell((J)_h)\le \ell(K)$; this does not affect the proof.  This yields an auxiliary
enlargement $\overline I$ for which, by the same summation over $K$ and $l$ as in Case 3.1,
$$
\sum_{S\in \frak m_2^{F}(\Omega),\ \text{Case 3.2}}
|S|\,\omega\!\left(\frac{\ell(I)}{\ell(\overline I)}\right)
\omega\!\left(\frac{\ell(K)}{\ell(\widehat K)}\right)
\le C|\Omega|.
$$
If $\overline I$ is obtained by the direct enlargement in the first variable,
then $\ell(\overline I)\le \ell(J)\le \ell(\widehat I)$, and so
$|\overline I|\le |\widehat I|$.  If instead $\overline I$ comes from the
balanced enlargement in the pair $(I,J)$, say
$\overline I=(I)_{h_0+h}$,
then
\begin{align*}
|\,\overline I\times (J)_h\times \widehat K\cap \widetilde\Omega|
&\ge
|\,\overline I\times (J)_h\cap A_{K,l+1}|\,|\widehat K|
>
\frac12 |\overline I\times (J)_h\times \widehat K|,
\end{align*}
which implies by maximality of $\widehat I$ that
$
|\overline I|\le |\widehat I|.
$
Thus in all cases
$$
\omega\!\left(\frac{\ell(I)}{\ell(\widehat I)}\right)
\le
\omega\!\left(\frac{\ell(I)}{\ell(\overline I)}\right),
$$
and hence
$$
\sum_{S\in \frak m_2^{F}(\Omega),\ \text{Case 3.2}}
|S|\,
\omega\!\left(\frac{\ell(I)}{\ell(\widehat I)}\right)
\omega\!\left(\frac{\ell(K)}{\ell(\widehat K)}\right)
\le C|\Omega|.
$$

\medskip
\noindent
\textbf{Case 3.3:} \emph{all three directions reach the same side length.}
Assume

$$
|(I)_{h_0}\times J\times \widehat K\cap \widetilde\Omega|
>
\frac12 |(I)_{h_0}\times J\times \widehat K|
$$
and
$$
|(I)_{h_0+k_0+l}\times (J)_{k_0+l}\times \widehat K\cap \widetilde\Omega|
>
\frac12 |(I)_{h_0+k_0+l}\times (J)_{k_0+l}\times \widehat K|.
$$
Choose the largest $k\ge0$ such that
$$
|(I)_{h_0+k_0+l+k}\times (J)_{k_0+l+k}\times (K)_{l+k}\cap \widetilde\Omega|
>
\frac12 |(I)_{h_0+k_0+l+k}\times (J)_{k_0+l+k}\times (K)_{l+k}|.
$$
Set
$
\widehat I=(I)_{h_0+k_0+l+k},
\
\overline J=(J)_{k_0+l+k},
\ 
\widehat K=(K)_{l+k}.
$
Then
$
\ell(\widehat I)=\ell(\overline J)=\ell(\widehat K),
$
and the balanced dyadic cube
$
\widehat I\times \overline J\times \widehat K
$
belongs, by maximality of $k$, to
$\mathfrak M_{\mathrm{den}}(\widetilde\Omega)$, the family of balanced dyadic cubes
which are maximal under inclusion among all balanced dyadic cubes $Q$ satisfying
$
|Q\cap\widetilde\Omega|>\frac12|Q|.
$
These cubes are pairwise disjoint and contained in
$\widetilde{\widetilde\Omega}$.  Consequently,
$$
\bigg|
\bigcup_{S\in \frak m_2^{F}(\Omega),\ \text{Case 3.3}}
\widehat I\times \overline J\times \widehat K
\bigg|
\le C|\Omega|.
$$

Now argue exactly as in Case 1.3.  Summing first over all
$S=I\times J\times K$ which generate the same maximal balanced cube
in $\mathfrak M_{\mathrm{den}}(\widetilde\Omega)$, we obtain
\begin{align*}
\sum_{S\in \frak m_2^{F}(\Omega),\ \text{Case 3.3}}
|S|\,
\omega\!\left(\frac{\ell(I)}{\ell(\widehat I)}\right)
\omega\!\left(\frac{\ell(K)}{\ell(\widehat K)}\right)
&\le
C|\Omega|
\sum_{h_0,k_0,l,k\ge0}
\omega(2^{-(h_0+k_0+l+k)})
\omega(2^{-(l+k)})\\
&=
C|\Omega|
\sum_{h_0,k_0,l,k\ge0}
2^{-(h_0+k_0+l+k)\delta}
2^{-(l+k)\delta}\\
&\le C|\Omega|.
\end{align*}

In fact, the argument gives the stronger estimate
$$
\sum_{S\in \frak m_2^{F}(\Omega),\ \text{Case 3.3}}
|S|\,
\omega\!\left(\frac{\ell(I)}{\ell(\widehat I)}\right)\le C|\Omega|.
$$

Combining Cases 3.1--3.3 proves \eqref{flagm2 3d union} and
\eqref{flagm2 3d sum}.  The proof of the theorem is complete.
\end{proof}

\section{\texorpdfstring{The Heisenberg flag: parabolic model geometry and directional covering estimates}{The Heisenberg flag: parabolic model geometry and directional covering estimates}}
\label{sec:heis_two_param}
\setcounter{equation}{0}

We fix coordinates and lattices compatible with the horizontal flag.

\begin{definition}
\label{def:flag-coordinates}
In the standard coordinates on $\CC^n$, write
\[
        S(z,w)
        =
        4n\,\operatorname{Im}
        \sum_{j=1}^n z_j\overline{w_j}.
\]
Fix $d_1,d_2>0$ with $d_1+d_2=n$, and set
$$
 V_1
 =
 \operatorname{span}_{\RR}
 \{e_{x_1},e_{y_1},\ldots,e_{x_{d_1}},e_{y_{d_1}}\}
{\rm\ 
and
\ }
 V_2
 =
 \operatorname{span}_{\RR}
 \{e_{x_{d_1+1}},e_{y_{d_1+1}},\ldots,e_{x_n},e_{y_n}\}.
$$
Then
$
        \CC^n=V_1\oplus V_2,
        \ 
        S(V_1,V_2)=0,
        \ 
        \dim_{\RR}V_i=2d_i.
$
Let $\pi_i:\CC^n\to V_i$ be the coordinate projections.  If
$P:\mathbb H^n\to\CC^n$ is the horizontal projection, put
\[
        P_i:=\pi_i\circ P.
\]
Set $c_n=1/(2n)$ and $m=2n+1$.  In the coordinates above take
$\Lambda_i=\mathbb Z^{2d_i}\subset V_i$ and
$\Lambda=\Lambda_1\oplus\Lambda_2$.  Since $S_i=S|_{V_i\times V_i}$
takes values in $4n\mathbb Z$ on $\Lambda_i\times\Lambda_i$,
we have $S_i(\Lambda_i,\Lambda_i)\subseteq c_n\mathbb Z$.  Thus
$
        \Gamma_i=\Lambda_i\times c_n\mathbb Z,
        \ 
        \Gamma=(\Lambda_1\oplus\Lambda_2)\times c_n\mathbb Z
$
are Heisenberg lattices.  We use these coordinates and lattices
throughout.
\end{definition}

The CCLLO covering lemma \cite[Lemma 1.18]{CCLLO} was proved for a particular
Strichartz--Tyson grid.  We prove the corresponding estimates
for the compatible grids constructed below.

\subsection{The CCLLO Heisenberg convention}

We use the convention of \cite{CCLLO}.  The Heisenberg group is
$\mathbb H^n=\CC^n\times\RR$, with product
$
        (z',t')\cdot(z,t)
        =
        \bigl(z'+z,t'+t+S(z',z)\bigr)
$
and dilations
$
        \delta_r(z,t)=(rz,r^2t),
        \ r>0.
$
Its homogeneous gauge is
$
        \|(z,t)\|
        =
        \max\bigl\{
        |x_1|,|y_1|,\ldots,|x_n|,|y_n|,|t|^{1/2}
        \bigr\}.
$
Let $B_{\mathbb H}(g,r)$ be the corresponding left-invariant ball, and
let
$
        B_{\RR}(t,s)=\{t'\in\RR:|t'-t|<s\}.
$
The Heisenberg tubes are
\[
        T(g,r,s)
        :=
        B_{\mathbb H}(g,r)B_{\RR}(0,s).
\]
In particular,
$
        T(o,r,s)
        =
        \{(z,t):|z|_\infty<r,\ |t|<r^2+s\}.
$

\subsection{The parabolic dyadic model}

For a dyadic cube $I$ in a coordinate subspace and a central interval
$K$ whose length is a power of $4$, put
\[
        \rho(K):=\ell(K)^{1/2}.
\]
The dilation $(w,t)\mapsto(rw,r^2t)$ changes $\ell(I)$ and $\rho(K)$
by the same factor.  This gives the model condition
\[
        \ell(I)\leq\rho(K).
\]
The Strichartz--Tyson tiles used below have base $m$: their horizontal
widths change by $m$, while their central heights change by $m^2$.

\subsection{Regular $b$-tiles and a tile system adapted to the splitting}
\label{subsec:compatible-tiles}

We first state the form of the Strichartz--Tyson construction that we need.
This also fixes what we mean by a $b$-tile.

\begin{definition}[Regular $b$-tiles and $b$-shards]
\label{def:b-normalized-tiles-shards}
\rm
Let $W$ be a coordinate complex space of complex dimension $d$.  Give
$
        \mathbb H_W=W\times\RR
$
the Heisenberg product induced from $\mathbb H^n$, and write
$\Pi_W(u,t)=u$ and $S_W=S|_{W\times W}$.  Fix a split Heisenberg lattice
$
        \Gamma_W=\Lambda_W\times c\mathbb Z,
        \ 
        S_W(\Lambda_W,\Lambda_W)\subset c\mathbb Z.
$
The number $c$ is part of the lattice; it is not an arbitrary central
length.

Let $b$ be an odd integer for which the Strichartz--Tyson construction
associated with $(S_W,\Gamma_W)$ is available.  A regular $b$-tile
system associated with $(\Gamma_W,c)$ is a Strichartz--Tyson system
$$
        \mathscr U=\bigcup_{j\in\mathbb Z}\mathscr U_j
$$
with the following properties.

\begin{enumerate}
\item The tiles in $\mathscr U_j$ partition $\mathbb H_W$, up to their
      null boundaries, and the full system is nested.

\item If $U\in\mathscr U_j$, then $\Pi_W(U)$ is a $b$-adic cube of
      side length $b^j$.  Define
      $
              \wid(U)=b^j,\ 
              \heit(U)=cb^{2j}.
      $
      Every $b$-adic subcube of $\Pi_W(U)$ is the projection of a
      descendant of $U$ at the matching scale.

\item There is a fundamental cube $Q_W$ and a bounded Borel
      function $\phi_W$ such that the basic tile is
      $
       U_0=\{(u,t):u\in Q_W,\ \phi_W(u)-c\leq t<\phi_W(u)\}.
      $
      We take $\mathscr U_j=\{\delta_{b^j}(gU_0):g\in\Gamma_W\}$.
      Let $A_W\subset\Lambda_W$ be chosen so that
      $$
       bQ_W=\bigsqcup_{a\in A_W}(a+Q_W).
      $$
      In particular, $A_W$ is a complete set of representatives for
      $\Lambda_W/b\Lambda_W$.  There are integers $K_W(a)$,
      $a\in A_W$, for which
      \begin{equation}
      \label{eq:regular-b-refinement}
       \delta_b(U_0)
       =\bigsqcup_{a\in A_W}\ \bigsqcup_{r=0}^{b^2-1}
       \bigl(a,(K_W(a)-r)c\bigr)\cdot_W U_0.
      \end{equation}
      Thus the central digits over each horizontal digit are consecutive.

\item On the basic tile $U_0$, the triangular map
      \begin{equation}
      \label{eq:b-flattening-map}
       \mathcal F_W(u,t)
       =\bigl(u,c^{-1}(t-\phi_W(u))\bigr)
      \end{equation}
      is a Borel bijection modulo boundaries and satisfies
      $
              |\mathcal F_W(E)|=c^{-1}|E|
      $
      for every measurable set $E$ in $U_0$.  It sends the
      descendant shards of $U_0$ onto rectangles $Q\times I$, where $Q$ is
      $b$-adic, $I$ is $b^2$-adic, and
      $\ell(Q)^2\leq |I|$.  The same statement holds after normalizing
      any tile by a left translation and a dilation.

\item There is $A\geq1$ such that, for every shard $R$ and
      every $x\in R$, there is a tube $T_W(x,r,s)$ satisfying
      $$
              R\subseteq T_W(x,r,s),
              \qquad
              |T_W(x,r,s)|\leq A|R|.
      $$
      The constant may depend on $b,d,c$ and the basic tile,
      but not on the scale or the location.
\end{enumerate}

If $U^-\subseteq U^+$ are $b$-tiles, their $b$-shard is
$
        R(U^-,U^+)
        =\Pi_W^{-1}\bigl(\Pi_W(U^-)\bigr)\cap U^+.
$
Its width, height, and measure are
$
 \wid(R)=\wid(U^-),\ 
 \heit(R)=\heit(U^+),\ 
 |R|=|\Pi_W(U^-)|\,\heit(U^+).
$
\end{definition}

Definition~\ref{def:b-normalized-tiles-shards} records the exact properties
used below.  For the comparison in part \textup{(5)}, let
$r=\wid(U^-)$ and $H=\heit(U^+)$.  Given $x,y\in R(U^-,U^+)$, choose
$x',y'\in U^-$ with the same respective horizontal projections.
Both $x$ and $x'$ lie on a vertical interval of length $H$ in $U^+$,
and the same holds for $y$ and $y'$.  Since $U_0$ is bounded,
$(x')^{-1}y'$ has horizontal coordinates of size at most $Cr$ and
central coordinate of size at most $Cr^2$.  Thus the central coordinate
of $x^{-1}y$ has size at most $Cr^2+2H$.  As $H\geq cr^2$, we obtain
$$
 R(U^-,U^+)\subseteq T_W(x,C'r,C'H),\qquad
 |T_W(x,C'r,C'H)|\lesssim r^{2d}H=|R(U^-,U^+)|.
$$
Here $T_W$ denotes the tube in $\mathbb H_W$.

We now build the tile system $\mathscr T$ so that it respects the splitting fixed in
Definition~\ref{def:flag-coordinates}.  Set
$$
        m=2n+1.
$$
The construction below only uses that $m$ is odd.
We construct the two regular $m$-tile systems of
Strichartz--Tyson type \cite{Str,Tys} on
$\mathbb H_i=V_i\times\RR$, using the lattices $\Gamma_i$ and the same
central period $c_n$.  Write their basic tiles as
\begin{equation}
\label{eq:lower-compatible-basic-tiles}
 U_{0,i}
 =\{(u,t):u\in Q_i,\ \phi_i(u)-c_n\leq t<\phi_i(u)\},
 \qquad i=1,2.
\end{equation}
Take $Q_i=[-1/2,1/2)^{2d_i}$ and
$A_i=\{-n,\ldots,n\}^{2d_i}$.  Then
$$
        mQ_i=\bigsqcup_{a_i\in A_i}(a_i+Q_i).
$$
Fix integers $K_i(a)$ for $a\in A_i$, with $K_i(0)=0$.  For $x\in Q_i$
write $mx=a+u$ with $a\in A_i$ and $u\in Q_i$.  On the space of bounded
Borel functions on $Q_i$, with the supremum norm, the map
$$
 (\mathcal P_i f)(x)=m^{-2}\bigl(f(u)+S_i(a,u)+K_i(a)c_n\bigr)
$$
is a contraction with constant $m^{-2}$.  Let $\phi_i$ be its fixed
point.  The iterates of the zero function are continuous off the union
of the $m$-adic cube boundaries.  By uniform convergence $\phi_i$ is
continuous at each such point.  Away from these boundaries, the boundary
of $U_{0,i}$ lies on the graphs of $\phi_i$ and $\phi_i-c_n$.
Hence $U_{0,i}$ has null boundary and nonempty interior.

At $a+u$ the upper endpoint of the dilated tile is
$m^2\phi_i((a+u)/m)=\phi_i(u)+S_i(a,u)+K_i(a)c_n$.
The $m^2$ consecutive intervals of length $c_n$ below this endpoint
give the refinement equations
\begin{equation}
\label{eq:lower-compatible-refinement}
 \delta_m(U_{0,i})
 =\bigsqcup_{a_i\in A_i}\ \bigsqcup_{r=0}^{m^2-1}
 \bigl(a_i,(K_i(a_i)-r)c_n\bigr)\cdot_i U_{0,i}.
\end{equation}
The lattice translates partition each vertical line into
intervals of length $c_n$.  Since $\delta_m\Gamma_i\subseteq\Gamma_i$,
\eqref{eq:lower-compatible-refinement} gives nested partitions.
Under \eqref{eq:b-flattening-map} the child with digits $(a,r)$ becomes
$$
 \frac{a+Q_i}{m}\times\left[-\frac{r+1}{m^2},-\frac r{m^2}\right).
$$
Indeed, in these coordinates the child map is
$(u,s)\mapsto ((a+u)/m,(s-r)/m^2)$.  Iteration gives all descendant
rectangles.  The measure identity follows from Fubini's theorem.

Define
$
        \phi(u_1,u_2)=\phi_1(u_1)+\phi_2(u_2)
$
and
\begin{equation}
\label{eq:compatible-ambient-basic-tile}
 T_0
 =\{(u_1+u_2,t):u_i\in Q_i,\
       \phi(u_1,u_2)-c_n\leq t<\phi(u_1,u_2)\}.
\end{equation}

\begin{lemma}
\label{lem:compatible-ambient-tile}
The translates of $T_0$ by $\Gamma$ partition $\mathbb H^n$, up to
their boundaries, and
\begin{equation}
\label{eq:compatible-ambient-refinement}
 \delta_m(T_0)
 =\bigsqcup_{a_1\in A_1}\ \bigsqcup_{a_2\in A_2}
   \ \bigsqcup_{r=0}^{m^2-1}
 \bigl(a_1+a_2,(K_1(a_1)+K_2(a_2)-r)c_n\bigr)T_0.
\end{equation}
Consequently these translates and their $m$-adic dilates form a nested
regular $m$-tile system whose horizontal projections are product cubes in
$V_1\times V_2$.
\end{lemma}

\begin{proof}
For a fixed horizontal digit, the fixed point equation gives,
for every $u_i\in Q_i$,
$$
 m^2\phi_i\!\left(\frac{a_i+u_i}{m}\right)
 =\phi_i(u_i)+S_i(a_i,u_i)+K_i(a_i)c_n.
$$
Adding the two identities and using
$
 S(a_1+a_2,u_1+u_2)=S_1(a_1,u_1)+S_2(a_2,u_2)
$
gives \eqref{eq:compatible-ambient-refinement}.  The $m^2$ central
translates in that formula are consecutive, so their half-open fibres are
disjoint and have total length $m^2c_n$.

The lattice translates of $Q_1\times Q_2$ partition the horizontal
space.  After a horizontal translate has been fixed, translation by
$(0,kc_n)$, $k\in\mathbb Z$, partitions each vertical line into
half-open intervals of length $c_n$.  Thus the translates of $T_0$
partition $\mathbb H^n$.  Since $\delta_m\Gamma\subseteq\Gamma$,
the refinement equation makes the dilated partitions nested.

Let
$
 \mathcal F(u_1+u_2,t)
 =
 \bigl(u_1,u_2,c_n^{-1}
       (t-\phi_1(u_1)-\phi_2(u_2))\bigr).
$
For the child indexed by $(a_1,a_2,r)$, the top-function identity gives
\begin{align*}
&\mathcal F\!\left(
\delta_{1/m}\!\left[
\bigl(a_1+a_2,
 (K_1(a_1)+K_2(a_2)-r)c_n\bigr)T_0
\right]\right)
=
\frac{a_1+Q_1}{m}\times
\frac{a_2+Q_2}{m}\times
\left[-\frac{r+1}{m^2},-\frac r{m^2}\right).
\end{align*}
Iteration proves the local flattening property for all descendant shards.

The function $\phi_1+\phi_2$ is bounded and continuous off the
horizontal grid boundaries.  Thus $T_0$ has null boundary and contains
a gauge ball about an interior point.  Fubini's theorem gives
$|\mathcal F(E)|=c_n^{-1}|E|$ for measurable $E\subseteq T_0$.
The tube estimate follows from the argument after
Definition~\ref{def:b-normalized-tiles-shards}.
\end{proof}

Let
$$
 \mathscr T_0=\{gT_0:g\in\Gamma\},\qquad
 \mathscr T_j=\delta_{m^j}\mathscr T_0,\qquad
 \mathscr T=\bigcup_{j\in\mathbb Z}\mathscr T_j.
$$
If $T\in\mathscr T_j$, define
$
        \wid(T)=m^j,
        \ 
        \heit(T)=m^{2j}c_n=\frac{m^{2j}}{2n}.
$
Thus horizontal widths change by $m$, while central heights change by
$m^2$.

\subsection{Shards in the compatible tile system on $\mathbb H^n$}

Let
$
P:\mathbb H^n\to\CC^n
$
be the canonical projection $P(z,t)=z$.  If $T,T'\in\mathscr T$ and
$T\subseteq T'$, the CCLLO shard determined by $T$ and $T'$ is
$
R=P^{-1}(P(T))\cap T'.
$
The shard $R$ consists of copies of $T$ stacked in the central direction.
Its width, and height are denoted by
$
\wid(R):=\wid(T),
\ 
\heit(R):=\heit(T').
$

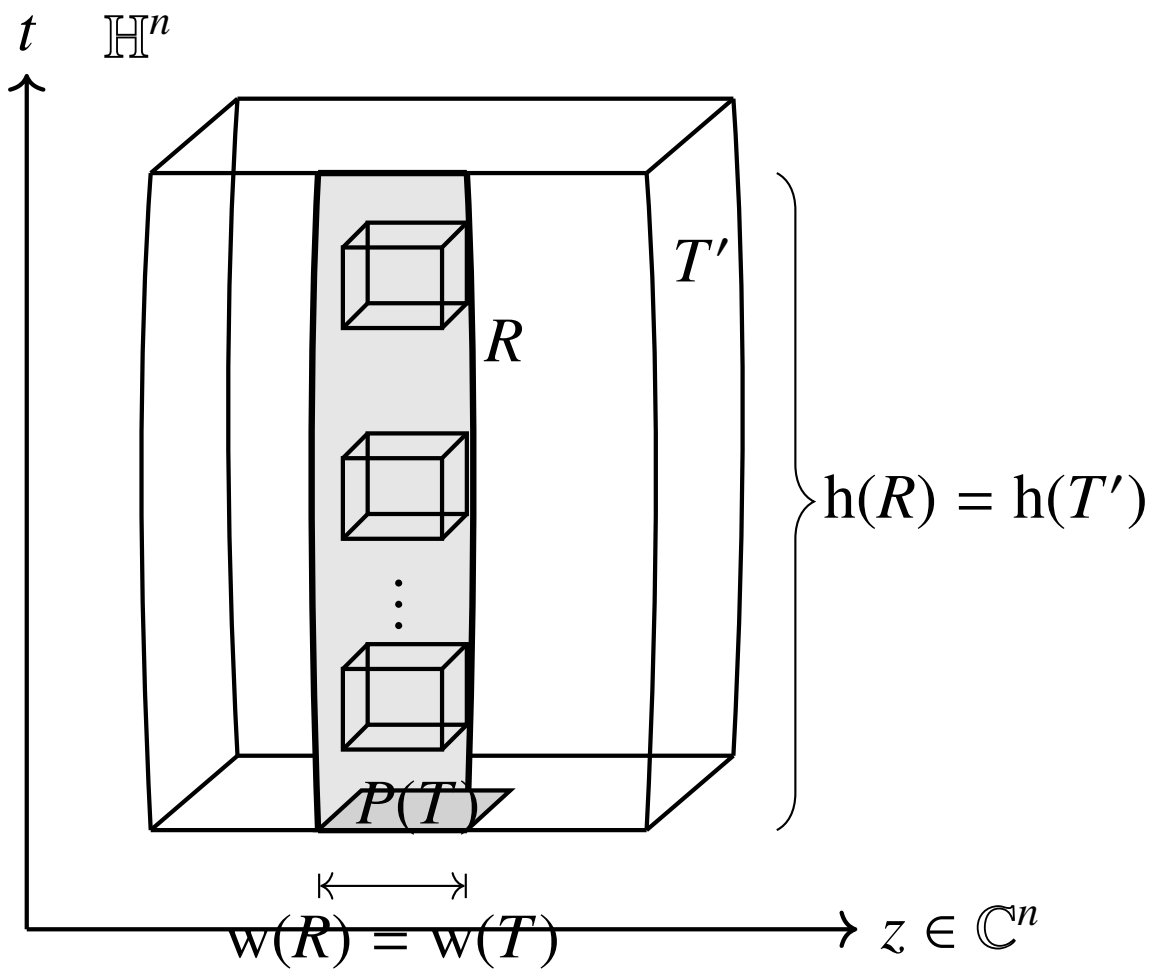
\begin{figure}[H]
\centering
\begin{tikzpicture}[x=1cm,y=1cm,scale=0.82]

\node at (0.9,7.2) {$\mathbb H^n$};

\draw[->,thick] (0,0) -- (0,6.9) node[above] {$t$};
\draw[->,thick] (0,0) -- (6.7,0) node[right] {$z\in\CC^n$};

\draw[thick]
    (1.0,0.8) .. controls (0.9,2.8) and (0.9,4.7) .. (1.0,6.1);
\draw[thick]
    (5.0,0.8) .. controls (5.1,2.8) and (5.1,4.7) .. (5.0,6.1);
\draw[thick] (1.0,0.8) -- (5.0,0.8);
\draw[thick] (1.0,6.1) -- (5.0,6.1);

\draw[thick] (1.7,1.4) -- (5.7,1.4);
\draw[thick] (1.7,6.7) -- (5.7,6.7);
\draw[thick]
    (1.7,1.4) .. controls (1.6,3.3) and (1.6,5.2) .. (1.7,6.7);
\draw[thick]
    (5.7,1.4) .. controls (5.8,3.3) and (5.8,5.2) .. (5.7,6.7);

\draw[thick] (1.0,0.8) -- (1.7,1.4);
\draw[thick] (5.0,0.8) -- (5.7,1.4);
\draw[thick] (1.0,6.1) -- (1.7,6.7);
\draw[thick] (5.0,6.1) -- (5.7,6.7);

\node at (5.45,5.4) {$T'$};

\fill[gray!20]
    (2.35,0.8)
    .. controls (2.28,2.7) and (2.28,4.8) .. (2.35,6.1)
    -- (3.55,6.1)
    .. controls (3.62,4.8) and (3.62,2.7) .. (3.55,0.8)
    -- cycle;

\draw[very thick]
    (2.35,0.8)
    .. controls (2.28,2.7) and (2.28,4.8) .. (2.35,6.1);
\draw[very thick]
    (3.55,0.8)
    .. controls (3.62,2.7) and (3.62,4.8) .. (3.55,6.1);
\draw[very thick] (2.35,0.8) -- (3.55,0.8);
\draw[very thick] (2.35,6.1) -- (3.55,6.1);

\node at (3.85,4.75) {$R$};

\foreach \y in {1.45,3.15,4.85} {
    \draw[thick] (2.55,\y) rectangle (3.35,\y+0.65);
    \draw[thick] (2.75,\y+0.20) rectangle (3.55,\y+0.85);
    \draw[thick] (2.55,\y) -- (2.75,\y+0.20);
    \draw[thick] (3.35,\y) -- (3.55,\y+0.20);
    \draw[thick] (2.55,\y+0.65) -- (2.75,\y+0.85);
    \draw[thick] (3.35,\y+0.65) -- (3.55,\y+0.85);
}
\node at (3.0,2.75) {$\vdots$};

\fill[gray!35] (2.35,0.8) -- (3.55,0.8) -- (3.9,1.12) -- (2.7,1.12) -- cycle;
\draw[thick] (2.35,0.8) -- (3.55,0.8) -- (3.9,1.12) -- (2.7,1.12) -- cycle;
\node at (3.15,0.98) {$P(T)$};

\draw[|<->|] (2.35,0.35) -- (3.55,0.35);
\node at (2.95,-0.10) {$\wid(R)=\wid(T)$};

\draw[decorate,decoration={brace,amplitude=7pt,mirror}]
    (6.05,0.8) -- (6.05,6.1);
\node[right] at (6.25,3.45)
    {$\heit(R)=\heit(T')$};

\end{tikzpicture}

\caption{A CCLLO shard.  The outer set is the larger Strichartz--Tyson tile
$T'$.  The shard $R=P^{-1}(P(T))\cap T'$ is obtained by keeping the
horizontal footprint $P(T)$ and stacking copies of $T$ in the central
direction inside $T'$.}
\label{fig:ccllo-shard-one-picture}
\end{figure}

\subsection{Maximal functions for $b$-shards}

Let $\mathscr U$ be any regular $b$-tile system on $\mathbb H_W$,
and let $\mathfrak R_b(W)$ be its shards.  Define
$$
 \mathcal M_{\rm sh}^{b}f(x)
 =\sup_{\substack{x\in R\\R\in\mathfrak R_b(W)}}
   \frac1{|R|}\int_R|f(y)|\,dy.
$$
If $\mathsf V_\lambda(u,t)=(u,t+\lambda)$, also define
$$
 \mathcal M_{\rm sh,tr}^{b}f(x)
 =\sup_{\substack{\lambda\in\RR,\ R\in\mathfrak R_b(W)\\
                   x\in\mathsf V_\lambda R}}
   \frac1{|R|}\int_{\mathsf V_\lambda R}|f(y)|\,dy.
$$
For locally integrable $f$, it suffices to use rational
$\lambda$ in this supremum.  Indeed, for fixed $x$ and $R$ the allowed
shifts form a half-open interval or the empty set.  The integral depends
continuously on $\lambda$ by continuity of translations in
$L^1_{\rm loc}$.  Thus the supremum is measurable.
Let $\chi_r^{(1)}$ be the normalized indicator of the gauge ball
$B_W(o,r)$ in $\mathbb H_W$, and let $\chi_s^{(2)}$ be the normalized
indicator of $(-s,s)$ on the central subgroup.  The iterated maximal
operator is
\begin{equation}
\label{eq:iterated-maximal-explicit}
 \mathcal M_{\rm it}f(x)
 =\sup_{r,s>0}
 \bigl(|f|\ast_{\mathbb H_W}\chi_r^{(1)}
             \ast_{\RR}\chi_s^{(2)}\bigr)(x).
\end{equation}

\begin{lemma}[Maximal functions for $b$-shards]
\label{lem:b-shard-maximal-functions}
For every locally integrable $f$,
\begin{equation}
\label{eq:b-shard-maximal-equivalence}
 \mathcal M_{\rm sh}^{b}f
 \mathrel{\leq} \mathcal M_{\rm sh,tr}^{b}f
 \mathrel{\lesssim} \mathcal M_{\rm it}f.
\end{equation}
The constants depend only on the regular $b$-tile system.  Hence, 
$
 \|\mathcal M_{\rm sh,tr}^{b}f\|_{L^p(\mathbb H_W)}
 \lesssim_p\|f\|_{L^p(\mathbb H_W)}
$ for
$1<p\leq\infty$.
For every measurable $\Omega$ of finite measure and $0<\alpha<1$,
\begin{equation}
\label{eq:b-shard-maximal-distribution}
 \bigl|\{x:\mathcal M_{\rm sh,tr}^{b}\chi_\Omega(x)>\alpha\}\bigr|
 \lesssim_\alpha |\Omega|.
\end{equation}
The constants are independent of all vertical translation parameters.
\end{lemma}

\begin{proof}
Let $\mathcal M_{\rm F}$ be the maximal operator over the tubes
$
 T_W(x,r,s)=xB_W(o,r)\{(0,\tau):|\tau|<s\}.
$
The first inequality in \eqref{eq:b-shard-maximal-equivalence}
follows by taking $\lambda=0$.  A vertical translation preserves Haar
measure and sends a tube to a tube with the same radii.
Applying Definition~\ref{def:b-normalized-tiles-shards}\textup{(5)}
to each shard before translation gives
$
        \mathcal M_{\rm sh,tr}^{b}f\mathrel{\lesssim}\mathcal M_{\rm F}f.
$

It remains to compare $\mathcal M_{\rm F}$ and
$\mathcal M_{\rm it}$.  Up to fixed constants, the normalized tube
kernel is
$$
 v_{r,s}(u,t)
 =\frac{\chi_{\{|u|_\infty<r\}}
          \chi_{\{|t|<r^2+s\}}}
        {r^{2d}(r^2+s)}.
$$
The central part of the iterated kernel is the convolution of the
normalized indicators of $(-r^2,r^2)$ and $(-s,s)$.  The length of the
overlap of these two intervals gives constants $c_0,C_0>0$, depending
only on $d$, such that
$$
        c_0v_{r,s/2}\leq
        \chi_r^{(1)}\ast_{\RR}\chi_s^{(2)}
        \leq C_0v_{r,s}.
$$
Using the lower bound with $2s$ in place of $s$ and
taking the supremum gives $\mathcal M_{\rm F}f\lesssim\mathcal M_{\rm it}f$.
This proves
\eqref{eq:b-shard-maximal-equivalence}.

Finally, $\mathcal M_{\rm it}$ is bounded by the composition of the
Hardy--Littlewood maximal operator on $\mathbb H_W$ and the
one-dimensional Hardy--Littlewood maximal operator on the centre.  This
proves the $L^p$ bound.  The estimate
\eqref{eq:b-shard-maximal-distribution} follows from the $L^2$ bound and
Chebyshev's inequality.
\end{proof}

\subsection{The two-parameter covering lemma for $b$-shards}

\leavevmode{We prove two directional covering estimates for $b$-shards,
which are used in the proof of Theorem~\ref{thm:heis_tube_shard_covering}.
We also state precisely which vertical translations are allowed in the
stopping-time argument.}

\begin{definition}[Coherent vertically translated grid]
\label{def:coherent-translated-b-system}
\rm
Let $\mathscr U$ be a regular $b$-tile system.  A coherent vertically
translated copy of $\mathscr U$ is a family
$
        \widetilde{\mathscr U}
        =\{\mathsf V_{\lambda_U}U:U\in\mathscr U\}
$
with the following three properties.

\begin{enumerate}
\item At every scale the translated tiles form a partition, up to null
      boundaries.

\item The translated tiles are nested.  Any two are disjoint
      up to their boundaries, or one contains the other.

\item After a tile is normalized to the basic tile, one triangular
      map is a Borel bijection modulo boundaries, multiplies Haar measure by
      one fixed factor, and sends all descendant shards onto the
      corresponding $b$-adic horizontal and $b^2$-adic central
      rectangles.  It preserves horizontal and central parent relations,
      width and height ratios, and the containment tree.  These properties
      are uniform over all normalized tiles.
\end{enumerate}

No bound is imposed on the numbers $\lambda_U$.  Coherence refers only to
the partition, the nesting, and the local flattening property.
\end{definition}

\begin{proposition}[Directional Journ\'e lemma for $b$-shards]
\label{prop:directional-b-shard-journe}
Let $\widetilde{\mathscr U}$ be either a regular $b$-tile system on
$\mathbb H_W$ or a coherent vertically translated copy of one.  
If $Q\subseteq\Pi_W(U)$ is the horizontal projection of a descendant
tile, write
$$
        (Q,U):=\Pi_W^{-1}(Q)\cap U.
$$
Let $Q^{(r)}$ denote the $r$-fold $b$-adic parent of $Q$, and let
$U^{(s)}$ denote the $s$-fold tile parent of $U$.

Fix $0<\theta<1$ and $\delta>0$, and let
$E\subseteq\mathbb H_W$ be measurable with finite measure.  All
containments below are understood modulo null grid boundaries.

(1) Let $\mathscr F_{\rm c}(E)$ be a family of shards
      $(Q,U)\subseteq E$ such that
      $
              (Q,U^{(1)})\not\subseteq E.
      $
      Write
      $
              \wid(U)=b^{k_0}\ell(Q).
      $
      Consider the canonical horizontal--balanced chain
      $
       (Q^{(r)},U),\  0\leq r\leq k_0,
      $
      followed by
      $
       (Q^{(k_0+s)},U^{(s)})$,\ $s\geq1.
      $
      Let $(\overline Q,\overline U)$ be the last shard on this chain
      satisfying
      $
       |(\overline Q,\overline U)\cap E|
       >
       \theta |(\overline Q,\overline U)|.
      $
      Then this last shard exists,
      \begin{equation}
      \label{eq:dir-b-width-union}
       \bigg|
       \bigcup_{(Q,U)\in\mathscr F_{\rm c}(E)}
       (\overline Q,\overline U)
       \bigg|
       \lesssim_\theta |E|,
      \end{equation}
      and
      \begin{equation}
      \label{eq:dir-b-width-packing}
       \sum_{(Q,U)\in\mathscr F_{\rm c}(E)}
       |(Q,U)|
       \left(
       \frac{\ell(Q)}{\ell(\overline Q)}
       \right)^\delta
       \lesssim_{\theta,\delta}|E|.
      \end{equation}

(2) Fix a $b$-adic length $L$.  Let
      $\mathscr F_{\rm h}^{L}(E)$ be a family of shards
      $(Q,U)\subseteq E$ such that
      $
              \ell(Q)\leq L\leq\wid(U)
      $
      and either $\ell(Q)=L$ or
      $
              (Q^{(1)},U)\not\subseteq E.
      $
      On the central chain
      $
              (Q,U^{(s)}),\ s\geq0,
      $
      let $(Q,\overline U)$ be the last shard satisfying
      $
       |(Q,\overline U)\cap E|
       >
       \theta |(Q,\overline U)|.
      $
      Then this last shard exists,
      \begin{equation}
      \label{eq:dir-b-height-union}
       \bigg|
       \bigcup_{(Q,U)\in\mathscr F_{\rm h}^{L}(E)}
       (Q,\overline U)
       \bigg|
       \lesssim_\theta |E|,
      \end{equation}
      and
      \begin{equation}
      \label{eq:dir-b-height-packing}
       \sum_{(Q,U)\in\mathscr F_{\rm h}^{L}(E)}
       |(Q,U)|
       \left(
       \frac{\heit(U)}{\heit(\overline U)}
       \right)^\delta
       \lesssim_{\theta,\delta}|E|.
      \end{equation}

In part \textup{(1)} the condition on the central parent
may be replaced by the assumption that for each $Q$ the tiles $U$
are pairwise disjoint.  In part \textup{(2)} we may omit the conditions
on $L$ and the horizontal parent if for each $U$ the cubes $Q$ are
pairwise disjoint.

The constants may depend on
$b,d,\theta,\delta$ and the regular tile constants.  They are independent
of all coherent vertical translation parameters and, in part
\textup{(2)}, of $L$.
\end{proposition}

\begin{proof}
The first shard on either stopping chain is contained in $E$, and
therefore has density one.  The measures of the shards on the infinite
part of either chain tend to infinity.  Since $|E|<\infty$, their
densities tend to zero.  Thus the last density ancestor in each statement
exists.

We first work with a finite subfamily, after choosing all density ancestors.
Choose a tile generation which is strictly above every original shard,
every selected ancestor, every immediate successor used in the stopping
argument, and every parent appearing in a maximality assumption.  The
tiles at this generation give pairwise disjoint sets $C$,
which we call columns in this proof.

Normalize one such column and apply the flattening map from
Definition~\ref{def:b-normalized-tiles-shards}\textup{(4)}
or Definition~\ref{def:coherent-translated-b-system}\textup{(3)}.
In this column the
shards become rectangles
$
        Q\times I,
$
where $Q$ is $b$-adic, $I$ is $b^2$-adic, and
$
        \ell(Q)\leq |I|^{1/2}.
$

The flattening map multiplies measure by a constant and preserves containment,
density, parent relations, width ratios, and height ratios.  Write $F$
for the image of $E\cap C$.  When we impose an upper bound
$L$ in part \textup{(2)}, we use the same letter for $L/\wid(C)$
in these coordinates.

All cubes and intervals used below belong to the rooted product tree of
descendants of the column top.  All shadows above the root are
taken to be empty.

We first prove part \textup{(1)}.  For every horizontal $b$-adic cube
$P$, define its central shadow by
$$
 \mathsf S_P
 =
 \bigcup
 \left\{
 J:
 J\text{ is $b^2$-adic},\
 \ell(P)^2\leq |J|,\
 P\times J\subseteq F
 \right\}.
$$
Then
$
        \mathsf S_{P^{(1)}}\subseteq\mathsf S_P,
        \
        P\times\mathsf S_P\subseteq F.
$
Put
$
        \mathsf D_P
        =
        \mathsf S_P\setminus\mathsf S_{P^{(1)}}.
$

The sets $P\times\mathsf D_P$ are pairwise disjoint.  Indeed, this is
clear when two horizontal cubes are disjoint.  If
$P\subsetneq P'$, then
$
        \mathsf S_{P'}
        \subseteq
        \mathsf S_{P^{(1)}},
$
and hence $\mathsf D_P\cap\mathsf D_{P'}=\varnothing$.  Therefore
\begin{equation}
\label{eq:dir-b-shadow-mass}
        \sum_P |P|\,|\mathsf D_P|
        \leq |F|.
\end{equation}

The nesting of the shadows gives
$$
 \mathsf S_P\setminus\mathsf S_{P^{(k)}}
 =
 \mathop{\dot\bigcup}_{j=0}^{k-1}
 \mathsf D_{P^{(j)}}.
$$
For each $j$, the $j$-th generation descendants of a fixed
$b$-adic cube have total measure equal to the measure of that cube.
Consequently,
\begin{align}
&\sum_P |P|
 \sum_{k\geq1}
 b^{-\delta(k-1)}
 |\mathsf S_P\setminus\mathsf S_{P^{(k)}}|
\leq
 \left(
 \sum_{k\geq1}k b^{-\delta(k-1)}
 \right)
 \sum_A |A|\,|\mathsf D_A|
\lesssim_{\delta}|F|.
\label{eq:dir-b-shadow-sum}
\end{align}

Now suppose that the selected density ancestor of $Q\times I$ occurs
strictly before the balanced scale.  Thus it is
$
        Q^{(r)}\times I,
        \ 0\leq r<k_0,
$
where
$
        |I|^{1/2}=b^{k_0}\ell(Q).
$

Put $k=r+1$.  Since $Q^{(r)}\times I$ is the last density ancestor, we have
$
 |(Q^{(k)}\times I)\cap F|
 \leq
 \theta |Q^{(k)}\times I|.
$
Also,
$
        Q^{(k)}\times\mathsf S_{Q^{(k)}}\subseteq F.
$
Since $Q\times I\subseteq F$, we have $I\subseteq\mathsf S_Q$, and
the preceding two facts imply
$
 |I\cap\mathsf S_{Q^{(k)}}|
 \leq\theta|I|.
$
Hence
\begin{equation}
\label{eq:dir-b-central-shadow-density}
 |I\cap
   (\mathsf S_Q\setminus\mathsf S_{Q^{(k)}})|
 \geq
 (1-\theta)|I|.
\end{equation}

For fixed $Q$ and $k$, the intervals $I$ occurring in this stopping
class are pairwise disjoint.  If $I\subsetneq I'$, then
$I^{(1)}\subseteq I'$, and
$
        Q\times I^{(1)}
        \subseteq Q\times I'
        \subseteq F,
$
contrary to central maximality.  Under the alternative
hypothesis in \textup{(1)}, disjointness follows at once by flattening
the disjoint shards with projection $Q$.  It follows directly from
\eqref{eq:dir-b-central-shadow-density} that
$$
 \sum_I |I|
 \leq
 \frac{1}{1-\theta}
 |\mathsf S_Q\setminus\mathsf S_{Q^{(k)}}|.
$$
Since
$$
        \frac{\ell(Q)}{\ell(Q^{(k-1)})}
        =
        b^{-(k-1)},
$$
equation \eqref{eq:dir-b-shadow-sum} gives
\begin{align}
&\sum_{\substack{Q\times I:\\
       \text{the stop is before balance}}}
 |Q\times I|
 \left(
 \frac{\ell(Q)}{\ell(\overline Q)}
 \right)^\delta
\leq
 \frac{1}{1-\theta}
 \sum_Q |Q|
 \sum_{k\geq1}
 b^{-\delta(k-1)}
 |\mathsf S_Q\setminus\mathsf S_{Q^{(k)}}|
\lesssim_{\theta,\delta}|F|.
\label{eq:dir-b-before-balance}
\end{align}

It remains to consider the rectangles whose selected ancestor is balanced.
Such an ancestor has the form
$
        A
        =
        Q^{(k_0+s)}\times I^{(s)},
        \ s\geq0.
$

Distinct selected balanced rectangles are pairwise disjoint.  Indeed, two
intersecting balanced rectangles in this product grid are nested.  If
$A\subsetneq A'$ were two selected balanced rectangles, then $A'$
would occur later on the balanced ancestor chain of $A$.  Since $A'$
has density greater than $\theta$, this would contradict the choice of
$A$ as the last density ancestor.

Every selected balanced rectangle has density greater than $\theta$.
Therefore
\begin{equation}
\label{eq:dir-b-balanced-antichain}
        \sum_A |A|
        \leq
        \theta^{-1}|F|,
\end{equation}
where the sum is over the distinct selected balanced rectangles.

Fix such a rectangle $A=A_1\times A_2$.  Put
$
        e=k_0+s.
$
For fixed $e$ and $s$, all original rectangles selecting $A$ satisfy
$
        Q^{(e)}=A_1,
        \ 
        I^{(s)}=A_2.
$
The relevant horizontal and central descendants form a subfamily of a
partition of $A$.  Hence
$$
 \sum_{\substack{Q\times I:\ \overline{Q\times I}=A\\
                  k_0+s=e}}
 |Q\times I|
 \leq
 (e+1)|A|.
$$
Moreover,
$$
        \frac{\ell(Q)}{\ell(A_1)}
        =
        b^{-e}.
$$
Using \eqref{eq:dir-b-balanced-antichain}, we obtain
\begin{align}
&\sum_{\substack{Q\times I:\\
       \text{the selected ancestor is balanced}}}
 |Q\times I|
 \left(
 \frac{\ell(Q)}{\ell(\overline Q)}
 \right)^\delta
\leq
 \sum_A |A|
 \sum_{e\geq0}(e+1)b^{-\delta e}
\lesssim_{\theta,\delta}|F|.
\label{eq:dir-b-after-balance}
\end{align}
Equations \eqref{eq:dir-b-before-balance} and
\eqref{eq:dir-b-after-balance} prove the flat form of
\eqref{eq:dir-b-width-packing}.

We next prove part \textup{(2)}.  For every $b^2$-adic interval $J$
with $|J|^{1/2}\geq L$, define the truncated horizontal shadow
$$
 \mathsf H_J^{L}
 =
 \bigcup
 \left\{
 P:
 P\text{ is $b$-adic},\
 \ell(P)\leq L,\
 P\times J\subseteq F
 \right\}.
$$
When no common $L$ is imposed, take $L=1$ in the definition
of $\mathsf H_J^L$ and allow every interval $J$ in the column.
Thus all horizontal subcubes may be used in this auxiliary union.
The products $P\times J$ in this definition need only lie in $F$.
Then
$
        \mathsf H_{J^{(1)}}^{L}\subseteq\mathsf H_J^{L},
        \ 
        \mathsf H_J^{L}\times J\subseteq F.
$
Put
$
        \mathsf B_J^{L}
        =
        \mathsf H_J^{L}\setminus\mathsf H_{J^{(1)}}^{L}.
$
The sets $\mathsf B_J^{L}\times J$ are pairwise disjoint and contained
in $F$.  Indeed, if $J\subsetneq J'$, then
$
        \mathsf H_{J'}^{L}
        \subseteq
        \mathsf H_{J^{(1)}}^{L},
$
so $\mathsf B_J^{L}\cap\mathsf B_{J'}^{L}=\varnothing$.  Consequently,
\begin{equation}
\label{eq:dir-b-truncated-shadow-mass}
        \sum_J |J|\,|\mathsf B_J^{L}|
        \leq |F|.
\end{equation}

Suppose that the selected central ancestor of $Q\times I$ is
$Q\times I^{(s)}$, and put $k=s+1$.  The next central ancestor satisfies
$
 |(Q\times I^{(k)})\cap F|
 \leq
 \theta |Q\times I^{(k)}|.
$
Since $Q\subseteq\mathsf H_I^{L}$ and
$
        \mathsf H_{I^{(k)}}^{L}\times I^{(k)}
        \subseteq F,
$
we obtain
\begin{equation}
\label{eq:dir-b-horizontal-shadow-density}
 |Q\cap
   (\mathsf H_I^{L}\setminus\mathsf H_{I^{(k)}}^{L})|
 \geq
 (1-\theta)|Q|.
\end{equation}

For fixed $I$ and $k$, the cubes $Q$ in this stopping class are
pairwise disjoint.  Indeed, suppose that $Q\subsetneq Q'$.  If
$\ell(Q)<L$, then $Q^{(1)}\subseteq Q'$, and hence
$
        Q^{(1)}\times I
        \subseteq Q'\times I
        \subseteq F,
$
contrary to horizontal maximality.  If $\ell(Q)=L$, no strictly larger
cube is allowed in the truncated horizontal tree.
Under the alternative hypothesis in \textup{(2)}, two
intersecting rectangles with the same $I$ come from intersecting upper
tiles of the same height.  These tiles coincide, so the hypothesis gives
the required disjointness of the cubes $Q$.  Therefore
$$
 \sum_Q|Q|
 \leq
 \frac{1}{1-\theta}
 |\mathsf H_I^{L}\setminus\mathsf H_{I^{(k)}}^{L}|.
$$

The nesting of the truncated shadows gives
$$
 \mathsf H_I^{L}\setminus\mathsf H_{I^{(k)}}^{L}
 =
 \mathop{\dot\bigcup}_{j=0}^{k-1}
 \mathsf B_{I^{(j)}}^{L}.
$$
Since the $j$-th generation $b^2$-adic descendants of a fixed central
interval have total length equal to the length of that interval,
\begin{align}
&\sum_I |I|
 \sum_{k\geq1}
 b^{-2\delta(k-1)}
 |\mathsf H_I^{L}\setminus\mathsf H_{I^{(k)}}^{L}|
\leq
 \left(
 \sum_{k\geq1}k b^{-2\delta(k-1)}
 \right)
 \sum_J |J|\,|\mathsf B_J^{L}|
\lesssim_\delta |F|.
\label{eq:dir-b-truncated-shadow-sum}
\end{align}
Here we used \eqref{eq:dir-b-truncated-shadow-mass}.

One central parent multiplies height by $b^2$.  Since $k=s+1$,
$$
 \left(
 \frac{\heit(U)}{\heit(\overline U)}
 \right)^\delta
 =
 b^{-2\delta s}
 =
 b^{-2\delta(k-1)}.
$$
Combining this identity with
\eqref{eq:dir-b-horizontal-shadow-density} and
\eqref{eq:dir-b-truncated-shadow-sum} proves the flat form of
\eqref{eq:dir-b-height-packing}.  The proof uses only the rooted
combinatorics of the truncated horizontal tree, so its constant is
independent of $L$.

Apply the inverse flattening map in every column.  The common
measure factor cancels from both sides of each packing estimate.  Since the columns are
disjoint,
$$
        \sum_C |E\cap C|\leq |E|.
$$
This proves both packing estimates for every finite subfamily.

Let $\mathcal M_{\widetilde{\rm sh}}$ be the maximal operator over the shards
of $\widetilde{\mathscr U}$.  Every selected density ancestor $R^\sharp$ satisfies
$
        R^\sharp
        \subseteq
        \left\{
        x:
        \mathcal M_{\widetilde{\rm sh}}\chi_E(x)>\theta
        \right\}.
$
Every shard of a coherent translated grid is a vertical translate of a
shard of $\mathscr U$.  Hence
$
        \mathcal M_{\widetilde{\rm sh}}
        \leq
        \mathcal M_{\rm sh,tr}^{b}.
$
Lemma~\ref{lem:b-shard-maximal-functions} therefore proves
\eqref{eq:dir-b-width-union} and
\eqref{eq:dir-b-height-union}, uniformly in all coherent vertical
translation parameters.

Finally, the shard grid is countable.  Take an increasing finite exhaustion
of either family, keeping the density ancestor chosen for each shard.
Monotone convergence proves all four estimates for the full families.
\end{proof}

\section{The three-parameter flag covering lemma on \texorpdfstring{$\mathbb H^n$}{Hn}}
\label{sec:heis_three_param}
\setcounter{equation}{0}

We now formulate the three-parameter Heisenberg flag geometry.  Throughout
this section we use the Heisenberg convention, the Strichartz--Tyson tile
system, and the CCLLO shard language recalled in
Section~\ref{sec:heis_two_param}.  We write
$
m:=2n+1
$
for the self-similar scale of the Strichartz--Tyson tiling.

The ordinary CCLLO shard is determined by a pair of nested tiles
$T\subseteq T'$:
$
R=P^{-1}(P(T))\cap T'.
$
The lower tile fixes the horizontal projection, while the upper tile fixes
the central height.  In the three-parameter setting we refine the
horizontal projection according to a fixed strict horizontal flag. Thus the
basic object will be determined by a chain of three nested tiles
$$
T_1\subseteq T_2\subseteq T_3,
$$
where $T_1$ fixes the smaller horizontal scale, $T_2$ fixes the larger
horizontal scale, and $T_3$ fixes the central height.

\subsection{A horizontal flag and adapted coordinates}

The subspaces, projections, and split lattice were fixed in
Definition~\ref{def:flag-coordinates}, before the tile system was chosen.
The compatible tile system constructed in
Subsection~\ref{subsec:compatible-tiles} has product horizontal projections
in $V_1\times V_2$.  All constants below may depend on $n$, the fixed
flag, and this tile system.

\subsection{Flag-adapted tile descendants}

With the adapted coordinates fixed above, the projection of every
Strichartz--Tyson tile onto $\CC^n$ is an $m$-adic cube with
respect to the product coordinates $V_1\times V_2$.  Thus, if
$T\in\mathscr T_j$, then
$
P(T)=Q_1\times Q_2,
$
where $Q_i\subset V_i$ is an $m$-adic cube of side length $m^j$.

Let $\mathcal D_m(V_i)$ denote the fixed $m$-adic cube grid on $V_i$.

\begin{lemma}
\label{lem:flag-adapted-realization}
Let $T\in\mathscr T$, and write
$
P(T)=Q_1\times Q_2,
\ Q_i\subset V_i. $
Let $q\leq \wid(T)$ be an $m$-adic scale.  Suppose that
$
Q'_1\subseteq Q_1,
\
Q'_2\subseteq Q_2
$
are $m$-adic cubes of side length $q$.  Then there exists a descendant
tile $S\subseteq T$ such that
$
\wid(S)=q,
\
P(S)=Q'_1\times Q'_2.
$
\end{lemma}

\begin{proof}
By translation and dilation covariance of the Strichartz--Tyson tiling, it
suffices to prove the assertion for a tile at scale $1$.  The general
case follows by applying the corresponding inverse translation and dilation.

In the adapted coordinates, the horizontal projections of tiles at each
generation form the $m$-adic grid in $\CC^n=V_1\oplus V_2$.
Moreover, for every $m$-adic scale $q\leq\wid(T)$, descendants of a fixed
tile $T$ project onto the $m$-adic subcubes of $P(T)$ of side length $q$, with vertical
multiplicity coming from the central direction.  This is the product-like
feature of the Strichartz--Tyson tiling used in the CCLLO definition of
shards.

Since $Q'_1\times Q'_2$ is an $m$-adic subcube of $P(T)$ of side
length $q$, there is a descendant tile $S\subseteq T$ of width $q$
such that
$
P(S)=Q'_1\times Q'_2.
$
This proves the lemma.
\end{proof}

\subsection{Flag-adapted CCLLO shards}

\begin{definition}
\label{def:flag-adapted-ccllo-shard}
Let
$
T_1\subseteq T_2\subseteq T_3
$
be three nested Strichartz--Tyson tiles.  The associated flag-adapted CCLLO
shard is
$
R=R(T_1,T_2,T_3)
:=
P^{-1}\bigl(P_1(T_1)\times P_2(T_2)\bigr)\cap T_3.
$
We define
$
\wid_1(R):=\wid(T_1),
\ 
\wid_2(R):=\wid(T_2),
$
and
$
\heit(R):=\heit(T_3).
$
Since $T_1\subseteq T_2\subseteq T_3$, every flag-adapted shard satisfies
$
\wid_1(R)
\leq
\wid_2(R)
\leq
\wid(T_3).
$
The collection of all flag-adapted CCLLO shards is denoted by
$
\mathfrak R_{\mathrm{flag}}.
$
\end{definition}

When $T_1=T_2$, this definition reduces to the ordinary CCLLO shard
determined by the pair $T_2\subseteq T_3$:
$$
R(T_2,T_2,T_3)
=
P^{-1}(P(T_2))\cap T_3.
$$
Thus the ordinary CCLLO shards are exactly the special case in which the
two horizontal scales coincide.

For later use, it is convenient to introduce the following shorthand.  If
$
I=P_1(T_1),
\
J=P_2(T_2),
$
we also write
$
R(I,J,{T_3})
:=
P^{-1}(I\times J)\cap{T_3},
$
provided the triple $(I,J,{T_3})$ arises from a nested tile chain as
above.

\begin{lemma}[Realization of an admissible triple]
\label{lem:flag-shard-realization-criterion}
Let $T\in\mathscr T$, and let $I\subseteq P_1(T)$ and
$J\subseteq P_2(T)$ be $m$-adic cubes such that
$
        \ell(I)\leq\ell(J)\leq\wid(T).
$
Then
$
        R(I,J,T)=P^{-1}(I\times J)\cap T
$
is a flag-adapted shard.
\end{lemma}

\begin{proof}
Let $Q_1\subseteq P_1(T)$ be the unique $m$-adic cube of side length
$\ell(J)$ that contains $I$.  By
Lemma~\ref{lem:flag-adapted-realization}, there is a descendant
$T_2\subseteq T$ such that
$
        P(T_2)=Q_1\times J.
$

Choose an $m$-adic cube $Q_2\subseteq J$ of side length $\ell(I)$.
A second application of Lemma~\ref{lem:flag-adapted-realization}, now
inside $T_2$, gives a descendant $T_1\subseteq T_2$ such that
$
        P(T_1)=I\times Q_2.
$
Thus $T_1\subseteq T_2\subseteq T$ realizes $R(I,J,T)$.
\end{proof}

\subsection{Containment, ancestors, and intersections}

All inclusions between tiles and shards are understood up to null boundary
sets.

Let
$
R=R(I,J,{T_3})
\in\mathfrak R_{\mathrm{flag}}.
$
Here the notation means that
$
I=P_1(T_1),
\
J=P_2(T_2)
$
for some nested tile chain $T_1\subseteq T_2\subseteq T_3$.

If $a,b,c\in\mathbb N\cup\{0\}$, let $I^{(a)}$ be the $a$-th
$m$-adic ancestor of $I$, let $J^{(b)}$ be the $b$-th $m$-adic
ancestor of $J$, and let ${T_3}^{(c)}$ be the $c$-th tile ancestor
of ${T_3}$.

The three enlargement directions are:\ \ 
$
I\mapsto I^{(a)},
\ \ 
J\mapsto J^{(b)},
\ \ 
{T_3}\mapsto {T_3}^{(c)}.
$
The first direction enlarges the $V_1$-scale, the second enlarges the
$V_2$-scale, and the third enlarges the central height.

\begin{lemma}\label{lem:flag-shard-intersection}
Let
$
R,\mathcal S\in\mathfrak R_{\mathrm{flag}}.
$
Then either $R\cap\mathcal S=\varnothing$ up to null sets, or
$
R\cap\mathcal S\in\mathfrak R_{\mathrm{flag}}.
$
\end{lemma}

\begin{proof}
All intersections are understood modulo tile boundaries.  Write
$
R=P^{-1}(I\times J)\cap{T_3},
\
\mathcal S=P^{-1}(I'\times J')\cap{T'_3},
$
where
$
I,I'\in\mathcal D_m(V_1),
\
J,J'\in\mathcal D_m(V_2),
\
{T_3},{T'_3}\in\mathscr T.
$

The CCLLO tile system is nested, so ${T_3}\cap{T'_3}$ is either empty
or equal to the smaller of ${T_3},{T'_3}$.  Similarly, $m$-adic cubes
in $V_1$ are either disjoint or nested, and the same is true in $V_2$.

Suppose the intersection is nonempty.  Set
$
I'':=I\cap I',
\ 
J'':=J\cap J',
\ 
{T''_3}:={T_3}\cap{T'_3}.
$

Since
$
I''\times J''\subseteq P({T''_3}),
$
all cubes used below lie inside the horizontal projection of the relevant
top tile.
Then $I''$ and $J''$ are $m$-adic cubes, and ${T''_3}$ is a
Strichartz--Tyson tile.  Moreover,
$$
R\cap\mathcal S
=
P^{-1}(I''\times J'')\cap{T''_3}.
$$

We first check admissibility.  Since $R$ and $\mathcal S$ are
flag-adapted shards, we have
$$
\ell(I)\leq \ell(J)\leq \wid({T_3}),
\qquad
\ell(I')\leq \ell(J')\leq \wid({T'_3}).
$$
Because nonempty intersections of $m$-adic cubes are the smaller cubes,
$$
\ell(I'')=\min\{\ell(I),\ell(I')\},
\qquad
\ell(J'')=\min\{\ell(J),\ell(J')\},
$$
and similarly
$
\wid({T''_3})=\min\{\wid({T_3}),\wid({T'_3})\}.
$
Therefore
$
\ell(I'')\leq \ell(J'')\leq \wid({T''_3}).
$

The realization criterion in
Lemma~\ref{lem:flag-shard-realization-criterion} now shows that
$P^{-1}(I''\times J'')\cap T''_3$ is a flag-adapted shard.  Hence
$R\cap\mathcal S$ is again a flag-adapted CCLLO shard.
\end{proof}

\subsection{Coordinate fibres of the compatible tiles}
\label{subsec:coordinate-shadows-genuine-shards}

The subspaces and lattices in this subsection were fixed before the tiles
were chosen.  For \(i=1,2\), let \(\mathcal B_i\subset V_i\) be the union
of the boundaries of all cubes in the fixed \(m\)-adic grid on \(V_i\).
This is a null set.  A point of \(V_i\setminus\mathcal B_i\) will be called
admissible.  All cubes and tiles are half-open, and all identities are
understood up to their null boundaries.

Recall that \(P:\mathbb H^n\to V_1\oplus V_2\) is the ambient horizontal
projection.  If \(\pi_i:V_1\oplus V_2\to V_i\) is the coordinate
projection, then
\[
        P_i=\pi_i\circ P.
\]
Thus every compatible tile in \(\mathscr T\) satisfies
$
        P(T)=P_1(T)\times P_2(T).
$
The symbols \(P_i\) refer to $\mathbb H^n$, whereas the symbols
\(\Pi_i\) below refer to the smaller coordinate groups.

For $i=1,2$, set
$
        \mathbb H_i=V_i\times\RR,
        \
        \Pi_i(u,t)=u,
$
and define the group law on $\mathbb H_i$ by
\begin{equation}
\label{eq:coordinate-Heisenberg-product}
        (u,t)\cdot_i(v,s)
        =(u+v,t+s+S_i(u,v)).
\end{equation}
The Haar measure on this group is denoted by $|\cdot|_{i,3}$.  We write
$|\cdot|_{1,2}$ for product Lebesgue measure on \(V_1\times V_2\).

For $\lambda\in\RR$, recall that the vertical translation on $\mathbb H_i$
is defined by
\begin{equation}
\label{eq:coordinate-vertical-translation}
 \mathsf V_\lambda(u,t)
 =(0,\lambda)\cdot_i(u,t)
 =(u,t+\lambda).
\end{equation}
It preserves horizontal projections, widths, heights, and Haar measure.  We
use the same notation for the image of a set under this map.

We briefly recall the parametrization of the tiles in \(\mathscr T\).  Starting from
the reference tile \(T_0\), we first translate it on the left by the lattice
element \((a_1+a_2,\tau)\), where \(a_i\in\Lambda_i\subset V_i\) and
\(\tau\in c_n\mathbb Z\), and then apply the Heisenberg dilation
\(\delta_q(v,t)=(qv,q^2t)\), where \(q=m^j\).  Thus every such tile has
the form
\[
 T=\delta_q\bigl((a_1+a_2,\tau)T_0\bigr),
 \qquad q=m^j,
 \qquad a_i\in\Lambda_i,
 \qquad \tau\in c_n\mathbb Z.
\]
Here \(a_1+a_2\) is understood through the fixed decomposition
\(\CC^n=V_1\oplus V_2\).

For $i\in\{1,2\}$, write $i^*=3-i$.  If
$\xi\in P_{i^*}(T)$, define the coordinate fibre
\begin{equation}
\label{eq:coordinate-slice-tile-definition}
 \Theta_i^\xi(T)
 =\{(u,t)\in\mathbb H_i:(u+\xi,t)\in T\}.
\end{equation}

For \(i\in\{1,2\}\) and \(\xi\in V_{i^*}\), set
$
 A_{i,\xi}
 :=
 \{(u+\xi,t):u\in V_i,\ t\in\mathbb R\}
 =
 (V_i+\xi)\times\mathbb R,
$
and let
\[
 \iota_{i,\xi}:\mathbb H_i\longrightarrow A_{i,\xi},
 \qquad
 \iota_{i,\xi}(u,t)=(u+\xi,t),
\]
be the coordinate identification.  Then
\[
 \Theta_i^\xi(T)
 =
 \iota_{i,\xi}^{-1}\bigl(T\cap A_{i,\xi}\bigr).
\]
Thus the complementary horizontal coordinate is fixed, but the central
coordinate is not fixed.  This is a coordinate section of \(T\), not a
coordinate projection.

\begin{figure}[htbp]
\centering
\begin{tikzpicture}[
  >=Latex,
  font=\small,
  axis/.style={->,thick,black!75},
  tile/.style={draw=black!75,fill=gray!25,fill opacity=.32,line width=.7pt},
  sliceplane/.style={draw=blue!65!black,fill=blue!22,fill opacity=.34,line width=.7pt},
  fibre/.style={draw=red!70!black,fill=red!45,fill opacity=.62,line width=1.0pt}
]

\begin{scope}[shift={(0,0)}]
  \coordinate (O) at (1.10,0);

  \draw[axis] (O) -- (6.15,0) node[below right] {$V_1$};
  \draw[axis] (O) -- (-0.10,1.35) node[above left] {$V_2$};
  \draw[axis] (O) -- (1.10,5.20) node[above left] {$t\in\mathbb R$};
  \node[anchor=west,font=\bfseries] at (0.25,6.15)
    {Coordinates in $\mathbb H^n$};

  \coordinate (Xi) at (0.68,0.47);
  \fill[blue!70!black] (Xi) circle (1.8pt);
  \node[blue!70!black,below left=1pt of Xi] {$\xi\in P_2(T)$};

  \coordinate (Pll) at (Xi);
  \coordinate (Plr) at ($(Pll)+(4.85,0)$);
  \coordinate (Pul) at ($(Pll)+(0,3.95)$);
  \coordinate (Pur) at ($(Plr)+(0,3.95)$);
  \path[sliceplane] (Pll) -- (Plr) -- (Pur) -- (Pul) -- cycle;
  \node[blue!65!black,align=center] at (3.30,5.25)
    {$A_{1,\xi}=(V_1+\xi)\times\mathbb R$\\[-1pt]
     \scriptsize(the coordinate $v_2=\xi$ is fixed)};

  \coordinate (A)  at (1.55,1.08);
  \coordinate (B)  at (4.48,1.08);
  \coordinate (D)  at ($(A)+(-0.94,0.82)$);
  \coordinate (C)  at ($(B)+(-0.94,0.82)$);
  \coordinate (At) at ($(A)+(0,2.60)$);
  \coordinate (Bt) at ($(B)+(0,2.60)$);
  \coordinate (Dt) at ($(D)+(0,2.60)$);
  \coordinate (Ct) at ($(C)+(0,2.60)$);

  \path[tile] (A)--(B)--(C)--(D)--cycle;
  \path[tile] (At)--(Bt)--(Ct)--(Dt)--cycle;
  \path[tile] (A)--(B)--(Bt)--(At)--cycle;
  \path[tile] (B)--(C)--(Ct)--(Bt)--cycle;
  \path[tile] (C)--(D)--(Dt)--(Ct)--cycle;
  \path[tile] (D)--(A)--(At)--(Dt)--cycle;
  \node[font=\bfseries] at (4.67,3.88) {$T$};

  \coordinate (Fll) at (1.10,1.47);
  \coordinate (Flr) at (4.03,1.47);
  \coordinate (Ful) at ($(Fll)+(0,2.60)$);
  \coordinate (Fur) at ($(Flr)+(0,2.60)$);
  \path[fibre]
    (Fll)
      .. controls (1.88,1.75) and (2.72,1.30) .. (Flr)
    -- (Fur)
      .. controls (2.72,3.79) and (1.88,4.24) .. (Ful)
    -- cycle;
  \node[red!70!black,align=center] at (2.57,2.72)
     {$\iota_{1,\xi}(\Theta_1^\xi(T))$\\[-1pt]
     $=T\cap A_{1,\xi}$\\[-1pt]
     \scriptsize(only $v_2$ is fixed)};
\end{scope}

\draw[->,very thick,blue!65!black]
  (5.75,2.72) -- (7.15,2.72)
  node[midway,above] {$\iota_{1,\xi}^{-1}$};

\begin{scope}[shift={(7.40,0)}]
  \coordinate (O1) at (0,0);
  \draw[axis] (O1) -- (4.65,0) node[below right] {$u\in V_1$};
  \draw[axis] (O1) -- (0,5.15) node[above left] {$t\in\mathbb R$};
  \node[anchor=west,font=\bfseries] at (0.35,6.15)
    {The fibre in $\mathbb H_1=V_1\times\mathbb R$};

  \path[fibre]
    (0.72,1.18)
      .. controls (1.55,1.48) and (2.55,0.98) .. (3.88,1.28)
    -- (3.88,3.78)
      .. controls (2.55,3.48) and (1.55,3.98) .. (0.72,3.68)
    -- cycle;

  \node[red!70!black,align=center] at (2.30,2.48)
    {$\Theta_1^\xi(T)$\\[2pt]
     \scriptsize$=\{(u,t)\in\mathbb H_1:$\\[-1pt]
     \scriptsize$(u+\xi,t)\in T\}$};

\end{scope}

\end{tikzpicture}

\caption{Schematic coordinate fibre for $i=1$.  Only one direction in each
$V_i$ is displayed, and the graph-strip boundary of the tile is suppressed.
The complementary horizontal
coordinate $v_2=\xi$ is fixed, while $u\in V_1$ and the central coordinate
$t$ vary subject to membership in $T$.  The red set in the left panel is the affine slice
$T\cap A_{1,\xi}$.  Pulling it back by
$\iota_{1,\xi}(u,t)=(u+\xi,t)$ gives the coordinate fibre
$\Theta_1^\xi(T)\subset\mathbb H_1$.  The case $i=2$ is obtained by
interchanging $V_1$ and $V_2$.}
\label{fig:coordinate-fibre-schematic}
\end{figure}
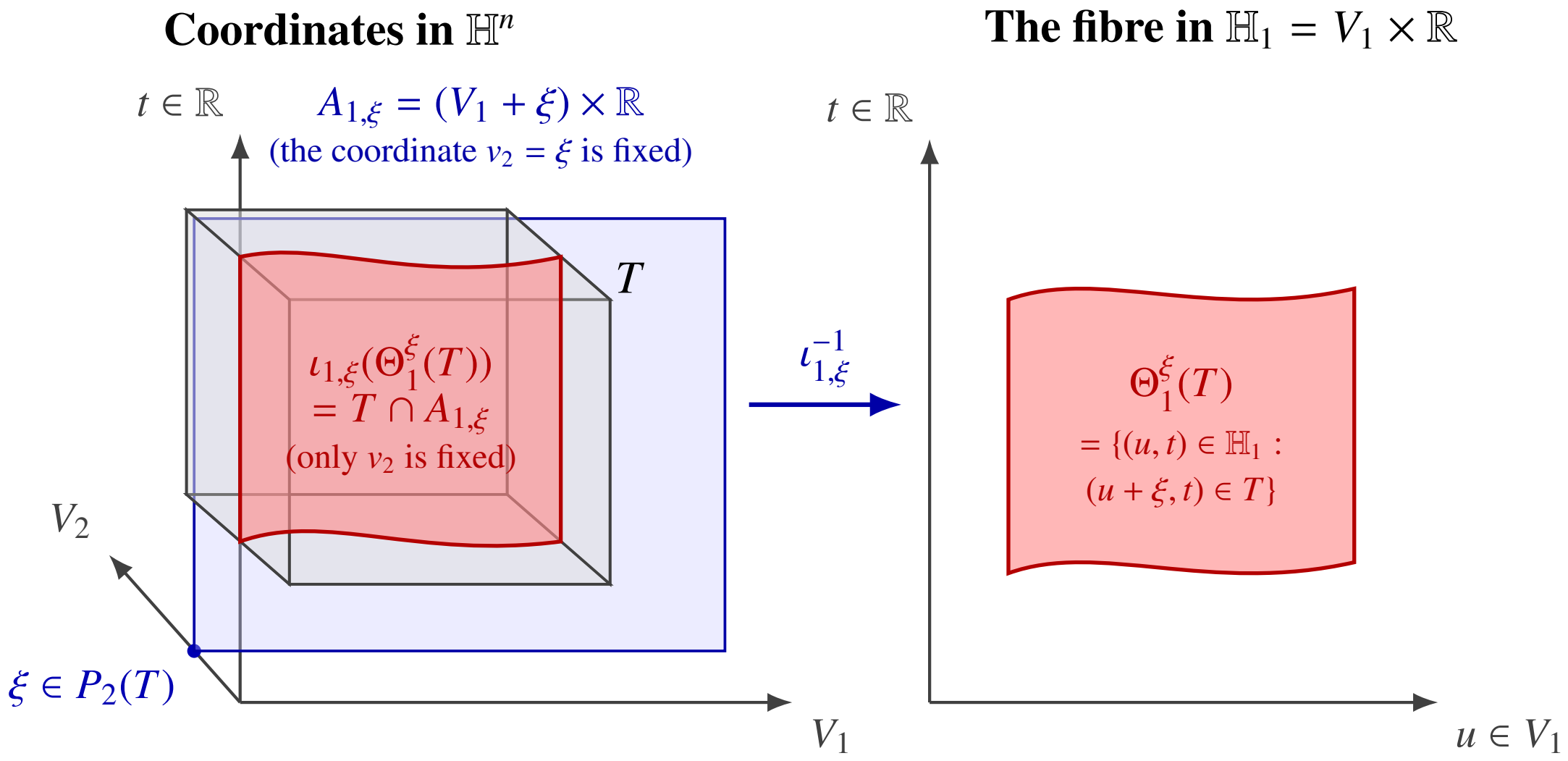

\begin{lemma}
\label{lem:coordinate-fibres-compatible}
Suppose that $v_1=q(a_1+\eta_1)$, with $\eta_1\in Q_1$.  Then
\begin{equation}
\label{eq:v2-coordinate-slice-fixed-basic-tile}
 \Theta_2^{v_1}(T)
 =
 \mathsf V_{\lambda_2(T,v_1)}
 \delta_q\bigl((a_2,0)\cdot_2U_{0,2}\bigr),
\end{equation}
where
$
 \lambda_2(T,v_1)
 =q^2\bigl[\tau+S_1(a_1,\eta_1)+\phi_1(\eta_1)\bigr].
$
Similarly, if $v_2=q(a_2+\eta_2)$, with $\eta_2\in Q_2$, then
\begin{equation}
\label{eq:v1-coordinate-slice-fixed-basic-tile}
 \Theta_1^{v_2}(T)
 =
 \mathsf V_{\lambda_1(T,v_2)}
 \delta_q\bigl((a_1,0)\cdot_1U_{0,1}\bigr),
\end{equation}
where
$
 \lambda_1(T,v_2)
 =q^2\bigl[\tau+S_2(a_2,\eta_2)+\phi_2(\eta_2)\bigr].
$
Thus every nonempty coordinate fibre of a tile in \(\mathscr T\) is a vertical
translate of an $m$-tile in the corresponding smaller Heisenberg group.
It has the same width and the same central height as the tile in \(\mathscr T\).
\end{lemma}

\begin{proof}
We prove the first identity.  By the definition of the lower-dimensional
basic tile,
\[
 U_{0,2}
 =
 \bigl\{(u_2,s):
 u_2\in Q_2,\ 
 \phi_2(u_2)-c_n\leq s<\phi_2(u_2)
 \bigr\}.
\]
For \((u_2,s)\in U_{0,2}\), the group law in \(\mathbb H_2\) gives
$
 (a_2,0)\cdot_2(u_2,s)
 =
 \bigl(a_2+u_2,s+S_2(a_2,u_2)\bigr).
$
Consequently,
\begin{equation}
\label{eq:explicit-fibre-point-map}
 \mathsf V_{\lambda_2(T,v_1)}
 \delta_q\bigl((a_2,0)\cdot_2(u_2,s)\bigr)
 =
 \bigl(
 q(a_2+u_2),
\lambda_2(T,v_1)+q^2[s+S_2(a_2,u_2)]
 \bigr).
\end{equation}

First let \((v_2,t)\in\Theta_2^{v_1}(T)\).  Then
\((v_1+v_2,t)\in T\).  Since
$
 v_1=q(a_1+\eta_1)
  \text{and}\ 
 P_2(T)=q(a_2+Q_2),
$
there is a unique \(u_2\in Q_2\) such that
$
        v_2=q(a_2+u_2).
$
The compatibility conditions
\[
 S(V_1,V_2)=0,
 \qquad
 \phi(\eta_1,u_2)
 =
 \phi_1(\eta_1)+\phi_2(u_2)
\]
show that \((v_1+v_2,t)\in T\) is equivalent to
\[
\begin{aligned}
&q^2\bigl[
 \tau+S_1(a_1,\eta_1)+S_2(a_2,u_2)
 +\phi_1(\eta_1)+\phi_2(u_2)-c_n
 \bigr]
 \leq t
\\
&\hspace{25mm}<
q^2\bigl[
 \tau+S_1(a_1,\eta_1)+S_2(a_2,u_2)
 +\phi_1(\eta_1)+\phi_2(u_2)
 \bigr].
\end{aligned}
\]
Equivalently,
$
 \lambda_2(T,v_1)+q^2\bigl[
 S_2(a_2,u_2)+\phi_2(u_2)-c_n
 \bigr]
 \leq t
 <
 \lambda_2(T,v_1)+q^2\bigl[
 S_2(a_2,u_2)+\phi_2(u_2)
 \bigr].
$
Define
\[
        s
        :=
        q^{-2}(t-\lambda_2(T,v_1))-S_2(a_2,u_2).
\]
Then
$
        \phi_2(u_2)-c_n
        \leq s
        <
        \phi_2(u_2),
$
so \((u_2,s)\in U_{0,2}\).  Formula
\eqref{eq:explicit-fibre-point-map} now gives
\[
 (v_2,t)
 =
 \mathsf V_{\lambda_2(T,v_1)}
 \delta_q\bigl((a_2,0)\cdot_2(u_2,s)\bigr).
\]
This proves one inclusion.

Conversely, suppose that
$
 (v_2,t)
 \in
 \mathsf V_{\lambda_2(T,v_1)}
 \delta_q\bigl((a_2,0)\cdot_2U_{0,2}\bigr).
$
Then there is \((u_2,s)\in U_{0,2}\) such that
\[
 v_2=q(a_2+u_2),
 \qquad
 t=\lambda_2(T,v_1)+q^2[s+S_2(a_2,u_2)].
\]
Since
$
 \phi_2(u_2)-c_n
 \leq s
 <
 \phi_2(u_2),
$
we obtain
\[
 \lambda_2(T,v_1)+q^2\bigl[
 S_2(a_2,u_2)+\phi_2(u_2)-c_n
 \bigr]
 \leq t
 <
 \lambda_2(T,v_1)+q^2\bigl[
 S_2(a_2,u_2)+\phi_2(u_2)
 \bigr].
\]
This is exactly the condition
$
        (v_1+v_2,t)\in T.
$
Hence \((v_2,t)\in\Theta_2^{v_1}(T)\), which proves the reverse
inclusion.

The second identity follows from the same calculation after interchanging
the indices \(1\) and \(2\).  The half-open conventions make these
representations unique outside the null boundaries excluded above.
\end{proof}

\begin{lemma}
\label{lem:coordinate-slice-tile-systems}
Fix $i\in\{1,2\}$ and an admissible point
$\xi\in V_{i^*}\setminus\mathcal B_{i^*}$.  For
$q=m^j$, set
$$
 \mathscr T_{i,\xi,j}
 =
 \{\Theta_i^\xi(T):T\in\mathscr T_j,\ 
                    \xi\in P_{i^*}(T)\}.
$$
Then $\mathscr T_{i,\xi}=\bigcup_j\mathscr T_{i,\xi,j}$ is a coherent
vertically translated regular $m$-tile system on $\mathbb H_i$.
More precisely:

\begin{enumerate}
\item The fibres at each scale partition $\mathbb H_i$, up to null
      boundaries.

\item The fibre system is nested.  In particular, if $T'\subseteq T$
      and $\xi\in P_{i^*}(T')$, then
      $
              \Theta_i^\xi(T')\subseteq\Theta_i^\xi(T).
      $

\item For every nonempty fibre,
      $
       \Pi_i(\Theta_i^\xi(T))=P_i(T),\ 
       \wid(\Theta_i^\xi(T))=\wid(T),\ 
       \heit(\Theta_i^\xi(T))=\heit(T).
      $

\item Suppose that $\xi\in P_{i^*}(T)$.  If
      $Q\subseteq P_i(T)$ is an $m$-adic cube of side length
      $r\leq\wid(T)$, let $Q_{i^*}(\xi,r)$ be the unique
      $m$-adic cube in $V_{i^*}$ of side length $r$ that contains
      $\xi$.  Then $T$ has a descendant $T'$ such that
      $
       P_i(T')=Q,\
       P_{i^*}(T')=Q_{i^*}(\xi,r),\
       \wid(T')=r.
      $

\item Let $T^{(1)}$ be the unique parent of $T$ in \(\mathscr T\).  Then the
      unique parent of $\Theta_i^\xi(T)$ in the fibre system is
      $\Theta_i^\xi(T^{(1)})$.  More generally, every fibre ancestor of
      $\Theta_i^\xi(T)$ is the fibre of the corresponding unique 
      ancestor of $T$ in \(\mathscr T\).

\item Suppose
      $
       \Theta_i^\xi(T)
       =\mathsf V_\lambda
        \delta_q\bigl((a_i,0)\cdot_iU_{0,i}\bigr).
      $
      First apply $\mathsf V_{-\lambda}$, then the inverse dilation and
      the inverse left translation, so that this fibre tile becomes
      $U_{0,i}$.  After this normalization, the triangular map
      $$
       (u,t)\longmapsto
       \bigl(u,c_n^{-1}(t-\phi_i(u))\bigr)
      $$
      sends all of its descendant fibre shards onto the corresponding
      $m$-adic horizontal and $m^2$-adic central rectangles.
      The flattening and tube--shard constants are independent of $\xi$.

\item If $T^-\subseteq T^+$ and
      $\xi\in P_{i^*}(T^-)$, then
      $
       R_i^\xi(T^-,T^+)
       =
       \Pi_i^{-1}\bigl(\Pi_i(\Theta_i^\xi(T^-))\bigr)
       \cap\Theta_i^\xi(T^+)
      $
      is a shard in the fibre system.  Its width is
      $\wid(T^-)$, its height is $\heit(T^+)$, and
      $
       |R_i^\xi(T^-,T^+)|_{i,3}
       =|P_i(T^-)|\,\heit(T^+).
      $
\end{enumerate}
\end{lemma}

\begin{proof}
At each scale the tiles in \(\mathscr T\) partition $\mathbb H^n$.  Intersecting
that partition with the affine coordinate plane on which the complementary
coordinate equals $\xi$ proves (1).  Since
\(\xi\notin\mathcal B_{i^*}\), the remaining boundary sections lie in
horizontal cube boundaries or graph boundaries, both of which are null in
\(\mathbb H_i\).  Tiles in \(\mathscr T\) are nested or
disjoint, so taking fibres proves (2).  Part (3) follows from
Lemma~\ref{lem:coordinate-fibres-compatible} and the product form of the
horizontal projections.

For (4), since $\xi\in P_{i^*}(T)$ and $r\leq\wid(T)$, the nested
grid property gives
$
 Q_{i^*}(\xi,r)\subseteq P_{i^*}(T).
$

Set
$
 \widetilde Q_i=Q,\
 \widetilde Q_{i^*}=Q_{i^*}(\xi,r).
$
Then
$\widetilde Q_1\times\widetilde Q_2\subseteq P(T)$, in the fixed
$V_1\times V_2$ order.  Lemma~\ref{lem:flag-adapted-realization} gives
the required descendant $T'$.  Its complementary projection contains
$\xi$, so its fibre is nonempty.

For (5), let $T^{(1)}$ be the unique parent of $T$ in \(\mathscr T\).  Part (2)
gives
$
 \Theta_i^\xi(T)\subseteq\Theta_i^\xi(T^{(1)}).
$

At the parent scale, part (1) says that the fibre tiles form a partition.
Therefore $\Theta_i^\xi(T^{(1)})$ is the unique fibre tile at that scale
which contains $\Theta_i^\xi(T)$.  It is the fibre parent.  Repeating
this argument proves the statement for every ancestor.  This tile in \(\mathscr T\)
is also unique: if another tile in \(\mathscr T\) at the same scale had the same
fibre parent, an interior point of that fibre would correspond to a point
in both tiles in \(\mathscr T\).  The partition of $\mathbb H^n$ by the tiles at that scale would then
force the two tiles to be equal.

For (6), write the fibre tile in the form
$
 \Theta_i^\xi(T)
 =\mathsf V_\lambda
  \delta_q\bigl((a_i,0)\cdot_iU_{0,i}\bigr).
$
The map
$$
 \mathcal N_{T,\xi}(u,t)
 =(a_i,0)^{-1}\cdot_i
   \delta_{1/q}\bigl(\mathsf V_{-\lambda}(u,t)\bigr)
$$
sends this fibre tile to $U_{0,i}$.  We must check that it sends the
whole descendant fibre tree to the regular lower-dimensional tree.

It is enough to check one generation.  Normalize the parent in \(\mathscr T\) to
$T_0$ and fix the complementary horizontal
coordinate $\eta_{i^*}\in Q_{i^*}$.  Let $a_{i^*}$ be the fixed digit of
the child containing this coordinate, and write
$$
        m\eta_{i^*}=a_{i^*}+\eta'_{i^*},
        \qquad \eta'_{i^*}\in Q_{i^*}.
$$
The lower refinement identity gives
$$
 m^2\phi_{i^*}(\eta_{i^*})
 =
 \phi_{i^*}(\eta'_{i^*})
 +S_{i^*}(a_{i^*},\eta'_{i^*})
 +K_{i^*}(a_{i^*})c_n.
$$
It follows directly from
\eqref{eq:compatible-ambient-refinement} that the fibre of the
child in \(\mathscr T\) indexed by $(a_i,a_{i^*},\nu)$, where
$0\leq\nu\leq m^2-1$, is
$$
 \mathsf V_{\phi_{i^*}(\eta_{i^*})}
 \delta_{1/m}
 \bigl((a_i,(K_i(a_i)-\nu)c_n)\cdot_i U_{0,i}\bigr).
$$
The vertical shift is independent of $a_i$ and $\nu$.  As $\nu$ runs
from $0$ to $m^2-1$, every lower central child occurs.  The normalized
parent has the same vertical shift.  After applying the inverse vertical
translation, its fibre children are exactly the children in the regular
lower-dimensional system.
Induction gives the same statement for every descendant.  The triangular
map
$$
 \mathcal F_i(u,t)
 =\bigl(u,c_n^{-1}(t-\phi_i(u))\bigr)
$$
then sends the regular lower-dimensional descendant shards to the
corresponding $m$-adic horizontal and $m^2$-adic central rectangles.  The inverse
vertical translation preserves measure, widths, heights, and containment.
The flattening and tube--shard constants are therefore independent of
$\xi$.

To make the translated-grid indexing explicit, fix \(q=m^j\) and write
uniquely
\[
        \xi=q(a_{i^*}+\eta_{i^*}),
        \qquad
        a_{i^*}\in\Lambda_{i^*},
        \qquad
        \eta_{i^*}\in Q_{i^*}.
\]
For \(a_i\in\Lambda_i\) and \(\tau\in c_n\mathbb Z\), set
$ T_{a_i,\tau}
 :=
 \delta_q\bigl((a_i+a_{i^*},\tau)T_0\bigr),\ 
 U_{a_i,\tau}
 :=
 \delta_q\bigl((a_i,\tau)\cdot_iU_{0,i}\bigr).
$

Lemma~\ref{lem:coordinate-fibres-compatible} gives
\[
 \Theta_i^\xi(T_{a_i,\tau})
 =
 \mathsf V_{\mu_{i,\xi,j}}U_{a_i,\tau},
 \qquad
 \mu_{i,\xi,j}
 =
 q^2\bigl[
 S_{i^*}(a_{i^*},\eta_{i^*})
 +\phi_{i^*}(\eta_{i^*})
 \bigr].
\]
The number \(\mu_{i,\xi,j}\) is independent of \(a_i\) and \(\tau\).
Thus, at each scale, the fibre tiles are a vertically translated copy of
the regular lower-dimensional tiles.

In fact, one vertical translation works at every scale.  Write
$a_{i^*}=ma'+a''$ with $a'\in\Lambda_{i^*}$ and $a''\in A_{i^*}$.  The fixed
point equation for $\phi_{i^*}$ gives
\[
 \mu_{i,\xi,j+1}-\mu_{i,\xi,j}
 =q^2\bigl[mS_{i^*}(a',a'')+K_{i^*}(a'')c_n\bigr]
 \in q^2c_n\mathbb Z .
\]
A vertical translation by an element of $q^2c_n\mathbb Z$ maps the regular
grid at each scale at most $q$ onto itself.  Hence
$\mathsf V_{\mu_{i,\xi,j+1}}$ and $\mathsf V_{\mu_{i,\xi,j}}$ give the same
fibre grids at these scales.  If $j$ is large, then $a_{i^*}=0$, so
$a'=a''=0$ and $\mu_{i,\xi,j+1}=\mu_{i,\xi,j}$, because $K_{i^*}(0)=0$.
The final value of $\mu_{i,\xi,j}$ depends only on $\xi$, and translation by
this value sends the regular grid onto the fibre grid at every scale.

The nesting across scales follows from \textup{(2)}, and
\textup{(5)} identifies the parent of each fibre tile.  Together with
\textup{(1)} and the local change of coordinates in \textup{(6)}, this
proves the coherence required in
Definition~\ref{def:coherent-translated-b-system}.

Finally, (7) is the definition of a shard in the coherent fibre system.
The upper fibre has constant vertical length $\heit(T^+)$ over its
horizontal projection, which gives the measure formula.
\end{proof}

The three-parameter argument uses the two directional estimates in
Proposition~\ref{prop:directional-b-shard-journe}.  We record their uniform
versions for the coordinate fibre systems.

For a fibre shard, we use the notation
$
        (Q,U):=\Pi_i^{-1}(Q)\cap U,
        \ 
        \ell(Q)\leq \wid(U).
$
We use the conventions \(Q^{(0)}=Q\) and \(U^{(0)}=U\).

\begin{corollary}
\label{cor:fibre-directional-covering}
Fix a fibre system, $0<\theta<1$, and
$\omega(t)=t^\delta$, where $\delta>0$.
Let $E$ be a measurable union of fibre shards with finite measure.

(1) Let $\mathscr F_{\rm c}(E)$ be a family of fibre shards
      $(Q,U)\subseteq E$ whose central parent
      $(Q,U^{(1)})$ is not contained in $E$.  Write
      $
              \wid(U)=m^{k_0}\ell(Q).
      $
      For each $(Q,U)\in\mathscr F_{\rm c}(E)$, there is a density
      ancestor $(\overline Q,\overline U)$ with
      $
       |(\overline Q,\overline U)\cap E|>
       \theta|(\overline Q,\overline U)|.
      $
      It lies on the canonical horizontal chain: either
      $$
       \overline Q=Q^{(r)},\qquad
       \overline U=U,\qquad 0\leq r<k_0,
      $$
      or
      $$
       \overline Q=Q^{(k_0+s)},\qquad
       \overline U=U^{(s)}
      $$
      for some $s\geq0$.  Moreover,
      $$
       \bigg|
       \bigcup_{(Q,U)\in\mathscr F_{\rm c}(E)}
       (\overline Q,\overline U)
       \bigg|
       \lesssim_\theta |E|
      $$
      and
      \begin{equation}
      \label{eq:fibre-directional-horizontal-packing}
       \sum_{(Q,U)\in\mathscr F_{\rm c}(E)}
       |(Q,U)|\,
       \omega\!\left(\frac{\ell(Q)}{\ell(\overline Q)}\right)
       \lesssim_{\theta,\delta}|E|.
      \end{equation}

(2) Fix an $m$-adic length $L$.  Let
      $\mathscr F_{\rm h}^{L}(E)$ be a family of fibre shards
      $(Q,U)\subseteq E$ with
      $\ell(Q)\leq L\leq\wid(U)$, such that either
      $\ell(Q)=L$ or
      $
              (Q^{(1)},U)\not\subseteq E.
      $
      For each $(Q,U)\in\mathscr F_{\rm h}^{L}(E)$, there is a
      central ancestor $(Q,\overline U)$ with the same horizontal
      footprint and
      $
       |(Q,\overline U)\cap E|>
       \theta|(Q,\overline U)|.
      $
      Furthermore,
      $$
       \bigg|
       \bigcup_{(Q,U)\in\mathscr F_{\rm h}^{L}(E)}
       (Q,\overline U)
       \bigg|
       \lesssim_\theta |E|
      $$
      and
      \begin{equation}
      \label{eq:fibre-directional-central-packing}
       \sum_{(Q,U)\in\mathscr F_{\rm h}^{L}(E)}
       |(Q,U)|\,
       \omega\!\left(
       \frac{\heit(U)}{\heit(\overline U)}
       \right)
       \lesssim_{\theta,\delta}|E|.
      \end{equation}
The constants are independent of the fibre parameter and, in part
\textup{(2)}, of $L$.
In \textup{(1)} it suffices that, for each fixed $Q$, the tiles $U$
are pairwise disjoint.  In \textup{(2)} the horizontal maximality
condition can be replaced by the pairwise disjointness of the cubes
$Q$ for each fixed $U$.
\end{corollary}

\begin{proof}
Fix a fibre system $\mathscr T_{i,\xi}$.  By
Lemma~\ref{lem:coordinate-slice-tile-systems}, this is a coherent
vertically translated regular $m$-tile system on $\mathbb H_i$, where
$m=2n+1$.  Apply
Proposition~\ref{prop:directional-b-shard-journe} with $b=m$.

Part \textup{(1)} of that proposition gives the horizontal--balanced
density ancestor and
\eqref{eq:fibre-directional-horizontal-packing}.  Part \textup{(2)},
applied to the horizontal tree truncated at $L$, gives the
central density ancestor and
\eqref{eq:fibre-directional-central-packing}.  Since
$\omega(t)=t^\delta$, the decay factors in the proposition are exactly
those used here.
The last two assertions follow from the corresponding disjointness
conditions in Proposition~\ref{prop:directional-b-shard-journe}.

The constants are independent of the fibre parameter by
Lemma~\ref{lem:coordinate-slice-tile-systems} and because vertical
translations do not change the constants in
Proposition~\ref{prop:directional-b-shard-journe}.  The
constant in part \textup{(2)} is also independent of $L$.
\end{proof}

We now return to three-parameter flag shards.  Let
$
        T_1\subseteq T_2\subseteq T_3,
        \ 
        I=P_1(T_1),
        \ 
        J=P_2(T_2),
$
and
\begin{equation}\label{eq:flag-shard-IJ-again}
        R(I,J,T_3)
        :=
        P^{-1}(I\times J)\cap T_3.
\end{equation}
This is a flag-adapted shard.  The next lemma identifies its coordinate fibres.

\begin{lemma}
\label{lem:coordinate-shadows-are-shards}
Let $R=R(I,J,T_3)$ be as above.  Choose
\(\alpha\in I\setminus\mathcal B_1\) and
\(\beta\in J\setminus\mathcal B_2\).  Define
$$
 R_{\alpha}^{2,3}
 :=\{(v,t)\in\mathbb H_2:(\alpha+v,t)\in R\}\quad{\rm and}\quad
  R_{\beta}^{1,3}
 :=\{(u,t)\in\mathbb H_1:(u+\beta,t)\in R\}.
$$
Then:

\noindent (1) $
         R_{\alpha}^{2,3}
        =
        \Pi_2^{-1}(J)\cap \Theta_2^\alpha(T_3)
        =
        \Pi_2^{-1}\bigl(\Pi_2(\Theta_2^\alpha(T_2))\bigr)
        \cap\Theta_2^\alpha(T_3).
$
This is an ordinary two-parameter shard in the fibre tile system on
$\mathbb H_2$.  Its width is $\ell(J)$, its height is $\heit(T_3)$, and
$
        | R_{\alpha}^{2,3}|_{2,3}
        =|J|\,\heit(T_3).
$

\noindent (2) Let $Q_2(\beta,\ell(I))$ be the unique $m$-adic cube in $V_2$ of side
length $\ell(I)$ containing $\beta$.  There is a descendant
$S_\beta\subseteq T_2$ such that
$
        \wid(S_\beta)=\ell(I),
        \ P_1(S_\beta)=I,
        \ P_2(S_\beta)=Q_2(\beta,\ell(I)).
$
Moreover
$$
         R_{\beta}^{1,3}
        =
        \Pi_1^{-1}(I)\cap\Theta_1^\beta(T_3)
        =
        \Pi_1^{-1}\bigl(\Pi_1(\Theta_1^\beta(S_\beta))\bigr)
        \cap\Theta_1^\beta(T_3).
$$
This is an ordinary two-parameter shard in the fibre tile system on
$\mathbb H_1$.  Its width is $\ell(I)$, its height is $\heit(T_3)$, and
$
        | R_{\beta}^{1,3}|_{1,3}
        =|I|\,\heit(T_3).
$

\noindent (3) The horizontal shadow is
$
        P( R)=I\times J\subset V_1\times V_2,
        \ 
        \ell(I)\leq\ell(J).
$
Consequently,
$
        | R(I,J,T_3)|
        =|I|\,|J|\,\heit(T_3)
        =|I|\,| R_\alpha^{2,3}|_{2,3}
        =|J|\,| R_\beta^{1,3}|_{1,3}.
$
\end{lemma}

\begin{proof}
For (1), since $\alpha\in I=P_1(T_1)$ and
$T_1\subseteq T_2\subseteq T_3$, we have
$\alpha\in P_1(T_2)$ and $\alpha\in P_1(T_3)$.  Lemma~\ref{lem:coordinate-slice-tile-systems}
gives
$
        \Theta_2^\alpha(T_2)\subseteq\Theta_2^\alpha(T_3),
        \
        \Pi_2(\Theta_2^\alpha(T_2))=P_2(T_2)=J.
$
Thus
$$
         R_\alpha^{2,3}
        =
        \Pi_2^{-1}\bigl(\Pi_2(\Theta_2^\alpha(T_2))\bigr)
        \cap\Theta_2^\alpha(T_3),
$$
which is the two-parameter shard generated by the nested fibre tiles
$\Theta_2^\alpha(T_2)\subseteq\Theta_2^\alpha(T_3)$.  The width, height, and
measure follow from Lemma~\ref{lem:coordinate-slice-tile-systems}.

For (2), since $\ell(I)\leq\ell(J)$ and $\beta\in J=P_2(T_2)$, the cube
$Q_2(\beta,\ell(I))$ is contained in $J$.  The nesting of the 
tiles in \(\mathscr T\) also gives $I\subseteq P_1(T_2)$.  Hence
$
 I\times Q_2(\beta,\ell(I))\subseteq P(T_2).
$
Lemma~\ref{lem:flag-adapted-realization}, applied inside $T_2$, gives a descendant
$S_\beta\subseteq T_2$ with the stated projections.  Then
$\beta\in P_2(S_\beta)$ and
$
        \Theta_1^\beta(S_\beta)\subseteq\Theta_1^\beta(T_3),
        \ 
        \Pi_1(\Theta_1^\beta(S_\beta))=I.
$
Therefore
$$
         R_\beta^{1,3}
        =
        \Pi_1^{-1}\bigl(\Pi_1(\Theta_1^\beta(S_\beta))\bigr)
        \cap\Theta_1^\beta(T_3),
$$
which is the two-parameter shard generated by
$\Theta_1^\beta(S_\beta)\subseteq\Theta_1^\beta(T_3)$.  Again, the width, height,
and measure follow from Lemma~\ref{lem:coordinate-slice-tile-systems}.

For (3), the horizontal projection is exactly $I\times J$.  Since
$T_1\subseteq T_2$, we have $\ell(I)=\wid(T_1)\leq\wid(T_2)=\ell(J)$.
Finally, every compatible tile is a translate and a dilation of the graph
strip in \eqref{eq:compatible-ambient-basic-tile}.  Therefore the vertical
section of $T_3$ above every point of $I\times J$ has length
$\heit(T_3)$.  Hence
$$
        | R(I,J,T_3)|=|I|\,|J|\,\heit(T_3),
$$
and the displayed factorizations follow.
\end{proof}

We now fix the notation used later.  For each \(m\)-adic cube
\(I\subset V_1\), choose once and for all a point
\(\alpha_I\in I\setminus\mathcal B_1\).  For each \(m\)-adic cube
\(J\subset V_2\), choose once and for all a point
\(\beta_J\in J\setminus\mathcal B_2\).  When the fibre point is shown
explicitly, we write
$$
        \operatorname{Sh}_{2,3}^{I;\alpha}(J,T_3)
        :=\{(v,t)\in\mathbb H_2:(\alpha+v,t)\in R(I,J,T_3)\},
        \qquad \alpha\in I\setminus\mathcal B_1,
$$
and
$$
        \operatorname{Sh}_{1,3}^{J;\beta}(I,T_3)
        :=\{(u,t)\in\mathbb H_1:(u+\beta,t)\in R(I,J,T_3)\},
        \qquad \beta\in J\setminus\mathcal B_2.
$$
The default fibres and the horizontal shadow are
$$
        \operatorname{Sh}_{2,3}^{I}(J,T_3)
        :=\operatorname{Sh}_{2,3}^{I;\alpha_I}(J,T_3),
        \qquad
        \operatorname{Sh}_{1,3}^{J}(I,T_3)
        :=\operatorname{Sh}_{1,3}^{J;\beta_J}(I,T_3),
        \qquad
        \operatorname{Sh}_{1,2}^{T_3}(I,J):=I\times J.
$$
The symbol \(\operatorname{Sh}\) is incidence notation.  The first two
sets are coordinate fibres, not coordinate projections.

For a fixed cube \(I\), a pair \((J,T_3)\) is called admissible if
\( R(I,J,T_3)\in\mathfrak R_{\mathrm{flag}}\).  For a fixed cube
\(J\), a pair \((I,T_3)\) is called admissible if the same condition holds.
For a fixed top tile \(T_3\), a horizontal pair \((I,J)\) is called
admissible if \( R(I,J,T_3)\in\mathfrak R_{\mathrm{flag}}\).

Fix a base cube \(I_0\) and a pair \((J,T_3)\), and let
$
        I_0\subseteq I_1\subseteq\cdots\subseteq I_r
$
be an ancestor chain starting at $I_0$.  For every \(k\) such that
\( R(I_k,J,T_3)\in\mathfrak R_{\mathrm{flag}}\), all \((2,3)\)
fibres in this comparison are taken at the common point
\(\alpha_{I_0}\).  Thus a fibre associated with \(I_k\) is written as
\[
        \operatorname{Sh}_{2,3}^{I_k;\alpha_{I_0}}(J,T_3),
        \qquad 0\leq k\leq r,
\]
rather than as the default fibre
\(\operatorname{Sh}_{2,3}^{I_k;\alpha_{I_k}}(J,T_3)\).  This is allowed because
\(\alpha_{I_0}\in I_0\subseteq I_k\).  Taking all fibres at the same point
places them in the same fibre tile system
\(\mathscr T_{2,\alpha_{I_0}}\).  If the corresponding full flag shards
are nested, taking their fibres at this common point preserves their
containment.

Similarly, fix a base cube \(J_0\) and a pair \((I,T_3)\), and let
$
        J_0\subseteq J_1\subseteq\cdots\subseteq J_s
$
be an ancestor chain starting at $J_0$.  For every \(k\) such that
\( R(I,J_k,T_3)\in\mathfrak R_{\mathrm{flag}}\), all \((1,3)\)
fibres in this comparison are taken at the common point
\(\beta_{J_0}\).  Thus a fibre associated with \(J_k\) is written as
\[
        \operatorname{Sh}_{1,3}^{J_k;\beta_{J_0}}(I,T_3).
\]
Again, containment is preserved whenever the corresponding full flag
shards are nested.

We next define the lifts from the lower-dimensional incidence pairs to full
flag shards.  For a family \(\mathcal F\) of admissible pairs \((J,T_3)\)
and a fixed cube \(I\), set
\[
        \operatorname{Lift}_{I}^{2,3}(\mathcal F)
        :=
        \bigcup_{(J,T_3)\in\mathcal F}
         R(I,J,T_3).
\]
For a family \(\mathcal F\) of admissible pairs \((I,T_3)\) and a fixed
cube \(J\), set
\[
        \operatorname{Lift}_{J}^{1,3}(\mathcal F)
        :=
        \bigcup_{(I,T_3)\in\mathcal F}
         R(I,J,T_3).
\]
For a family \(\mathcal F\) of admissible horizontal pairs \((I,J)\) and
a fixed top tile \(T_3\), set
\[
        \operatorname{Lift}_{T_3}^{1,2}(\mathcal F)
        :=
        \bigcup_{(I,J)\in\mathcal F}
         R(I,J,T_3).
\]
These lifts are not Cartesian products.  They record which full flag
shards are attached to the lower-dimensional pairs.  Their arguments are
indexed families of incidence pairs, not geometric subsets of a fibre.

\begin{lemma}
\label{lem:shadow-disintegration}
The following identities hold for every admissible choice of fibre point.
For a fixed cube \(I\), every finite family \(\mathcal F\) of admissible
pairs \((J,T_3)\), and every
\(\alpha\in I\setminus\mathcal B_1\),
\[
        |\operatorname{Lift}_{I}^{2,3}(\mathcal F)|
        =
        |I|\,
        \bigg|
        \bigcup_{(J,T_3)\in\mathcal F}
        \operatorname{Sh}_{2,3}^{I;\alpha}(J,T_3)
        \bigg|_{2,3}
        =
        |I|\,
        \bigg|
        \bigcup_{(J,T_3)\in\mathcal F}
        \operatorname{Sh}_{2,3}^{I}(J,T_3)
        \bigg|_{2,3}.
\]
For a fixed cube \(J\), every finite family \(\mathcal F\) of admissible
pairs \((I,T_3)\), and every
\(\beta\in J\setminus\mathcal B_2\),
\[
        |\operatorname{Lift}_{J}^{1,3}(\mathcal F)|
        =
        |J|\,
        \bigg|
        \bigcup_{(I,T_3)\in\mathcal F}
        \operatorname{Sh}_{1,3}^{J;\beta}(I,T_3)
        \bigg|_{1,3}
        =
        |J|\,
        \bigg|
        \bigcup_{(I,T_3)\in\mathcal F}
        \operatorname{Sh}_{1,3}^{J}(I,T_3)
        \bigg|_{1,3}.
\]
For a fixed top tile \(T_3\) and every finite family \(\mathcal F\) of
admissible horizontal pairs \((I,J)\),
\[
        |\operatorname{Lift}_{T_3}^{1,2}(\mathcal F)|
        =
        \heit(T_3)\,
        \bigg|
        \bigcup_{(I,J)\in\mathcal F}
        \operatorname{Sh}_{1,2}^{T_3}(I,J)
        \bigg|_{1,2}.
\]
The same identities hold for countable admissible families by taking
increasing finite subfamilies and applying monotone convergence.
\end{lemma}

\begin{proof}
We prove the \((2,3)\) identity.  Write
$
        \mathcal F
        =
        \{(J_\lambda,T_\lambda):1\leq\lambda\leq N\}.
$
For \(\alpha\in I\setminus\mathcal B_1\), put
$$
 E_\lambda^\alpha
 :=
 \operatorname{Sh}_{2,3}^{I;\alpha}
 (J_\lambda,T_\lambda)
 =
 \Pi_2^{-1}(J_\lambda)
 \cap
 \Theta_2^\alpha(T_\lambda).
$$
We first show that
\[
        \bigg|
        \bigcup_{\lambda=1}^{N}E_\lambda^\alpha
        \bigg|_{2,3}
\]
is independent of \(\alpha\in I\setminus\mathcal B_1\).

Let \(A\) be a nonempty subset of \(\{1,\ldots,N\}\).  If the cubes
\(\{J_\lambda:\lambda\in A\}\) are not linearly ordered by inclusion,
then two of them are disjoint, since they belong to one \(m\)-adic grid.
Therefore
\[
        \bigcap_{\lambda\in A}E_\lambda^\alpha
        =
        \varnothing
\]
for every \(\alpha\in I\setminus\mathcal B_1\).  The same conclusion holds if the
tiles \(\{T_\lambda:\lambda\in A\}\) in \(\mathscr T\) are not linearly ordered by
inclusion, since two tiles in \(\mathscr T\) in the coherent tile system are either
nested or disjoint.

Suppose now that both families are linearly ordered by inclusion.  Let
\(J_A\) be the smallest cube among the \(J_\lambda\), and let \(T_A\) be
the smallest tile among the \(T_\lambda\), for \(\lambda\in A\).  Since
each \( R(I,J_\lambda,T_\lambda)\) is a flag shard,
\[
        I\subseteq P_1(T_\lambda),
        \qquad
        J_\lambda\subseteq P_2(T_\lambda).
\]
In particular,
$
        \alpha\in P_1(T_A).
$

Choose \(\lambda_A\in A\) such that \(T_{\lambda_A}=T_A\).  Since \(J_A\)
is contained in every \(J_\lambda\),
$
        J_A
        \subseteq
        J_{\lambda_A}
        \subseteq
        P_2(T_{\lambda_A})
        =
        P_2(T_A).
$
The nesting property of the fibre tile system now gives
\[
\begin{aligned}
 \bigcap_{\lambda\in A}E_\lambda^\alpha
 &=
 \Pi_2^{-1}
 \bigg(
        \bigcap_{\lambda\in A}J_\lambda
 \bigg)
 \cap
 \bigg(
        \bigcap_{\lambda\in A}
        \Theta_2^\alpha(T_\lambda)
 \bigg)
  =
 \Pi_2^{-1}(J_A)
 \cap
 \Theta_2^\alpha(T_A).
\end{aligned}
\]
By Lemma~\ref{lem:coordinate-slice-tile-systems}, this is a fibre shard,
and
\[
 \bigg|
 \bigcap_{\lambda\in A}E_\lambda^\alpha
 \bigg|_{2,3}
 =
 |J_A|\,\heit(T_A).
\]
This quantity is independent of \(\alpha\).  Thus the measure of every
finite intersection of the sets \(E_\lambda^\alpha\), including those
intersections that are empty, is independent of
\(\alpha\in I\setminus\mathcal B_1\).

The finite inclusion--exclusion formula therefore shows that
\[
        \bigg|
        \bigcup_{\lambda=1}^{N}E_\lambda^\alpha
        \bigg|_{2,3}
\]
is independent of \(\alpha\).  Since
$
        \operatorname{Sh}_{2,3}^{I}(J_\lambda,T_\lambda)
        =
        \operatorname{Sh}_{2,3}^{I;\alpha_I}
        (J_\lambda,T_\lambda),
$
we obtain
\[
 \bigg|
 \bigcup_{\lambda=1}^{N}
 \operatorname{Sh}_{2,3}^{I;\alpha}
 (J_\lambda,T_\lambda)
 \bigg|_{2,3}
 =
 \bigg|
 \bigcup_{\lambda=1}^{N}
 \operatorname{Sh}_{2,3}^{I}
 (J_\lambda,T_\lambda)
 \bigg|_{2,3}.
\]

For almost every \(\alpha\in I\), the \((2,3)\) coordinate fibre of
\(\operatorname{Lift}_{I}^{2,3}(\mathcal F)\) over \(\alpha\) is
\[
        \bigcup_{\lambda=1}^{N}
        \operatorname{Sh}_{2,3}^{I;\alpha}
        (J_\lambda,T_\lambda).
\]
Fubini's theorem and the fibre-point independence just proved give
\[
\begin{aligned}
 |\operatorname{Lift}_{I}^{2,3}(\mathcal F)|
 &=
 \int_I
 \bigg|
 \bigcup_{\lambda=1}^{N}
 \operatorname{Sh}_{2,3}^{I;\alpha}
 (J_\lambda,T_\lambda)
 \bigg|_{2,3}
 \,d\alpha
 =
 |I|\,
 \bigg|
 \bigcup_{\lambda=1}^{N}
 \operatorname{Sh}_{2,3}^{I}
 (J_\lambda,T_\lambda)
 \bigg|_{2,3}.
\end{aligned}
\]
This proves the first identity.

The second identity follows by interchanging the two coordinate groups.
For the third identity, observe that
\[
 \operatorname{Lift}_{T_3}^{1,2}(\mathcal F)
 =
 P^{-1}
 \bigg(
        \bigcup_{(I,J)\in\mathcal F}I\times J
 \bigg)
 \cap T_3.
\]
Every vertical section of \(T_3\) above its horizontal footprint has
length \(\heit(T_3)\).  Hence Fubini's theorem gives
\[
 |\operatorname{Lift}_{T_3}^{1,2}(\mathcal F)|
 =
 \heit(T_3)\,
 \bigg|
 \bigcup_{(I,J)\in\mathcal F}I\times J
 \bigg|_{1,2}.
\]
Since
$
        \operatorname{Sh}_{1,2}^{T_3}(I,J)=I\times J,
$
this is the third identity.

Finally, write a countable admissible family as an increasing union of
finite subfamilies.  The unions on both sides of each identity increase
with these subfamilies, so the countable case follows from monotone
convergence.
\end{proof}

\begin{lemma}
\label{lem:shadow-boolean-forms}
Fix a base cube \(I\).  Let
\(\mathscr F_1,\ldots,\mathscr F_N\) be indexed families of admissible
pairs \((J,T_3)\), each finite or countable.  In the countable case, assume
that the union of the corresponding geometric fibre sets has finite
measure.  For every common admissible point
\(\alpha\in I\setminus\mathcal B_1\), the measure of every set obtained from
these geometric fibre unions by finitely many unions, intersections, and
relative differences is independent of \(\alpha\).  The same statement
holds for a fixed base cube \(J\) and a common point
\(\beta\in J\setminus\mathcal B_2\).

The following intersection and difference identities will be used below.
Fix \(I\), an admissible point
\(\alpha\in I\setminus\mathcal B_1\), and a countable indexed family
\(\mathscr F\) of admissible pairs \((J,T_3)\).  Set
\[
 \mathcal A_{\mathscr F}^{\alpha}
 =
 \bigcup_{(J,T_3)\in\mathscr F}
 \operatorname{Sh}_{2,3}^{I;\alpha}(J,T_3).
\]
If \((J_0,T^\circ)\) is another admissible pair and
$
        S^\alpha
        =
        \operatorname{Sh}_{2,3}^{I;\alpha}(J_0,T^\circ),
$
then
\[
\begin{aligned}
 &\left|
  R(I,J_0,T^\circ)\cap
 \operatorname{Lift}_{I}^{2,3}(\mathscr F)
 \right|
 =
 |I|\,|S^\alpha\cap\mathcal A_{\mathscr F}^{\alpha}|_{2,3},\quad
 \left|
  R(I,J_0,T^\circ)\setminus
 \operatorname{Lift}_{I}^{2,3}(\mathscr F)
 \right|
 =
 |I|\,|S^\alpha\setminus\mathcal A_{\mathscr F}^{\alpha}|_{2,3}.
\end{aligned}
\]

Similarly, fix \(J\), an admissible point
\(\beta\in J\setminus\mathcal B_2\), and a countable indexed family
\(\mathscr G\) of admissible pairs \((I,T_3)\).  Set
\[
 \mathcal A_{\mathscr G}^{\beta}
 =
 \bigcup_{(I,T_3)\in\mathscr G}
 \operatorname{Sh}_{1,3}^{J;\beta}(I,T_3).
\]
If \((I_0,T^\circ)\) is another admissible pair and
$
        S^\beta
        =
        \operatorname{Sh}_{1,3}^{J;\beta}(I_0,T^\circ),
$
then
\[
\begin{aligned}
 &\left|
  R(I_0,J,T^\circ)\cap
 \operatorname{Lift}_{J}^{1,3}(\mathscr G)
 \right|
 =
 |J|\,|S^\beta\cap\mathcal A_{\mathscr G}^{\beta}|_{1,3},\quad
 \left|
  R(I_0,J,T^\circ)\setminus
 \operatorname{Lift}_{J}^{1,3}(\mathscr G)
 \right|
 =
 |J|\,|S^\beta\setminus\mathcal A_{\mathscr G}^{\beta}|_{1,3}.
\end{aligned}
\]

Finally, fix \(T_3\), let \(\mathscr H\) be a countable indexed family of
admissible horizontal pairs, and set
\[
 \mathcal A_{\mathscr H}^{1,2}
 =
 \bigcup_{(I,J)\in\mathscr H}I\times J.
\]
For another admissible pair \((I_0,J_0)\), put
\(S^{1,2}=I_0\times J_0\).  Then
\[
\begin{aligned}
 &\left|
  R(I_0,J_0,T_3)\cap
 \operatorname{Lift}_{T_3}^{1,2}(\mathscr H)
 \right|
 =
 \heit(T_3)\,
 |S^{1,2}\cap\mathcal A_{\mathscr H}^{1,2}|_{1,2},\\
 &\left|
  R(I_0,J_0,T_3)\setminus
 \operatorname{Lift}_{T_3}^{1,2}(\mathscr H)
 \right|
 =
 \heit(T_3)\,
 |S^{1,2}\setminus\mathcal A_{\mathscr H}^{1,2}|_{1,2}.
\end{aligned}
\]
\end{lemma}

\begin{proof}
We first consider finite families.  The finite-intersection calculation in
the proof of Lemma~\ref{lem:shadow-disintegration} shows that the measure
of every finite intersection of individual fibre shards is independent of
the admissible fibre point.  Finite inclusion--exclusion then shows that
the same is true for every set obtained from the corresponding geometric
fibre unions by finitely many unions, intersections, and relative
differences.  The two fibre systems are treated by interchanging the
coordinates.

We next prove the displayed identities for finite families.  At an
admissible point \(\alpha\in I\setminus\mathcal B_1\), the coordinate
fibres of
$
 R(I,J_0,T^\circ)\cap
 \operatorname{Lift}_{I}^{2,3}(\mathscr F)
$
and
$
 R(I,J_0,T^\circ)\setminus
 \operatorname{Lift}_{I}^{2,3}(\mathscr F)
$
are, respectively,
$
 S^\alpha\cap\mathcal A_{\mathscr F}^{\alpha}
 \ \text{and}\ 
 S^\alpha\setminus\mathcal A_{\mathscr F}^{\alpha}.
$

Their measures are independent of \(\alpha\) by the preceding paragraph.
Fubini's theorem therefore gives the two \((2,3)\) identities.  The two
\((1,3)\) identities follow by interchanging the coordinate groups.  For
the horizontal identities, every vertical section of \(T_3\) has length
\(\heit(T_3)\), so another application of Fubini's theorem gives the
factor \(\heit(T_3)\).

Now let the indexed family be countable, and choose an increasing sequence
of finite subfamilies.  The corresponding geometric fibre unions increase
to the full fibre union.  Hence their intersections with the fixed shard
increase to the required intersection, while their relative complements
inside that shard decrease to the required difference.  Since the fixed
shard has finite measure, continuity from below and continuity from above
give the displayed identities for countable families.

More generally, suppose that
\(\mathscr F_1,\ldots,\mathscr F_N\) are countable families satisfying the
finite-measure assumption in the statement.  Approximate each family by
increasing finite subfamilies.  For every fixed set obtained by finitely
many unions, intersections, and relative differences, the characteristic
functions of the finite approximations converge pointwise to the
characteristic function of the full set.  They are bounded by the
characteristic function of the common finite-measure union.  The dominated
convergence theorem therefore shows that the measure of the full set is
independent of the admissible fibre point.

Finally, when a base cube is compared with its ancestors, all fibres are
taken at the point chosen in the smallest cube.  This point belongs to
every ancestor cube, so all sets in the comparison lie in one fixed fibre
system.  To use the smallest cube as the common base, we
restrict each shard to that cube.  If the base is $J\subseteq V_2$
and $\ell(I)>\ell(J)$, we first partition $I$ into all its $m$-adic
subcubes of side length $\ell(J)$.  This leaves the union in the
fixed fibre unchanged and makes each pair admissible over $J$.
The preceding conclusions therefore apply to the intersections
and differences of the ancestor fibre unions used below.
\end{proof}

\begin{corollary}[Lifting slice enlargements]
\label{cor:lifting-slice-enlargements}
Let $R(I,J,T_3)\in\mathfrak R_{\mathrm{flag}}$, let
$\alpha\in I\setminus\mathcal B_1$, and let
$\beta\in J\setminus\mathcal B_2$.
Every admissible enlargement in a coordinate fibre lifts to a
flag-adapted shard in $\mathbb H^n$.  More precisely, the following
sets are flag-adapted whenever the displayed inclusion and length
conditions hold:
\begin{enumerate}
\item $R(I,\overline J,\overline T_3)$, where
      $\Theta_2^\alpha(\overline T_3)$ is an ancestor of
      $\Theta_2^\alpha(T_3)$,
      $\overline J\subseteq P_2(\overline T_3)$, and
      $\ell(I)\leq\ell(\overline J)\leq\wid(\overline T_3)$;
\item $R(\overline I,J,\overline T_3)$, where
      $\Theta_1^\beta(\overline T_3)$ is an ancestor of
      $\Theta_1^\beta(T_3)$,
      $\overline I\subseteq P_1(\overline T_3)$, and
      $\ell(\overline I)\leq\ell(J)\leq\wid(\overline T_3)$;
\item $R(\overline I,\overline J,T_3)$, where
      $\overline I\times\overline J\subseteq P(T_3)$ and
      $\ell(\overline I)\leq\ell(\overline J)\leq\wid(T_3)$.
\end{enumerate}
\end{corollary}

\begin{proof}
By part \textup{(5)} of
Lemma~\ref{lem:coordinate-slice-tile-systems}, a fibre ancestor comes
from the corresponding unique tile ancestor in \(\mathscr T\).  In part
\textup{(1)}, this gives $I\subseteq P_1(\overline T_3)$, while the
second-coordinate inclusion is part of the fibre-shard enlargement.  In
part \textup{(2)}, it gives $J\subseteq P_2(\overline T_3)$, while the
first-coordinate inclusion is part of the fibre-shard enlargement.  The
required product containment is assumed in part \textup{(3)}.  Each
conclusion now follows from
Lemma~\ref{lem:flag-shard-realization-criterion}.
\end{proof}

\subsection{Flag shard maximal functions}

For a locally integrable function $f$ on $\mathbb H^n$, define the
three-parameter flag shard maximal operator by
$$
\mathcal M_{\mathrm{flag},3}f(g)
:=
\sup_{\substack{g\in R\\
 R\in\mathfrak R_{\mathrm{flag}}}}
\frac{1}{| R|}
\int_{ R}|f(g')|\,dg'.
$$

We prove the following $L^p$ estimate by flattening the
shards in each fixed tile as in the proof of
Lemma~\ref{lem:compatible-ambient-tile}.
It is the $m$-adic analogue of the usual strong maximal estimate on the
product space
$
V_1\times V_2\times \RR.
$

\begin{lemma}
\label{lem:flag-shard-maximal-Lp}
For every $1<p\leq\infty$,
$
\|\mathcal M_{\mathrm{flag},3}f\|_{L^p(\mathbb H^n)}
\lesssim_p
\|f\|_{L^p(\mathbb H^n)}.
$
Consequently, if $\Omega\subset\mathbb H^n$ is measurable with finite measure and
$
\widetilde \Omega_\alpha
:=
\{g\in\mathbb H^n:\mathcal M_{\mathrm{flag},3}\chi_\Omega(g)>\alpha\},
\ 0<\alpha<1,
$
then for $1<p<\infty$
$
|\widetilde \Omega_\alpha|
\lesssim_p
\alpha^{-p}|\Omega|.
$
\end{lemma}

\begin{proof}
For $N\in\mathbb Z$, let $\mathcal M_N$ be the maximal
operator over the flag shards $R(I,J,T_3)$ with $\wid(T_3)\leq m^N$.
Each such shard lies in the unique tile $T\in\mathscr T_N$ containing
$T_3$.  Normalize $T$ and apply the triangular map in the proof of
Lemma~\ref{lem:compatible-ambient-tile}.  It sends $T_3$ to the product
of two $m$-adic cubes and an $m^2$-adic interval.  Restricting the
horizontal projection to $I\times J$ gives a product of the same form.
By Fubini's theorem, the map multiplies measure by a fixed factor
on $T$, so it preserves averages.

In these coordinates $\mathcal M_N$ on $T$ is bounded by the
composition of the three one-variable maximal operators.  Hence
$$
 \int_T |\mathcal M_N f|^p\leq C_p^p\int_T |f|^p,
 \qquad 1<p<\infty,
$$
where $C_p$ is independent of $T$ and $N$.  Summing over $T\in\mathscr T_N$
and letting $N\to\infty$, we obtain by monotone convergence
$
\|\mathcal M_{\mathrm{flag},3}f\|_{L^p(\mathbb H^n)}
\lesssim_p
\|f\|_{L^p(\mathbb H^n)}.
$

The $L^\infty$ estimate follows directly from the definition.
For $1<p<\infty$, Chebyshev's inequality gives
$
|\widetilde \Omega_\alpha|
\leq
\alpha^{-p}
\|\mathcal M_{\mathrm{flag},3}\chi_\Omega\|_{L^p(\mathbb H^n)}^p
\lesssim_p
\alpha^{-p}|\Omega|.
$
The proof is complete.
\end{proof}

\subsection{The horizontal flag lemma with an outer-tile ceiling}

We shall use the two-parameter horizontal flag lemma with a fixed upper
scale.

\begin{proposition}[Horizontal flag covering with a ceiling]
\label{prop:horizontal-flag-ceiling}
Fix an $m$-adic length $L$, and let
$A\subseteq V_1\times V_2$ be a measurable union of $m$-adic
rectangles with finite measure.  Let $\mathscr F$ be a family of pairs
$(I,J)$ such that
$
        I\times J\subseteq A,
        \ 
        \ell(I)\leq\ell(J)\leq L,
$
and  that either $\ell(J)=L$ or
$
        I\times J^{(1)}\not\subseteq A.
$

Then for each $(I,J)\in\mathscr F$ there exist $I^\circ$ and $J^\circ$ such that
$
        I\subseteq I^\circ,
        \ 
        J\subseteq J^\circ,
        \ 
        \ell(I^\circ)\leq\ell(J^\circ)\leq L,
$
and that 
\[
 \left|(I^\circ\times J^\circ)\cap A\right|
 >\frac12|I^\circ\times J^\circ|.
\]
Moreover,
\[
 \left|
 \bigcup_{(I,J)\in\mathscr F}I^\circ\times J^\circ
 \right|
 \leq C|A|,
{\rm\ \  and\ \  }
 \sum_{(I,J)\in\mathscr F}
 |I|\,|J|\,
 \omega\!\left(\frac{\ell(I)}{\ell(I^\circ)}\right)
 \leq C_\delta|A|
\]
for $\omega(t)=t^\delta$ with $\delta>0$.
The constants are independent of $L$.
\end{proposition}

\begin{proof}
For
$(I,J)\in\mathscr F$, write
$
        \ell(J)=m^h\ell(I),
        \ 
        L=m^b\ell(J),
        \ h,b\geq0.
$
First consider
$
        I^{(r)}\times J,
        \ 0\leq r\leq h.
$

If $k$ is the first integer, $1\leq k\leq h$, for which
\[
 \left|(I^{(k)}\times J)\cap A\right|
 \leq\frac12|I^{(k)}\times J|,
\]
set
$
        I^\circ:=I^{(k-1)},
        \
        J^\circ:=J.
$
Denote such $\{I\times J\}$ in this case as $\mathscr F^{(1)}$.  

If no such $k$ exists, consider the balanced chain
$
        I^{(h+s)}\times J^{(s)},
        \ 0\leq s\leq b.
$
If $s$ is the first integer, $1\leq s\leq b$, for which
\[
 \left|(I^{(h+s)}\times J^{(s)})\cap A\right|
 \leq
 \frac12|I^{(h+s)}\times J^{(s)}|,
\]
set
$
        I^\circ:=I^{(h+s-1)},
        \ 
        J^\circ:=J^{(s-1)}.
$
Denote such $\{I\times J\}$ in this case as $\mathscr F^{(2)}$.  

If the density remains larger than $1/2$ up to the ceiling, set
$
        I^\circ:=I^{(h+b)},
        \ 
        J^\circ:=J^{(b)}.
$
Denote such $\{I\times J\}$ in this case as $\mathscr F^{(3)}$.  

Every rectangle selected by the construction has density larger than
$1/2$ in $A$.  Let $\mathcal M_{12}^{m,\rm flag}$ be the $m$-adic
flag maximal function on $V_1\times V_2$.  Hence
\[
 \bigcup_{(I,J)\in\mathscr F}I^\circ\times J^\circ
 \subseteq
 \left\{
 \mathcal M_{12}^{m,\rm flag}\chi_A>\frac12
 \right\}.
\]
This maximal function is bounded on $L^2$, since it is bounded by the
composition of the two one-variable $m$-adic maximal functions.
Therefore
\[
 \left|
 \bigcup_{(I,J)\in\mathscr F}I^\circ\times J^\circ
 \right|
 \leq C|A|.
\]

It remains to prove the estimate with Journ\'e decay.  

We first sum the pairs in $\mathscr F^{(1)}$.  For an $m$-adic cube
$I\subseteq V_1$, define
\[
 E_I^L(A)
 :=
 \bigcup\left\{
 J'\subseteq V_2:
 \begin{array}{l}
 J'\text{ is $m$-adic},\
 I\times J'\subseteq A,\quad
 \ell(I)\leq\ell(J')\leq L
 \end{array}
 \right\}.
\]
Then
$
        E_{I^{(1)}}^L(A)\subseteq E_I^L(A).
$
The sets
$
 I\times
 \bigl(E_I^L(A)\setminus E_{I^{(1)}}^L(A)\bigr)
$
are pairwise disjoint subsets of $A$.  Indeed, if
$I'\subsetneqq I$, then
$
        E_I^L(A)\subseteq E_{I'^{(1)}}^L(A).
$

Therefore
\begin{equation}
\label{eq:horizontal-ceiling-one-step}
 \sum_I |I|\,
 \left|E_I^L(A)\setminus E_{I^{(1)}}^L(A)\right|
 \leq |A|.
\end{equation}
By telescoping and the complete descendant partition, for every
$k\geq1$,
\begin{align}
 \sum_I |I|\,
 \left|E_I^L(A)\setminus E_{I^{(k)}}^L(A)\right|
 &\leq
 \sum_{r=0}^{k-1}
 \sum_I |I|\,
 \left|
 E_{I^{(r)}}^L(A)\setminus E_{I^{(r+1)}}^L(A)
 \right|
 =
 \sum_{r=0}^{k-1}
 \sum_P
 \left|E_P^L(A)\setminus E_{P^{(1)}}^L(A)\right|
 \sum_{I:\,I^{(r)}=P}|I|
 \notag\\
 &=
 \sum_{r=0}^{k-1}
 \sum_P |P|\,
 \left|E_P^L(A)\setminus E_{P^{(1)}}^L(A)\right|
 \leq k|A|.
\label{eq:horizontal-ceiling-k-step}
\end{align}

Let $\mathscr F_k^{(1)}$ be the pairs for
which $I^{(k)}\times J$ is the first failed rectangle.  
Fix \(I\) and \(k\geq1\).  The cubes \(J\) arising from
\(\mathscr F_k^{(1)}\) are pairwise disjoint.  Indeed, two cubes in the
same \(m\)-adic grid are either disjoint or nested.  Suppose that
\(J\subsetneqq J'\).  Since \(\ell(J')\leq L\), we have
\(\ell(J)<L\), and the maximality assumption on \((I,J)\) gives
\[
        I\times J^{(1)}\not\subseteq A.
\]
On the other hand, the nested grid gives \(J^{(1)}\subseteq J'\), while
\((I,J')\in\mathscr F\) gives \(I\times J'\subseteq A\).  Hence
\[
        I\times J^{(1)}
        \subseteq I\times J'
        \subseteq A,
\]
a contradiction.  Thus nesting is impossible, and the cubes \(J\) are
pairwise disjoint.

For each such $J$, the density failure gives
\[
 \left|(I^{(k)}\times J)\cap A\right|
 \leq\frac12|I^{(k)}|\,|J|.
\]
Since
$
        I^{(k)}\times E_{I^{(k)}}^L(A)\subseteq A,
$
we have
\[
 \left|J\cap E_{I^{(k)}}^L(A)\right|
 \leq\frac12|J|.
\]
Also $J\subseteq E_I^L(A)$.  It follows that
\[
 \left|J\cap
 \bigl(E_I^L(A)\setminus E_{I^{(k)}}^L(A)\bigr)
 \right|
 \geq\frac12|J|.
\]
The disjointness of these cubes and
\eqref{eq:horizontal-ceiling-k-step} now give
\begin{align*}
&\sum_{(I,J)\in\mathscr F_k^{(1)}}
|I|\,|J|
\leq
2\sum_I |I|\,
\left|E_I^L(A)\setminus E_{I^{(k)}}^L(A)\right|
\leq 2k|A|.
\end{align*}

Therefore, 
\begin{align*}
\sum_{(I,J)\in\mathscr F^{(1)}}
 |I|\,|J|\,
 \omega\!\left(\frac{\ell(I)}{\ell(I^\circ)}\right)
 \mathrel{=}
 \sum_{k\geq1}\omega(m^{-(k-1)})
 \sum_{(I,J)\in\mathscr F_k^{(1)}}
|I|\,|J|
\le 
 2|A|\sum_{k\geq1}k\,\omega(m^{-(k-1)})
 \mathrel{\leq} C_\delta|A|.
\end{align*}

Then sum the pairs in $\mathscr F^{(2)}$
and $\mathscr F^{(3)}$ together.  Fix $h\geq0$.  The
original rectangles $I\times J$ with $\ell(J)=m^h\ell(I)$ are
pairwise disjoint.  Indeed, if two distinct rectangles meet,
the nesting of the grids and the common value of $h$ give, after
interchanging them if necessary, $I\subsetneqq I'$ and
$J\subsetneqq J'$.  Thus $\ell(J)<L$ and
$$
 I\times J^{(1)}\subseteq I'\times J'\subseteq A,
$$
contrary to the assumption on $(I,J)$.  In both cases
$\ell(I^\circ)\geq m^h\ell(I)$.
Therefore,
\begin{align*}
\sum_{(I,J)\in\mathscr F^{(2)}{\cup\mathscr F^{(3)}}}
 |I|\,|J|\,
 \omega\!\left(\frac{\ell(I)}{\ell(I^\circ)}\right)
 &\le |A|\sum_{h\geq0}\omega(m^{-h})
 \mathrel{=} |A|\sum_{h\geq0}m^{-\delta h}
 \leq C_\delta|A|.
\end{align*}
The proof is complete.
\end{proof}

\subsection{Coordinate slice notation for flag shards}

We use the coordinate fibres and lift maps defined in
Subsection~\ref{subsec:coordinate-shadows-genuine-shards}.  Their arguments
are indexed families of admissible pairs, not geometric fibre sets.  For
the three lower-dimensional measures, write
$
 |(J,T_3)|_{2,3}:=|J|\,\heit(T_3),\
 |(I,T_3)|_{1,3}:=|I|\,\heit(T_3),\
 |(I,J)|_{1,2}:=|I|\,|J|.
$
Consequently,
$
 |R(I,J,T_3)|
 =|I|\,|(J,T_3)|_{2,3}
 =|J|\,|(I,T_3)|_{1,3}
 =\heit(T_3)\,|(I,J)|_{1,2}.
$

For an admissible fibre point $\alpha$, let $\mathcal M_{23}^{\alpha}$ be
the ordinary shard maximal operator in $\mathscr T_{2,\alpha}$.  Define
$\mathcal M_{13}^{\beta}$ in the same way in $\mathscr T_{1,\beta}$, and
let $\mathcal M_{12}$ be the $m$-adic two-parameter maximal operator on
$V_1\times V_2$.

\subsection{The three slice estimates}

We record three stopping estimates for the proof of
Theorem~\ref{thm:heis_tube_shard_covering}.  Part~\textup{(1)} is used
in Case~\textup{(1.1)}, part~\textup{(2)} in Case~\textup{(2.1)}, and
part~\textup{(3)} in Part~\textup{(3)}.  In each application, the
maximal-function inclusion bounds the measure of $\mathcal A$ by that
of the corresponding difference set $D$, and the packing estimate sums
these difference sets.  The final flag shards are chosen in the proof
of the theorem.

\begin{lemma}
\label{lem:three-param-slices}
Let $\Omega\subseteq\mathbb H^n$ be open with finite measure, and let
$\omega(t)=t^\delta$, where $\delta>0$.

(1) Fix $I\in\mathcal D_m(V_1)$, and define 
$
 \mathscr E_I^{2,3}(\Omega)
 :=
 \{(J,T_3):R(I,J,T_3)\in\mathfrak R_{\rm flag},\ 
                R(I,J,T_3)\subseteq \Omega\}.
$
For every admissible $\alpha\in I\setminus\mathcal B_1$, set
\[
 \mathcal E_I^{2,3;\alpha}(\Omega)
 :=
 \bigcup_{(J,T_3)\in\mathscr E_I^{2,3}(\Omega)}
 \operatorname{Sh}_{2,3}^{I;\alpha}(J,T_3).
\]
For $k\geq1$, put
$
 D_{I,k}^{2,3}(\Omega)
 :=
 \mathcal E_I^{2,3;\alpha_I}(\Omega)
 \setminus
 \mathcal E_{I^{(k)}}^{2,3;\alpha_I}(\Omega).
$
Here and below, the same fibre point is used throughout an ancestor
comparison.

Let $\mathscr A_{I,k}^{2,3}\subseteq\mathscr E_I^{2,3}(\Omega)$ be an indexed
family such that the enlarged shards below are admissible and every
$(J,T_3)\in\mathscr A_{I,k}^{2,3}$ satisfies
$$
 |R(I^{(k-1)},J,T_3)\cap \Omega|
 >\frac12|R(I^{(k-1)},J,T_3)|
\quad {\rm
and}
\quad
 |R(I^{(k)},J,T_3)\cap \Omega|
 \leq\frac12|R(I^{(k)},J,T_3)|.
$$
Then
\[
\mathcal A_{I,k}^{2,3}
 :=
 \bigcup_{(J,T_3)\in\mathscr A_{I,k}^{2,3}}
 \operatorname{Sh}_{2,3}^{I;\alpha_I}(J,T_3)
 \subseteq
 \left\{\mathcal M_{23}^{\alpha_I}
 \chi_{D_{I,k}^{2,3}(\Omega)}>\frac14\right\},
\]
and
\begin{equation}
\label{eq:3p-slice-I}
 \sum_{I\in\mathcal D_m(V_1)}|I|
 \sum_{k\geq1}\omega(m^{-k})
 |D_{I,k}^{2,3}(\Omega)|_{2,3}
 \leq C_\delta|\Omega|.
\end{equation}

(2) Fix $J\in\mathcal D_m(V_2)$, and define
$
 \mathscr E_J^{1,3}(\Omega)
 :=
 \{(I,T_3):R(I,J,T_3)\in\mathfrak R_{\rm flag},\ 
                R(I,J,T_3)\subseteq \Omega\}.
$
For every admissible $\beta\in J\setminus\mathcal B_2$, set
\[
 \mathcal E_J^{1,3;\beta}(\Omega)
 :=
 \bigcup_{(I,T_3)\in\mathscr E_J^{1,3}(\Omega)}
 \operatorname{Sh}_{1,3}^{J;\beta}(I,T_3),
\]
and, for $k\geq1$, put
$
 D_{J,k}^{1,3}(\Omega)
 :=
 \mathcal E_J^{1,3;\beta_J}(\Omega)
 \setminus
 \mathcal E_{J^{(k)}}^{1,3;\beta_J}(\Omega).
$
Let $\mathscr A_{J,k}^{1,3}\subseteq\mathscr E_J^{1,3}(\Omega)$ be an indexed
family such that the enlarged shards below are admissible and every
$(I,T_3)\in\mathscr A_{J,k}^{1,3}$ satisfies
$$
 |R(I,J^{(k-1)},T_3)\cap \Omega|
 >\frac12|R(I,J^{(k-1)},T_3)|
\quad {\rm
and}
\quad
 |R(I,J^{(k)},T_3)\cap \Omega|
 \leq\frac12|R(I,J^{(k)},T_3)|.
$$
Then
\[
\mathcal A_{J,k}^{1,3}
 :=
 \bigcup_{(I,T_3)\in\mathscr A_{J,k}^{1,3}}
 \operatorname{Sh}_{1,3}^{J;\beta_J}(I,T_3) \subseteq
 \left\{\mathcal M_{13}^{\beta_J}
 \chi_{D_{J,k}^{1,3}(\Omega)}>\frac14\right\},
\]
and
\begin{equation}
\label{eq:3p-slice-J}
 \sum_{J\in\mathcal D_m(V_2)}|J|
 \sum_{k\geq1}\omega(m^{-k})
 |D_{J,k}^{1,3}(\Omega)|_{1,3}
 \leq C_\delta|\Omega|.
\end{equation}

(3) Fix $T_3\in\mathscr T$, and define the indexed family
$
 \mathscr E_{T_3}^{1,2}(\Omega)
 :=
 \{(I,J):R(I,J,T_3)\in\mathfrak R_{\rm flag},\ 
              R(I,J,T_3)\subseteq \Omega\}.
$
Its geometric horizontal union is
\[
 \mathcal E_{T_3}^{1,2}(\Omega)
 :=
 \bigcup_{(I,J)\in\mathscr E_{T_3}^{1,2}(\Omega)}I\times J.
\]
For $l\geq1$, put
$
 D_{T_3,l}^{1,2}(\Omega)
 :=
 \mathcal E_{T_3}^{1,2}(\Omega)
 \setminus
 \mathcal E_{T_3^{(l)}}^{1,2}(\Omega).
$
Let $\mathscr A_{T_3,l}^{1,2}\subseteq\mathscr E_{T_3}^{1,2}(\Omega)$ be an
indexed family such that the enlarged shards below are admissible and every
$(I,J)\in\mathscr A_{T_3,l}^{1,2}$ satisfies
$$
 |R(I,J,T_3^{(l-1)})\cap \Omega|
 >\frac12|R(I,J,T_3^{(l-1)})|
\quad {\rm
and}
\quad
 |R(I,J,T_3^{(l)})\cap \Omega|
 \leq\frac12|R(I,J,T_3^{(l)})|.
$$
Then
\[
 \mathcal A_{T_3,l}^{1,2}
 :=\bigcup_{(I,J)\in\mathscr A_{T_3,l}^{1,2}}I\times J \subseteq
 \left\{\mathcal M_{12}
 \chi_{D_{T_3,l}^{1,2}(\Omega)}>\frac14\right\},
\]
and
\begin{equation}
\label{eq:3p-slice-Theta}
 \sum_{T_3\in\mathscr T}\heit(T_3)
 \sum_{l\geq1}\omega(m^{-2l})
 |D_{T_3,l}^{1,2}(\Omega)|_{1,2}
 \leq C_\delta|\Omega|.
\end{equation}
\end{lemma}

\begin{proof}
We first prove the three maximal-function inclusions.  Fix $I$, $k$, and
$(J,T_3)\in\mathscr A_{I,k}^{2,3}$, and set
\[
 S:=\operatorname{Sh}_{2,3}^{I;\alpha_I}(J,T_3).
\]
Taking the fibre at the same point gives
$
 S=\operatorname{Sh}_{2,3}^{I^{(k)};\alpha_I}(J,T_3).
$

Let
$
 B:=S\cap\mathcal E_{I^{(k)}}^{2,3;\alpha_I}(\Omega).
$
 The argument of the lift below is the indexed family
$\mathscr E_{I^{(k)}}^{2,3}(\Omega)$.  The intersection form of
Lemma~\ref{lem:shadow-boolean-forms}, taken at $\alpha_I$, gives
\[
\begin{aligned}
 |I^{(k)}|\,|B|_{2,3}
 &=\left|R(I^{(k)},J,T_3)\cap
 \operatorname{Lift}_{I^{(k)}}^{2,3}
 \bigl(\mathscr E_{I^{(k)}}^{2,3}(\Omega)\bigr)\right| \leq |R(I^{(k)},J,T_3)\cap \Omega|
 \leq\frac12|R(I^{(k)},J,T_3)|.
\end{aligned}
\]
Since $|R(I^{(k)},J,T_3)|=|I^{(k)}|\,|S|_{2,3}$, we have
$|B|_{2,3}\leq|S|_{2,3}/2$.  Also
$S\subseteq\mathcal E_I^{2,3;\alpha_I}(\Omega)$.  Hence
\[
 |S\cap D_{I,k}^{2,3}(\Omega)|_{2,3}\geq\frac12|S|_{2,3}.
\]
The average is therefore at least $1/2$, and so every point of $S$ lies in
the displayed maximal level set with threshold $1/4$.  This proves the
first inclusion.

For the second inclusion, fix $J$, $k$, and
$(I,T_3)\in\mathscr A_{J,k}^{1,3}$, and set
$
 S:=\operatorname{Sh}_{1,3}^{J;\beta_J}(I,T_3)
   =\operatorname{Sh}_{1,3}^{J^{(k)};\beta_J}(I,T_3)
$
and
$
 B:=S\cap\mathcal E_{J^{(k)}}^{1,3;\beta_J}(\Omega).
$

Using the indexed family $\mathscr E_{J^{(k)}}^{1,3}(\Omega)$, the same
intersection identity from Lemma~\ref{lem:shadow-boolean-forms} gives
\[
\begin{aligned}
 |J^{(k)}|\,|B|_{1,3}
 &=\left|R(I,J^{(k)},T_3)\cap
 \operatorname{Lift}_{J^{(k)}}^{1,3}
 \bigl(\mathscr E_{J^{(k)}}^{1,3}(\Omega)\bigr)\right| \leq |R(I,J^{(k)},T_3)\cap \Omega|
 \leq\frac12|R(I,J^{(k)},T_3)|.
\end{aligned}
\]
The factorization
$|R(I,J^{(k)},T_3)|=|J^{(k)}|\,|S|_{1,3}$ proves the second inclusion.

For the third inclusion, fix $T_3$, $l$, and
$(I,J)\in\mathscr A_{T_3,l}^{1,2}$, and put $S:=I\times J$ and
$
 B:=S\cap\mathcal E_{T_3^{(l)}}^{1,2}(\Omega).
$

Using $\mathscr E_{T_3^{(l)}}^{1,2}(\Omega)$ in the horizontal intersection
identity from Lemma~\ref{lem:shadow-boolean-forms} gives
\[
\begin{aligned}
 \heit(T_3^{(l)})\,|B|_{1,2}
 &=\left|R(I,J,T_3^{(l)})\cap
 \operatorname{Lift}_{T_3^{(l)}}^{1,2}
 \bigl(\mathscr E_{T_3^{(l)}}^{1,2}(\Omega)\bigr)\right| \leq |R(I,J,T_3^{(l)})\cap \Omega|
 \leq\frac12|R(I,J,T_3^{(l)})|.
\end{aligned}
\]
Since $|R(I,J,T_3^{(l)})|=\heit(T_3^{(l)})|S|_{1,2}$, the third
inclusion follows.

We next prove the packing estimates.  For an $m$-adic cube $L\subset V_1$
and an admissible point $\alpha\in L\setminus\mathcal B_1$, define the
one-generation difference
\[
 \Delta_L^{2,3;\alpha}(\Omega)
 :=\mathcal E_L^{2,3;\alpha}(\Omega)
   \setminus\mathcal E_{L^{(1)}}^{2,3;\alpha}(\Omega).
\]
The measure of this difference is independent of the admissible point
$\alpha$.  The lift of the larger fibre union is contained in $\Omega$, so that
union has finite measure by Lemma~\ref{lem:shadow-disintegration}.  The
claim now follows from Lemma~\ref{lem:shadow-boolean-forms}, applied to the
two indexed families.
Consider the ambient stopping layer
$
 G_L^{2,3}
 :=\{(\alpha+v,t):\alpha\in L\setminus\mathcal B_1,\ 
                    (v,t)\in\Delta_L^{2,3;\alpha}(\Omega)\}.
$
Fubini's theorem gives
$
 |G_L^{2,3}|=|L|\, |\Delta_L^{2,3;\alpha_L}(\Omega)|_{2,3}.
$

Each $G_L^{2,3}$ is contained in $\Omega$.  These sets are pairwise disjoint.
Indeed, disjoint cubes give disjoint first coordinates.  If
$L'\subsetneqq L$ and a point of $G_L^{2,3}$ has first coordinate in
$L'$, then the shard witnessing its membership over $L$ restricts to an
admissible shard over $L'^{(1)}$.  The point therefore belongs to the set
removed in the definition of $G_{L'}^{2,3}$.  Thus
\begin{equation}
\label{eq:one-generation-I-packing}
 \sum_L |L|\, |\Delta_L^{2,3;\alpha_L}(\Omega)|_{2,3}
 \leq|\Omega|.
\end{equation}

At the common point $\alpha_I$, the fibre unions decrease along the
ancestor chain.  Hence
\[
 D_{I,k}^{2,3}(\Omega)
 =\bigsqcup_{j=0}^{k-1}
 \Delta_{I^{(j)}}^{2,3;\alpha_I}(\Omega),
\]
and fibre-point independence gives
\[
 |D_{I,k}^{2,3}(\Omega)|_{2,3}
 =\sum_{j=0}^{k-1} |\Delta_{I^{(j)}}^{2,3;\alpha_I}(\Omega)|_{2,3}.
\]
Since
\[
 \sum_{I:I^{(j)}=L}|I|=|L|,
\]
Tonelli's theorem gives
\[
\begin{aligned}
 &\sum_I|I|\sum_{k\geq1}\omega(m^{-k})
 |D_{I,k}^{2,3}(\Omega)|_{2,3}
 =\left(\sum_{k\geq1}k\,\omega(m^{-k})\right)
   \sum_L|L|\, |\Delta_L^{2,3;\alpha_L}(\Omega)|_{2,3}
 \leq C_\delta|\Omega|.
\end{aligned}
\]
Here $\sum_{k\geq1}k\,\omega(m^{-k})
=\sum_{k\geq1}k m^{-\delta k}<\infty$.  This proves
\eqref{eq:3p-slice-I}.

We now treat the second horizontal direction.  For an $m$-adic cube
$L\subset V_2$ and $\beta\in L\setminus\mathcal B_2$, define
\[
 \Delta_L^{1,3;\beta}(\Omega)
 :=\mathcal E_L^{1,3;\beta}(\Omega)
   \setminus\mathcal E_{L^{(1)}}^{1,3;\beta}(\Omega).
\]
We first show that
$\mathcal E_{L^{(1)}}^{1,3;\beta}(\Omega)\subseteq
\mathcal E_L^{1,3;\beta}(\Omega)$.
To see this, suppose that $(u,t)$ belongs to a fibre shard indexed by
$(I,T_3)\in\mathscr E_{L^{(1)}}^{1,3}(\Omega)$.  If
$\ell(I)\leq\ell(L)$, put $I_0=I$.  Otherwise, partition
$I$ into all its $m$-adic subcubes of side length $\ell(L)$ and let
$I_0$ be the one containing $u$.  Then
\[
 R(I_0,L,T_3)\subseteq R(I,L^{(1)},T_3)\subseteq \Omega,
\]
and the same point belongs to the fibre over $L$.  This proves the
required nesting.  It follows that
$$
 |\Delta_L^{1,3;\beta}(\Omega)|_{1,3}
 =|\mathcal E_L^{1,3;\beta}(\Omega)|_{1,3}
  -|\mathcal E_{L^{(1)}}^{1,3;\beta}(\Omega)|_{1,3}.
$$
The two lifts are contained in $\Omega$.  Applying
Lemma~\ref{lem:shadow-disintegration} separately over $L$ and $L^{(1)}$,
we see that both terms on the right are finite and independent of $\beta$.

Define
$
 G_L^{1,3}
 :=\{(u+\beta,t):\beta\in L\setminus\mathcal B_2,\ 
                    (u,t)\in\Delta_L^{1,3;\beta}(\Omega)\}.
$
As before,
\[
 |G_L^{1,3}|=|L|\, |\Delta_L^{1,3;\beta_L}(\Omega)|_{1,3},
\]
and the sets $G_L^{1,3}$ are pairwise disjoint subsets of $\Omega$.  In the
nested case, the same restriction of the first horizontal cube places any
point coming from a larger second-coordinate cube in the set removed at the
parent of the smaller cube.  Therefore
\begin{equation}
\label{eq:one-generation-J-packing}
 \sum_L|L|\,|\Delta_L^{1,3;\beta_L}(\Omega)|_{1,3}
 \leq|\Omega|.
\end{equation}
The same descendant identity  now gives
\[
\begin{aligned}
 &\sum_J|J|\sum_{k\geq1}\omega(m^{-k})
 |D_{J,k}^{1,3}(\Omega)|_{1,3}
 =\left(\sum_{k\geq1}k\,\omega(m^{-k})\right)
   \sum_L|L|\, |\Delta_L^{1,3;\beta_L}(\Omega)|_{1,3}
 \leq C_\delta|\Omega|.
\end{aligned}
\]
This proves \eqref{eq:3p-slice-J}.

It remains to prove the central estimate.  For a tile $T$, set
$
 \Delta_T^{1,2}(\Omega)
 :=\mathcal E_T^{1,2}(\Omega)
   \setminus\mathcal E_{T^{(1)}}^{1,2}(\Omega)
$
and
$
 G_T^{1,2}:=P^{-1}(\Delta_T^{1,2}(\Omega))\cap T.
$
Every vertical section of $T$ has length $\heit(T)$, so
\begin{equation}
\label{eq:one-generation-T-identity}
 |G_T^{1,2}|=\heit(T)|\Delta_T^{1,2}(\Omega)|_{1,2}.
\end{equation}
Each $G_T^{1,2}$ is contained in $\Omega$, and these sets are pairwise
disjoint.  Tiles that are not nested are disjoint.  If $T'\subsetneqq T$
and a point of $G_T^{1,2}$ lies in $T'$, intersect the flag shard that
witnesses its membership with the tile $T'^{(1)}$.  By
Lemma~\ref{lem:flag-shard-intersection}, the resulting flag shard is
contained in $\Omega$, has top tile $T'^{(1)}$, and contains the same point.
That point is therefore removed from $G_{T'}^{1,2}$.  Consequently,
\begin{equation}
\label{eq:one-generation-T-packing}
 \sum_T\heit(T)|\Delta_T^{1,2}(\Omega)|_{1,2}\leq|\Omega|.
\end{equation}

For a fixed tile $T$, the sets
$
 P(T)\cap\mathcal E_{T^{(j)}}^{1,2}(\Omega),\ j\geq0,
$
decrease as $j$ increases.  Indeed, intersect a flag shard with top tile
$T^{(j+1)}$ with the tile $T^{(j)}$ and use
Lemma~\ref{lem:flag-shard-intersection}.  It follows that
\[
 D_{T,l}^{1,2}(\Omega)
 =\bigsqcup_{j=0}^{l-1}
 \bigl(P(T)\cap\Delta_{T^{(j)}}^{1,2}(\Omega)\bigr).
\]
For every tile $K$ and every $j\geq0$, its $j$-th generation descendants
partition $K$.  Taking vertical sections gives
\[
 \sum_{T:T^{(j)}=K}\heit(T)\chi_{P(T)}(x)
 =\heit(K)\chi_{P(K)}(x)
\]
for almost every horizontal point $x$.  Therefore
\[
 \sum_{T:T^{(j)}=K}\heit(T)
 |P(T)\cap\Delta_K^{1,2}(\Omega)|_{1,2}
 =\heit(K)|\Delta_K^{1,2}(\Omega)|_{1,2}.
\]
Thus,
\[
\begin{aligned}
 &\sum_T\heit(T)\sum_{l\geq1}\omega(m^{-2l})
 |D_{T,l}^{1,2}(\Omega)|_{1,2}
 =\left(\sum_{l\geq1}l\,\omega(m^{-2l})\right)
   \sum_K\heit(K)|\Delta_K^{1,2}(\Omega)|_{1,2}
 \leq C_\delta|\Omega|.
\end{aligned}
\]
Since $\sum_{l\geq1}l\,\omega(m^{-2l})
=\sum_{l\geq1}l\, m^{-2\delta l}<\infty$, this proves
\eqref{eq:3p-slice-Theta}.
\end{proof}

We now prove our second main result.

\begin{proof}[Proof of Theorem \ref{thm:heis_tube_shard_covering}]

Let $m=2n+1$.  The proof follows the cases in the proof of
Theorem~\ref{thm Journe 3d intro}, with the following correspondence.
\begin{center}
\renewcommand{\arraystretch}{1.25}
\begin{tabular}{l|l}
\hline
Theorem~\ref{thm Journe 3d intro} & Theorem~\ref{thm:heis_tube_shard_covering}\\
\hline
$I\times J\times K$, \ $\ell(K)$, \ $(K)_l$
 & $R(I,J,T_3)$, \ $\wid(T_3)$, \ $T_3^{(l)}$\\
$\widetilde\Omega$, \ $\widetilde{\widetilde\Omega}$
 & $\Omega^{(1)}$, \ $\Omega^{(2)}$ in \eqref{eq:heis-two-enlargements}\\
the slice $A_{I,k}$, and $E_I(\Omega)\setminus E_{(I)_k}(\Omega)$
 & the fibre set $\mathcal A_{I,k}$, and $D_{I,k}^{2,3}(\Omega)$ in
   Lemma~\ref{lem:three-param-slices}\\
Theorem~\ref{thm Journe 2d} on the slices
 & Corollary~\ref{cor:fibre-directional-covering} and
   Proposition~\ref{prop:horizontal-flag-ceiling}\\
the estimates \eqref{eq:sum Eab 3d} and \eqref{eq:sum Ebc 3d}
 & the estimate \eqref{eq:balanced-horizontal-shadow-packing}
   and its analogue in Part~\textup{(2)}\\
\hline
\end{tabular}
\end{center}
We prove Case~\textup{(1.1)} in full, since it shows how the
fibres of the tiles are used.  In the other cases we only indicate the
changes.

Set
\begin{equation}
\label{eq:heis-two-enlargements}
 \Omega^{(1)}
 :=\big\{\mathcal M_{\mathrm{flag},3}\chi_\Omega>\tfrac12\big\},
 \qquad
 \Omega^{(2)}
 :=\big\{\mathcal M_{\mathrm{flag},3}\chi_{\Omega^{(1)}}>\tfrac12\big\}.
\end{equation}
By Lemma~\ref{lem:flag-shard-maximal-Lp},
$|\Omega^{(1)}|+|\Omega^{(2)}|\leq C|\Omega|$.  For
$R=R(I,J,T_3)\subseteq\Omega$ write
$$
 \ell(J)=m^{h_0}\ell(I),\qquad
 \wid(T_3)=m^{k_0}\ell(J),\qquad h_0,k_0\geq0.
$$
By the nested grids and
Corollary~\ref{cor:lifting-slice-enlargements}, all the enlarged shards below
are flag-adapted.  We also use the following two facts.

\smallskip
\noindent
(a) \emph{Stopping times.}  Each chain of enlargements below starts from a
shard contained in $\Omega$ or in $\Omega^{(1)}$.  If the chain is infinite,
the measures of its shards tend to infinity, so there is a last shard whose
density in this set is larger than $\frac12$.  This last shard is contained
in $\Omega^{(1)}$ or in $\Omega^{(2)}$, respectively.  Hence the union of all
the enlarged shards has measure at most $C|\Omega|$ in every case, and it
remains to prove the
estimates with Journ\'e decay.

\smallskip
\noindent
(b) \emph{Disjointness.}  For fixed $I$ and $J$, the tiles $T_3$ with
$R(I,J,T_3)\in\frak m_3^{HF}(\Omega)$ are pairwise disjoint.  Indeed, if
$T_3\subsetneqq T_3'$ are two such tiles, then
$R(I,J,T_3^{(1)})\subseteq R(I,J,T_3')\subseteq\Omega$, which is a
contradiction.  Similarly, for fixed $J$ and $T_3$, the cubes $I$ with
$R(I,J,T_3)\in\frak m_1^{HF}(\Omega)$ are pairwise disjoint, since
$I\subsetneqq I'$ gives $\ell(I)<\ell(J)$ and
$R(I^{(1)},J,T_3)\subseteq R(I',J,T_3)\subseteq\Omega$.

\medskip
\noindent
\textbf{Part (1): the central maximal family $\frak m^{HF}_3(\Omega)$.}

\smallskip
\noindent
\emph{Case (1.1): the enlargement stops before $I$ and $J$ have the same
side length.}
Assume that
$$
 |R(I^{(h_0)},J,T_3)\cap\Omega|\leq\tfrac12|R(I^{(h_0)},J,T_3)|.
$$
Let $\widehat I=I^{(k-1)}$, $1\leq k\leq h_0$, be the largest ancestor of $I$
with $\ell(\widehat I)<\ell(J)$ and
$|R(\widehat I,J,T_3)\cap\Omega|>\frac12|R(\widehat I,J,T_3)|$.  Then
$R(\widehat I,J,T_3)\subseteq\Omega^{(1)}$ and
$|R(I^{(k)},J,T_3)\cap\Omega|\leq\frac12|R(I^{(k)},J,T_3)|$.

For fixed $I$ and $k$, let $\mathscr A_{I,k}$ be the family of the pairs
$(J,T_3)$ which arise in this way, and put
$$
 \mathcal A_{I,k}
 :=\bigcup_{(J,T_3)\in\mathscr A_{I,k}}
 \operatorname{Sh}_{2,3}^{I;\alpha_I}(J,T_3).
$$
All fibres are taken at the point $\alpha_I\in I\subseteq\widehat I$.
The choice of $\widehat I$ gives
\begin{equation}
\label{eq:heis-case11-lift}
 \operatorname{Lift}_{I}^{2,3}(\mathscr A_{I,k})\subseteq\Omega,
 \qquad
 \operatorname{Lift}_{\widehat I}^{2,3}(\mathscr A_{I,k})
 \subseteq\Omega^{(1)}.
\end{equation}
By Lemma~\ref{lem:shadow-disintegration},
$|\mathcal A_{I,k}|_{2,3}\leq|I|^{-1}|\Omega|<\infty$.  By (b), for fixed $J$
the tiles $T_3$ with $(J,T_3)\in\mathscr A_{I,k}$ are pairwise disjoint, and
so are their fibres.  Hence
Corollary~\ref{cor:fibre-directional-covering}\textup{(1)} applies with
$E=\mathcal A_{I,k}$ and $\theta=\frac12$.  It gives, for each
$(J,T_3)\in\mathscr A_{I,k}$, a pair $(J^\circ,T_3^\circ)$ on the chain
\begin{equation}
\label{eq:heis-case11-chain}
 (J^{(r)},T_3),\ 0\leq r<k_0,
 \qquad\text{followed by}\qquad
 (J^{(k_0+s)},T_3^{(s)}),\ s\geq0,
\end{equation}
such that
\begin{equation}
\label{eq:heis-case11-fibre}
 |(J^\circ,T_3^\circ)\cap\mathcal A_{I,k}|_{2,3}
 >\tfrac12|(J^\circ,T_3^\circ)|_{2,3},
 \quad
 \sum_{(J,T_3)\in\mathscr A_{I,k}}|(J,T_3)|_{2,3}\,
 \omega\!\left(\frac{\ell(J)}{\ell(J^\circ)}\right)
 \leq C_\delta|\mathcal A_{I,k}|_{2,3}.
\end{equation}
Here we use Lemma~\ref{lem:coordinate-slice-tile-systems}\textup{(5)}, which
shows that the ancestors in the fibre at $\alpha_I$ are the fibres of the
ancestors in $\mathscr T$.

We now choose the second enlargement in $\mathbb H^n$.  By
Corollary~\ref{cor:lifting-slice-enlargements}, $R(\widehat I,J',T')$ is
flag-adapted for every pair $(J',T')$ in \eqref{eq:heis-case11-chain}.  Let $(\widehat J,\overline T_3)$ be the last
pair in \eqref{eq:heis-case11-chain} for which
$R(\widehat I,\widehat J,\overline T_3)$ has density larger than $\frac12$
in $\Omega^{(1)}$.  By \eqref{eq:heis-case11-lift},
Lemma~\ref{lem:shadow-boolean-forms} and \eqref{eq:heis-case11-fibre},
$$
 |R(\widehat I,J^\circ,T_3^\circ)\cap\Omega^{(1)}|
 \geq|\widehat I|\,
 |(J^\circ,T_3^\circ)\cap\mathcal A_{I,k}|_{2,3}
 >\tfrac12|R(\widehat I,J^\circ,T_3^\circ)|.
$$
Hence $J^\circ\subseteq\widehat J$, and
$\omega(\ell(J)/\ell(\widehat J))\leq\omega(\ell(J)/\ell(J^\circ))$.

By Lemma~\ref{lem:three-param-slices}\textup{(1)} and the maximal estimate in
Lemma~\ref{lem:b-shard-maximal-functions},
$|\mathcal A_{I,k}|_{2,3}\leq C|D_{I,k}^{2,3}(\Omega)|_{2,3}$.  Since
$|R|=|I|\,|(J,T_3)|_{2,3}$ and
$\omega(m^{-(k-1)})=m^\delta\omega(m^{-k})$, we conclude from
\eqref{eq:heis-case11-fibre} and \eqref{eq:3p-slice-I} that
\begin{align*}
 \sum_{R\in\mathrm{Case\ (1.1)}}|R|\,
 \omega\!\left(\frac{\ell(I)}{\ell(\widehat I)}\right)
 \omega\!\left(\frac{\ell(J)}{\ell(\widehat J)}\right)
 &\leq C_\delta\sum_I|I|\sum_{k\geq1}\omega(m^{-k})
 |\mathcal A_{I,k}|_{2,3}\\
 &\leq C_\delta\sum_I|I|\sum_{k\geq1}\omega(m^{-k})
 |D_{I,k}^{2,3}(\Omega)|_{2,3}
 \leq C_\delta|\Omega|.
\end{align*}

\smallskip
\noindent
\emph{Case (1.2): $I$ and $J$ reach the same side length, but the
enlargement stops before they reach $\wid(T_3)$.}
The proof is the same as that of Case~1.2 of
Theorem~\ref{thm Journe 3d intro}.  The stopping time gives the largest $l$,
$0\leq l<k_0$, such that $R(I^{(h_0+l)},J^{(l)},T_3)$ has density larger than
$\frac12$ in $\Omega$, and we set
$\widehat I=I^{(h_0+l)}$, $\widehat J=J^{(l)}$ and $\overline T_3=T_3$.  For a
block $Q=A\times B$ with $\ell(A)=\ell(B)$, write
$Q^{(r)}=A^{(r)}\times B^{(r)}$ and $R(Q,U)=R(A,B,U)$, and let $F_Q$ be the
union of all flag-adapted shards $R(Q,U)\subseteq\Omega$.  This set replaces
$E_{I\times\widetilde J}(\Omega)$.  Since
$F_{Q^{(1)}}\cap P^{-1}(Q)\subseteq F_Q\subseteq\Omega$, the sets
$F_Q\setminus F_{Q^{(1)}}$ are pairwise disjoint, and as in
\eqref{eq:sum Eab 3d} we obtain
\begin{equation}
\label{eq:balanced-horizontal-shadow-packing}
 \sum_Q|F_Q\setminus F_{Q^{(r)}}|\leq r|\Omega|,\qquad r\geq1.
\end{equation}
Let $Q=I\times\widetilde J$ with $\widetilde J\subseteq J$ and
$\ell(\widetilde J)=\ell(I)$, and put $N=h_0+l+1$.  The only point to check is
that
$$
 |R(Q,T_3)\setminus F_{Q^{(N)}}|\geq\tfrac12|R(Q,T_3)|.
$$
Since the tiles are nested, $R(Q^{(N)},T_3)\cap F_{Q^{(N)}}$ is a disjoint
union of shards $R(Q^{(N)},U)$ with $U\subseteq T_3$, and
$|R(Q^{(N)},U)\cap P^{-1}(Q)|=|Q|\,\heit(U)$.  Hence $F_{Q^{(N)}}$ has the
same density in $R(Q,T_3)$ as in $R(Q^{(N)},T_3)$, and this density is at most
$\frac12$ by the choice of $l$.  By (b) and
\eqref{eq:balanced-horizontal-shadow-packing}, the sum of $|R|$ over this case
with $h_0$ and $l$ fixed is at most $2(h_0+l+1)|\Omega|$.  The estimate
with Journ\'e decay follows as before.

\smallskip
\noindent
\emph{Case (1.3): all three directions reach the same side length.}
Here $\widehat I=I^{(h_0+k_0+l)}$, $\widehat J=J^{(k_0+l)}$ and
$\overline T_3=T_3^{(l)}$, where $l\geq0$ is the largest integer for which
$R(\widehat I,\widehat J,\overline T_3)$ has density larger than $\frac12$ in
$\Omega$.  The three widths are equal, so this shard is the tile
$\overline T_3$ itself.  By the choice of $l$, the distinct tiles
$\overline T_3$ are pairwise disjoint.  For fixed $h_0$, $k_0$ and $l$, the
shards $R(I,J,T_3)$ with the same $\overline T_3$ are part of a partition of
$\overline T_3$.  The rest is the same as in Case~1.3 of
Theorem~\ref{thm Journe 3d intro}.

\medskip
\noindent
\textbf{Part (2): the first-direction maximal family
$\frak m^{HF}_1(\Omega)$.}
We first enlarge $J$, and there are two cases.

\emph{Case (2.1).}
If the enlargement stops before $J$ reaches the width of $T_3$, the proof is
the same as in Case~(1.1), with $J$ fixed and with the fibres at $\beta_J$.
We use part~\textup{(2)} of Corollary~\ref{cor:fibre-directional-covering},
with $L=\ell(J)$, and part~\textup{(2)} of Lemma~\ref{lem:three-param-slices}
in place of parts~\textup{(1)}.  By (b), the cubes $I$ are pairwise disjoint
for fixed $T_3$, and by
Lemma~\ref{lem:coordinate-slice-tile-systems}\textup{(1)} a fibre tile at a
given scale determines $T_3$.  Thus the corollary applies.  The second
enlargement is now along the chain $T_3^{(s)}$, $s\geq0$, with the density
taken in $\Omega^{(1)}$.

\emph{Case (2.2).}
If $J$ reaches the width of $T_3$, then $\widehat J=J^{(k_0+l)}$ and
$\widehat T_3=T_3^{(l)}$ for some $l\geq0$, and the proof is the same as in
Case~(1.2), with the last two directions treated as one direction.  The blocks
$Q$ are replaced by the tiles $U$, and $F_Q$ is replaced by the union
$F_U\subseteq U$ of all flag-adapted shards
$R(I,P_2(U),U)\subseteq\Omega$.  Lemma~\ref{lem:flag-shard-intersection} gives
$F_{U^{(1)}}\cap U\subseteq F_U$.  We divide $R(I,J,T_3)$ into the shards
$R(I,J,U)$ with $U^{(k_0)}=T_3$, $P_2(U)=J$ and $I\subseteq P_1(U)$, and put
$N=k_0+l+1$.  The set $F_{U^{(N)}}$ is determined in $U^{(N)}$ by the
$V_1$-coordinate alone, so it has the same density in $R(I,J,U)$ as in
$R(I,J^{(N)},T_3^{(l+1)})$, which is at most $\frac12$.  By (b), the cubes $I$
are pairwise disjoint for fixed $U$, $k_0$ and $l$.  Hence the sum of $|R|$
with $k_0$ and $l$ fixed is at most $2(k_0+l+1)|\Omega|$, and the estimate
with Journ\'e decay follows.

\medskip
\noindent
\textbf{Part (3): the second-direction maximal family
$\frak m^{HF}_2(\Omega)$.}
We first enlarge $T_3$.  Let $T_3^*=T_3^{(a)}$, where $a\geq0$ is the largest
integer such that $R(I,J,T_3^{(a)})$ has density larger than $\frac12$ in
$\Omega$.  The rest is the same as in Case~(1.1), with $T_3$ fixed and with
sets in $V_1\times V_2$ in place of the fibres.  For fixed $T_3$ and $a$, let
$\mathcal A_{T_3,a+1}$ be the union of the rectangles $I\times J$ which arise
in this way.  We apply Proposition~\ref{prop:horizontal-flag-ceiling} to this
set with $L=\wid(T_3)$, in place of
Corollary~\ref{cor:fibre-directional-covering}.  Its hypothesis holds: if
$\ell(J)<\wid(T_3)$ and $I\times J^{(1)}\subseteq\mathcal A_{T_3,a+1}$, then
$R(I,J^{(1)},T_3)\subseteq\Omega$, contrary to
$R(I,J,T_3)\in\frak m_2^{HF}(\Omega)$.  The proposition gives $I^\circ$ and
$J^\circ$ with $\ell(I^\circ)\leq\ell(J^\circ)\leq\wid(T_3)$, and we set
$$
 \widehat I=I^\circ,\qquad \overline J=J^\circ,\qquad
 \widehat T_3=T_3^* .
$$
Since $R(I,J,T_3^*)\subseteq\Omega^{(1)}$ for all these pairs,
Lemma~\ref{lem:shadow-boolean-forms} gives
$R(\widehat I,\overline J,\widehat T_3)\subseteq\Omega^{(2)}$.  The estimate
with Journ\'e decay follows from the proposition and
Lemma~\ref{lem:three-param-slices}\textup{(3)} with $l=a+1$.  The ceiling
$\wid(T_3)$ in the proposition allows us to treat Cases~3.1--3.3 of
Theorem~\ref{thm Journe 3d intro} together.  This completes the proof of the
theorem.
\end{proof}

\section{Further discussion}
\label{sec:6}

\subsection{Higher Heisenberg flags and higher-parameter covering lemmas}

The condition
\[
        \ell(I)\leq\rho(K),
        \qquad
        \rho(K)=\ell(K)^{1/2},
\]
records the parabolic relation between the horizontal and central
variables.  This relation suggests a similar geometry for longer
horizontal flags.

Let
$
        \{0\}=V_0\subsetneq V_1\subsetneq\cdots
        \subsetneq V_r=\CC^n
$
be a strict complex flag, and put
$
        W_j:=V_j\ominus V_{j-1},
        \ 1\leq j\leq r.
$
Let $\mathcal L_{W_j}$ be the partial sub-Laplacian associated with
$W_j$.  These operators commute with one another and with the central
derivative $T$.  One may therefore consider the cumulative operators
\[
        \Lambda_k
        :=
        \mathcal L_{W_k}+\mathcal L_{W_{k+1}}+\cdots
        +\mathcal L_{W_r},
        \qquad 1\leq k\leq r.
\]
After a suitable normalization, a useful picture for the corresponding
variables is
\[
        \mu_1\geq\mu_2\geq\cdots\geq\mu_r\geq|\tau|.
\]

In local coordinates after flattening, the associated dyadic objects have the form
$
        I_1\times I_2\times\cdots\times I_r\times K,
$
where $I_j\subset W_j$ and
\[
        \ell(I_1)\leq\ell(I_2)\leq\cdots
        \leq\ell(I_r)\leq\rho(K).
\]
The present paper treats the first case beyond two parameters:
$
        I\times J\times K,
        \ 
        \ell(I)\leq\ell(J)\leq\rho(K).
$
Here the length of $K$ is measured in the central coordinate
of \eqref{eq:b-flattening-map}.  In the original horizontal scale
we have $|K|=\heit(T_3)/c_n=\wid(T_3)^2$.

\begin{remark}[Higher-parameter flag geometry]
In a product covering argument, the coordinates can be enlarged
independently.  In a flag covering argument, an enlargement must preserve
the ordered lengths.  When one length reaches the next, the corresponding
coordinates must then be enlarged together.  Longer flags contain more of
these transitions.

Even though the enlargement is different from product setting, we still obtain the packing estimates with Journ\'e decay for
$
        \omega(t)=t^\delta,
        $ for any fixed  $ \delta>0$.
 
 A count based on
one chosen descendant may produce an unnecessary dimensional factor.
The complete descendant partition recovers the measure of the parent,
while the balanced-shadow differences telescope.  The remaining sums
converge for every $\delta>0$.

For a longer flag, the same argument would require a compatible
descendant partition at every transition between adjacent lengths.  We do
not consider this problem here.
\end{remark}

\subsection{Toward Marcinkiewicz multipliers and singular integrals for
three-parameter Heisenberg flags}

M\"uller, Ricci, and Stein proved a Marcinkiewicz multiplier theorem for
$m(\mathcal L,iT)$ on Heisenberg and related groups \cite{MRS}.  They also
discussed partial sub-Laplacians.  A version based on fractional Sobolev
conditions was later proved in \cite{MRS2}.

Fix the decomposition
$
        \CC^n=V_1\oplus V_2,
$
and let $\mathcal L_1$ and $\mathcal L_2$ be the partial sub-Laplacians
associated with $V_1$ and $V_2$.  Since
$\mathcal L_1$, $\mathcal L_2$, and $T$ strongly commute, one may study
\[
        m(\mathcal L_1,\mathcal L_2,iT).
\]
If $\lambda_1$ and $\lambda_2$ denote the spectral variables of the
two partial sub-Laplacians, then before normalization the cumulative
operators have spectral variables $\mu_1=\lambda_1+\lambda_2$ and
$\mu_2=\lambda_2$.  At central frequency $\tau$, the commutator of a
pair of horizontal fields $X_j,Y_j$ in either block is a scalar of
modulus $8n|\tau|$.  Integration by parts gives
$8n|\tau|\|f\|_2^2\leq 2\|X_j f\|_2\|Y_j f\|_2
\leq\|X_j f\|_2^2+\|Y_j f\|_2^2$
for every smooth compactly supported $f$ on $\CC^n$.
Thus $\lambda_i\gtrsim|\tau|$ for $i=1,2$.
In particular, the joint spectrum lies in the region
\[
 \Omega_{\mathrm{flag}}
 =
 \left\{
 (\lambda_1,\lambda_2,\tau)\in\RR_+^2\times\RR:
 \lambda_1+\lambda_2\gtrsim|\tau|
 \right\}.
\]

One possible three-parameter Marcinkiewicz condition is the following.
Let $m$ be bounded, supported in $\Omega_{\mathrm{flag}}$, and satisfy
\[
\left|
 \lambda_1^{k_1}\lambda_2^{k_2}\tau^{k_3}
 \partial_{\lambda_1}^{k_1}
 \partial_{\lambda_2}^{k_2}
 \partial_\tau^{k_3}
 m(\lambda_1,\lambda_2,\tau)
\right|
\leq C_{k_1,k_2,k_3}
\]
for
$
        0\leq k_1\leq N_1,
        \ 
        0\leq k_2\leq N_2,
        \ 
        0\leq k_3\leq N_3,
$
where $N_1,N_2,N_3$ are sufficiently large.  The derivatives are taken
separately in the three variables, while the interaction between them is
contained in the support condition.

Together with suitable kernel estimates and an atomic decomposition, the
covering lemma will be used to study weak endpoint estimates of
$L\log^2L$ type for
$
        m(\mathcal L_1,\mathcal L_2,iT)
$
and related flag singular integrals. We will address these in subsequent papers.

\bigskip

\noindent {\bf Acknowledgements:} Cowling, Li, Pipher and
Wen acknowledge support from the Australian Research Council through
grants DP220100285 and DP260100485.


\begin{thebibliography}{99}

\bibitem{CCLLO} P. Chen, M. Cowling, M.-Y. Lee, J. Li
and A. Ottazzi, Flag Hardy space theory on Heisenberg groups and
applications, arXiv:2102.07371.

\bibitem{CLLP} {M. Cowling, M.Y. Lee, J. Li and J. Pipher}, An endpoint estimate for product singular integral operators on stratified Lie groups, Canadian Journal of Mathematics. Published online 2025:1-32. doi:10.4153/S0008414X25000057. arXiv:2312.15920.

\bibitem{CL} M. Cowling and J. Li, Flag Hardy spaces and
partial differential equations, {\it J. Geom. Anal.} {\bf35} (2025),
Art. 377.

\bibitem{F1} R. Fefferman, Multi-parameter Fourier
analysis, in {\it Beijing Lectures in Harmonic Analysis}, Ann. of Math.
Stud. \textbf{112}, Princeton Univ. Press, Princeton, NJ, 1986,
47--130.

\bibitem{F4}
 {R. Fefferman},
A Note on a Lemma of Zo,
{\it Proc. Amer. Math. Soc.},
\textbf{96} (1986), 241--246.

\bibitem{F2} {R. Fefferman}, Harmonic Analysis on product spaces,
{\it Ann. of Math.}, \textbf{126} (1987), 109--130.

\bibitem{F3} {R. Fefferman}, Multiparameter Calder\'{o}n--Zygmund
theory, Harmonic analysis and partial differential equations (Chicago, IL,
1996), 207-221, Chicago Lectures in Math., Univ. Chicago Press, Chicago, IL,
1999.

\bibitem{Feff-S}{ R. Fefferman and E.M. Stein},
  Singular integrals on product spaces, {\it  Adv. Math.},  {\bf   45} (1982),
117--143.

\bibitem{HLLW} Y. Han, M.-Y. Lee, J. Li and B. D. Wick,
Maximal functions, Littlewood--Paley theory, Riesz transforms and atomic
decomposition in the multi-parameter flag setting, {\it Mem. Amer. Math.
Soc.} {\bf279} (2022), no. 1373, 102 pp.

\bibitem{HLLW2} Y. Han, M.Y. Lee,  J. Li and B.D. Wick,   
Endpoint estimate for Calderón--Zygmund operators in the multiparameter flag setting, {\it Adv. in Math.},  {\bf482} (2025), 110629.

\bibitem{J}
J.-L. Journ\'e, 
A covering lemma for product spaces, {\it
Proc. Amer. Math. Soc.}, {\bf  96} (1986), 593--598.

\bibitem{MRS}D. M\"uller, F. Ricci and E. M. Stein,
Marcinkiewicz multipliers and multi-parameter structure on
Heisenberg(-type) groups, I, {\it Invent. Math.} {\bf119} (1995),
199--233.

\bibitem{MRS2} {D. M\"{u}ller, F. Ricci and E. M. Stein},
Marcinkiewicz multipliers and multi-parameter structure on Heisenberg(-type)
groups, II, Math. Z., \textbf{221} (1996), 267--291.

\bibitem{NRS} A. Nagel, F. Ricci and  E.M. Stein,
 Singular integrals with flag kernels and
analysis on quadratic CR manifolds, {\it   J. Funct. Anal.},  {\bf  181} (2001), 29--118.

\bibitem{NRSW1} A. Nagel, F. Ricci, E.M. Stein and S. Wainger,
Singular integrals with flag kernels on homogeneous groups: I, {\it Rev. Mat. Iberoam.}, {\bf28} (2012), no. 3, 631--722.

\bibitem{NRSW2} A. Nagel, F. Ricci, E.M. Stein and S. Wainger,
 Algebras of singular integral operators with
kernels controlled by multiple norms, {\it   Mem. Amer. Math. Soc.},  {\bf   256} (2018), no. 1230.

\bibitem{JP} J. Pipher, Journ\'e's covering lemma and its
extension to higher dimensions, {\it Duke Math. J.} {\bf53} (1986),
no. 3, 683--690.

\bibitem{St98}{E. M. Stein}, 
{Singular integrals : the roles of Calder\'on and Zygmund},
{\it Notices of the American Mathematical Society},
{\bf 45} (1998),
  1130--1140.
  
\bibitem{St2000}
{E. M. Stein}, {Some geometrical concepts arising in harmonic analysis}, {\it Geom. Funct. Anal}, Special Volume, Part I, (2000), 434--453.

\bibitem{Str}
R. S. Strichartz,
{Self-similarity on nilpotent Lie groups}.
Pages 123--157 in:
{Generalized convex bodies and generalized envelopes}.
Contemp. Math. 140.
American Mathematical Society, Providence, 1992.

\bibitem{Tys}
J. T. Tyson,
Global conformal Assouad dimension in the Heisenberg group,
{\it Conform. Geom. Dyn.} \textbf{12} (2008), 32--57.

\end{thebibliography}
\end{document}